\documentclass[a4paper]{amsart}
\usepackage[utf8]{inputenc}
\usepackage{amsfonts}
\usepackage{amsmath,latexsym,amssymb,amsfonts, amsthm}
\usepackage{esint}
\usepackage{graphicx}
\usepackage{amscd}
\usepackage{color}
\usepackage{bm}             
\usepackage{enumerate}
\usepackage{comment}

\usepackage{aliascnt}
\usepackage[dvips]{epsfig}
\usepackage{psfrag}
\usepackage{enumitem}
\usepackage{epsfig}
\usepackage{comment}

\usepackage[
hmarginratio={1:1},
vmarginratio={1:1},
textwidth=16cm,
textheight=21.7cm,
heightrounded,
]{geometry}

\usepackage{graphicx,color}
\usepackage[colorlinks]{hyperref}
\usepackage{cleveref}
\hypersetup{linkcolor=blue,citecolor=blue,filecolor=black,urlcolor=blue}
\usepackage{mathtools}

\DeclareMathOperator{\Lip}{Lip}

\newtheorem{theorem}{Theorem}[section]
\crefname{theorem}{theorem}{theorems}
\Crefname{theorem}{Theorem}{Theorems}

\newaliascnt{proposition}{theorem}
\newtheorem{proposition}[proposition]{Proposition}
\aliascntresetthe{proposition}
\crefname{proposition}{proposition}{propositions}
\Crefname{proposition}{Proposition}{Propositions}

\newaliascnt{corollary}{theorem}
\newtheorem{corollary}[corollary]{Corollary}
\aliascntresetthe{corollary}
\crefname{corollary}{corollary}{corollaries}
\Crefname{corollary}{Corollary}{Corollaries}

\newaliascnt{lemma}{theorem}
\newtheorem{lemma}[lemma]{Lemma}
\aliascntresetthe{lemma}
\crefname{lemma}{lemma}{lemmas}
\Crefname{lemma}{Lemma}{Lemmas}

\theoremstyle{definition}
\newaliascnt{remark}{theorem}
\newtheorem{remark}[remark]{Remark}
\aliascntresetthe{remark}
\theoremstyle{definition}
\crefname{remark}{remark}{remarks}
\Crefname{remark}{Remark}{Remarks}

\newaliascnt{example}{theorem}

\aliascntresetthe{example}
\theoremstyle{definition}
\crefname{example}{example}{examples}
\Crefname{example}{Example}{Examples}

\newaliascnt{definition}{theorem}
\newtheorem{definition}[definition]{Definition}
\aliascntresetthe{definition}
\theoremstyle{definition}
\crefname{definition}{definition}{definitions}
\Crefname{definition}{Definition}{Definitions}

\numberwithin{theorem}{section}

\numberwithin{equation}{section}

\newcommand{\R}{\mathbb{R}}
\newcommand{\N}{\mathbb{N}}

\newcommand{\mf}[1]{\mathbf{#1}}
\newcommand{\bs}[1]{\boldsymbol{#1}}

\newcommand{\pa}{\partial}
\renewcommand{\S}{\mathbb{S}}

\newcommand{\cC}{{\mathcal C}}   
   
\newcommand{\cE}{{\mathcal E}}   
\newcommand{\cF}{{\mathcal F}}   
\newcommand{\cG}{{\mathcal G}}   
\newcommand{\cH}{{\mathcal H}}   
\newcommand{\cI}{{\mathcal I}}

\newcommand{\cL}{{\mathcal L}}   
\newcommand{\cM}{{\mathcal M}}

\newcommand{\cR}{{\mathcal R}}   
\newcommand{\cS}{{\mathcal S}}   
\newcommand{\cT}{{\mathcal T}}

\newcommand{\norm}[1]{\|#1\|}

\newcommand{\ssubset}{\subset\joinrel\subset}

\definecolor{my_red}{RGB}{255, 0, 0}

\newcommand{\dist}{{\mathrm{dist}}}

\newcommand{\eps}{\varepsilon}

\DeclareMathOperator{\loc}{loc}

\usepackage{accents}

\newcommand{\beq}{\begin{equation}}
\newcommand{\eeq}{\end{equation}}

\renewcommand{\epsilon}{\varepsilon}
\DeclareUnicodeCharacter{02BC}{'}

\author[L. Giaretto]{Lorenzo Giaretto}\thanks{}

\author[N. Soave]{Nicola Soave}

\address{Lorenzo Giaretto and Nicola Soave \newline \indent
		Dipartimento di Matematica ``Giuseppe Peano'', Universit\`a di Torino, \newline \indent
	Via Carlo Alberto 10,
		10123 Torino, Italy}
\email{lorenzo.giaretto@unito.it; nicola.soave@unito.it}

\title{Partial segregation of arbitrary order: regularity and free boundaries}

\thanks{Both the authors are affiliated to the INDAM - GNAMPA group. L.G. was partially supported by the INDAM--GNAMPA 2026 research project ``Ottimizzazione Geometrica e Frontiere Libere''.\\
Declarations of interest: none. \\
Data availability: Data sharing not applicable to this article as no datasets were generated or analysed during the current study.}

\begin{document}

\begin{abstract}
We consider nonnegative \(\R^d\)-valued configurations minimizing the
Dirichlet energy under partial segregation constraints, which allow
at most \(k-1\) components to be positive at each point. Previous
studies of optimal regularity and free-boundary structure have focused on the cases \(k=2\) (total segregation) and \(d=k=3\)
(three-component partial segregation). In this paper, we investigate
how more general choices of \(d\) and \(k\) affect the optimal
regularity of minimizing configurations and the structure of their
free boundaries, establishing general results and identifying
new phenomena in selected cases.

For \(d=k\), we prove a sharp structure theorem for the free
boundary in arbitrary space dimension.

For \(k=4\) in the plane, we establish H\"older regularity for every
exponent below the sharp threshold \(3/4\), for all \(d\ge4\),
and prove \(C^{0,3/4}\) regularity when \(d=4\).
Thus, the four-component problem has the same optimal regularity
as the three-component case; the key point is that energy minimality now
excludes the homogeneous profile with the lowest admissible degree, in contrast to what happens for $k=2$ or $k=3$. 

Finally, for \((d,k)=(4,3)\), we show that a one-dimensional blow-up limit does not imply regularity of the free boundary, and describe the possible behaviors at singular points. We also construct an extremal
configuration with a branching point, a further new phenomenon in segregation problems.
\end{abstract}

\maketitle
	
	\section{Introduction and main results}

In this paper we study the regularity of energy-minimizing configurations and their free boundaries under a partial segregation constraint. Given integers $d\ge k\ge3$, a bounded regular domain $\Omega\subset\mathbb R^N$, and an admissible boundary datum $\boldsymbol\psi$, we study
\begin{equation}\label{min pb}
\min\left\{
E(\mathbf u,\Omega):
\mathbf u-\boldsymbol\psi\in H^1_0(\Omega,\mathbb R^d),
\quad
\mathbf u(x)\in\Sigma_{d,k}\ \text{a.e. in }\Omega
\right\},
\end{equation}
where
\begin{equation}\label{def E Sigma}
E(\mathbf u,\Omega)=\frac12\int_\Omega\sum_{i=1}^d|\nabla u_i|^2\,dx,
\qquad
\Sigma_{d,k}
=\left\{y\in[0,\infty)^d:\#\{i:y_i>0\}\le k-1\right\}.
\end{equation}
Here admissibility of the boundary datum means that $\boldsymbol\psi\in \mathrm{Lip}(\overline{\Omega}, \R^d)$ and $\boldsymbol\psi(x)\in\Sigma_{d,k}$ almost everywhere. Thus, both for the boundary datum and for any minimizer, any $k$ distinct components must have vanishing product, while the positivity sets of fewer components are allowed to overlap, whence the term \emph{partial segregation}. 

If we consider $k=2$, we recover the by now classical problem of \emph{total segregation}, in which different components have pairwise disjoint positivity sets. Its study is closely related to strongly competing elliptic systems and optimal partition problems; we refer, in particular, to the seminal contributions by Caffarelli and Lin and Conti, Terracini and Verzini \cite{CL08, CTV03, CTVind}, see also \cite{Alp, NoTaTeVe, OgVe, STTZ16, SZ15, TaTe12}. Related segregation problems have also been studied for anisotropic diffusion \cite{ST23}, fractional diffusion \cite{DSTe, TVZ16}, long-range interactions \cite{CPQ, ChTo, STTZ18}, and competition between prescribed groups of components \cite{CL08, STTZ16}. These variants concern different diffusion or interaction mechanisms, while retaining the common feature of total segregation between individual components or prescribed groups.

The target $\Sigma_{d,2}$, endowed with its intrinsic length metric, is a metric tree and hence a $\operatorname{CAT}(0)$ space. This connects the problem with the theory of harmonic maps into singular spaces of nonpositive curvature, developed by Gromov and Schoen \cite{GrSc} and extended to a broader metric setting by Korevaar and Schoen \cite{KoSc} and Jost \cite{Jost}. See also \cite{LiSi26}. Targets with curvature bounded above in the sense of Alexandrov were subsequently investigated by Serbinowski \cite{Ser}
and Mese \cite{Mese}. Further developments include regularity results
for maps from polyhedral domains into \(\mathrm{CAT}(1)\) spaces
\cite{BFHMSZ}, and quantitative gradient estimates for maps into
\(\mathrm{CAT}(\kappa)\) spaces \cite{ZhZhZh}. For positive curvature
bounds, these regularity results require suitable restrictions on the
image of the map, typically its containment in a sufficiently small
ball of the target.

Passing to $k\ge3$ changes the geometry underlying the problem. The target is now a union of coordinate orthants of dimension $k-1$, meeting along faces of different dimensions. With its intrinsic length metric, $\Sigma_{d,k}$ admits pairs of points at arbitrarily small distance joined by distinct minimizing geodesics, and hence (see \cite[Proposition II.1.4]{BrHa}) is not a \(\operatorname{CAT}(\kappa)\) space for any \(\kappa\in\R\). The obstruction is already visible in $\Sigma_{3,3}$, which is a Euclidean cone of total angle $3\pi/2$; analogous conical configurations occur transversally to singular strata for general $d$ and $k$. Accordingly, the regularity theory for targets with curvature bounded above cannot be applied directly, and its conclusions need not persist. Moreover, interfaces can occur where some components remain positive, so the free boundary is no longer identified simply with the common zero set of all components.

The first variational model of this type to receive a detailed regularity and free-boundary analysis is the case $d=k=3$, studied by the second named author and Terracini in arbitrary space dimension \cite{SoTe1, SoTe2}. Starting from uniform H\"older estimates for the associated strongly competing systems, these works establish the optimal $C^{0,3/4}$ regularity of minimizing configurations and describe their free boundaries as smooth hypersurfaces away from a singular set of Hausdorff dimension at most $N-2$, which is locally finite in the plane. In particular, the exponent $3/4$ shows that the Lipschitz regularity, familiar from total segregation \cite{CL08, CTVind} and from harmonic maps into $\mathrm{CAT}(0)\) and NPS spaces \cite{LiSi26}, cannot be achieved in this setting.

For general $d$ and $k$, the analytic starting point is provided by the first named author in \cite{Giaretto2026}, who proves uniform H\"older bounds for minimizing solutions of systems with $k$-wise competition, establishes convergence to partially segregated configurations, and derives basic extremality conditions for the limits. Using these estimates, we study further regularity and free boundaries for general $d\ge k\ge3$. In this respect, the relation between this paper and \cite{Giaretto2026} parallels that between \cite{SoTe2} and \cite{SoTe1}. Our aim is to understand how the order of segregation and the number of components influence the minimizing configurations and the structure of their interfaces. As we shall see, all three parameters \(d\), \(k\), and \(N\) come into play, sometimes in surprising ways, leading to results that we had not anticipated at the beginning of our investigation. 

Before introducing the notations in detail and stating our main results, it is worth mentioning a few further results closely related to the problems studied here, concerning partial segregation in a non-variational setting. Caffarelli and Roquejoffre \cite{CaRo} established uniform H\"older
estimates for a class of singularly perturbed elliptic systems
motivated by diffusion-flame models. Bozorgnia, Burger, and Fotouhi
\cite{BoBuFo} studied a related system, proving existence and uniqueness for the perturbed
problem and investigating its partially segregated limit.
When the reaction coefficients are proportional, they obtained an
explicit representation in terms of harmonic functions, yielding
uniqueness and Lipschitz regularity of the limit, quantitative
convergence estimates, and some information on the free boundary.
Despite the common segregation constraint, these limits differ
substantially from constrained Dirichlet-energy minimizers.
Indeed, each limiting component satisfies
\(\Delta u_i=\mu_i\), where \(\mu_i\) is a nonnegative Radon measure
that may charge the positivity set \(\{u_i>0\}\).
Thus, a component may develop a jump in its gradient across an
interface where it remains strictly positive.
Variational minimizers, on the other hand, are harmonic throughout
their positivity sets. Strikingly, this more singular structure
of the non-variational limiting equations is compatible with
Lipschitz regularity of the densities, whereas the optimal regularity
in the three-component variational problem is only
\(C^{0,3/4}\) \cite{SoTe2}. This contrast is absent in the corresponding models
of total segregation, where the limiting components are harmonic
in their positivity sets and both approaches yield locally Lipschitz
configurations \cite{CKL, TaTe12}.
Further differences between the two partial-segregation models
are investigated in \cite{BozComp}, which provides examples of
distinct limiting profiles and interfaces, conditional coincidence
criteria, and geometric obstructions to coincidence at planar
triple junctions.

Complementary contributions to the variational
problem concern approximation and numerical computations, see \cite{BoArGamma, BAKV}, and the asymptotic behavior of least energy fully non-trivial solutions in strongly ``partially competing" Schr\"odinger systems with Sobolev subcritical and critical nonlinearities \cite{FaGiSo, Giaretto_Soave_2026}.  

\subsection{Notation and main results}
For any integer numbers \(d\ge k\ge3\), we define
\(\cI_{d,k}=\{I\subseteq\{1,\ldots,d\}:|I|=k\}\). The target $\Sigma_{d,k}$ introduced in \eqref{def E Sigma} can be rewritten as
\begin{equation}\label{eq:target}
 \Sigma_{d,k}
 =\left\{y\in[0,+\infty)^d:
       \prod_{i\in I}y_i=0\text{ for every }I\in\cI_{d,k}\right\}.
\end{equation}
As already observed, a vector \(y\) belongs to \(\Sigma_{d,k}\) if and only if at most
\(k-1\) components of \(y\) are positive.

Let \(\Omega\subset\R^N\) be a bounded domain with \(C^1\) boundary.
For \(\mf{u}\in H^1(\Omega,\R^d)\), we consider the energy $E(\mf{u},\Omega)$ defined in \eqref{def E Sigma} and study the regularity properties of minimizers for \eqref{min pb}, namely
\[
\min\left\{
E(\mathbf u,\Omega):
\mathbf u-\boldsymbol\psi\in H^1_0(\Omega,\mathbb R^d),
\quad
\mathbf u(x)\in\Sigma_{d,k}\ \text{a.e. in }\Omega
\right\},
\]
where \(\bs{\psi}\in\Lip(\overline\Omega,\Sigma_{d,k})\) is a
nonnegative, nontrivial vector function with values in the target
\(\Sigma_{d,k}\). Furthermore, we are also interested in the same properties for local minimizers (i.e. minimizers with respect to variations with compact support), possibly defined in unbounded domains. It is therefore convenient to introduce the following classes.

\begin{definition}\label{def:M}
We denote by \(\cM^{d,k}(\Omega)\) the set of nontrivial Dirichlet
minimizers with their own trace. Namely,
\(\mf{u}\in\cM^{d,k}(\Omega)\) if and only if
\(\mf{u}\in H^1(\Omega,\Sigma_{d,k})\), \(\mf{u}\not\equiv\mf{0}\), and
\begin{equation}\label{eq:constrained-minimality}
 E(\mf{u},\Omega)\le E(\mf{v},\Omega)
 \quad\text{for every }\mf{v}\in H^1(\Omega,\Sigma_{d,k})
 \text{ with }\mf{v}-\mf{u}\in H_0^1(\Omega,\R^d).
\end{equation}
For a general domain \(\Omega\subset\R^N\), we write
\(\mf{u}\in\cM_{\loc}^{d,k}(\Omega)\) if
\(\mf{u}\in H^1_{\loc}(\Omega,\Sigma_{d,k})\) and
\(\mf{u}|_\omega\in\cM^{d,k}(\omega)\) for every bounded domain
\(\omega\ssubset\Omega\) with \(C^1\) boundary.

For a bounded \(C^1\) domain \(D\) and
\(\bs{\psi}\in\Lip(\overline D,\Sigma_{d,k})\), we set
\begin{equation}\label{eq:M-fixed-trace}
 \cM_{\bs{\psi}}^{d,k}(D)
 =\{\mf{u}\in\cM^{d,k}(D):
            \mf{u}-\bs{\psi}\in H_0^1(D,\R^d)\}.
\end{equation}
Thus \(\cM_{\bs{\psi}}^{d,k}(D)\) is exactly the class of nontrivial
minimizers of \eqref{min pb} with datum \(\bs{\psi}\).
When \(d=k\), we write \(\cM^k=\cM^{k,k}\), with the analogous
convention for the local and fixed-trace classes.
\end{definition}

\begin{remark}\label{rmk:traces}
The datum in \eqref{min pb} and in the fixed-trace subclasses is always
Lipschitz. The intrinsic class \(\cM^{d,k}(D)\), however, allows general
Sobolev traces. This distinction is needed when restricting a local
minimizer to an interior domain: regularity on its artificial boundary
is a conclusion, and need not be Lipschitz.
\end{remark}

As discussed in the introduction, the case $d=k=3$ is settled in \cite{SoTe1,SoTe2}. Thus, from now on we focus always on $d \ge 4$. In this setting, the only result already available in the literature is contained in \cite{Giaretto2026}, where the first named author proved that any element in $\mathcal{M}^{d,k}_{\loc}(\Omega)$ (resp. in $\mathcal{M}^{d,k}_{\bs{\psi}}(\Omega)$) is $C^{0,\alpha}$-regular inside $\Omega$ (resp. up to the boundary), for any $\alpha \in (0, \nu(k,N))$, where \(\nu(k,N)\) depends on the interaction order $k$ and the dimension $N$ (but not on the total number of components $d$). More specifically, \(\nu(k,N)\) is characterized as an optimal value for an ``overlapping partition" problem on the unit sphere, studied in \cite{SoTe1}, where in particular it is shown that $\nu(k,N) \le 2/k$, with $\nu(k,2)=2/k$. The analysis in \cite{SoTe2} shows that $\nu(3,N)$ is suboptimal for the regularity of solutions to \eqref{min pb}: while $\nu(3,N) \le 2/3$, it turns out that the optimal interior regularity of \eqref{min pb} in case $d=k=3$ is $C^{0,3/4}$. In our first main result, we investigate the same \emph{improvement of regularity} for general $d$ and $k$ in dimension $N=2$.

\begin{theorem}\label{thm: reg N=2}
Let $d \ge k \ge 3$, let $\Omega \subset \R^2$ be a domain, and let $\mf{u} \in \mathcal{M}^{d,k}_{\loc}(\Omega)$. Then 
\[
\mf{u} \in C^{0,\alpha}_{\loc}(\Omega) \quad \text{for every }\alpha \in\left(0,\frac{k}{2(k-1)}\right).
\]  
\end{theorem}
This theorem improves the regularity estimate in \cite{Giaretto2026} for every $d$ and $k$, since $k/(2(k-1))>2/k$. The proof is based upon a blow-down argument, for which the initial regularity estimates in \cite{Giaretto2026} are essential, and upon the classification of admissible homogeneous profiles in $\mathcal{M}^{d,k}_{\loc}(\R^2)$.

Apart from the borderline case $\alpha=k/(2(k-1))$, the result is consistent with the known $C^{0,3/4}$ optimal estimate given in \cite{SoTe2}. Instead, unlike \cite{SoTe2}, our result is restricted to dimension $2$. Therefore, it is natural to wonder:\\
1) whether Theorem \ref{thm: reg N=2} identifies the optimal regularity threshold or not,\\
2) whether something substantial changes between the cases $d=k=3$ and general $d,k \ge 3$ in higher dimensions. 

Rather surprisingly, the answer to question 1 is negative. In fact, we can prove the following stronger statement for the case $d \ge k=4$ (note that in such case $k/(2(k-1))=2/3$).

\begin{theorem}\label{thm: reg N=2 k=4}
Let $d \ge 4$, $\Omega \subset \R^2$ be a domain, and let $\mf{u} \in \mathcal{M}^{d, 4}_{\loc}(\Omega)$. Then 
\[
\mf{u} \in C^{0,\alpha}_{\loc}(\Omega) \quad \text{for every }\alpha \in \left(0,\frac{3}{4}\right).
\]  
Moreover, the exponent $3/4$ is optimal, in the sense that there exists $\mf{v} \in \mathcal{M}^{d,4}_{\loc}(B_1)$ such that $\mf{v} \not \in C^{0,3/4+\eps}_{\loc}(B_1)$, for any $\eps>0$.

Finally, when $d=4$, any element of $\cM^4_{\loc}(\Omega)$ achieves the optimal regularity $C^{0,3/4}_{\loc}(\Omega)$. 
\end{theorem}

In particular, the classes \(\cM_{\loc}^3\) and \(\cM_{\loc}^4\) have the same optimal regularity in dimension two. The reason lies in the
classification of homogeneous functions in \(\cM_{\loc}^4(\R^2)\) (the \emph{minimizing cones}). To be clear, it is convenient to introduce some notation. Let $\mf{v}$ be a continuous function with values in $\Sigma_{d,k}$. We can introduce the \emph{multiplicity} of a point $x\in\Omega$ as
	\beq\label{def: multiplicity}
	m(x):= \# \left\{i \in \{1,\dots,d\}: \ v_i(x) = 0\right\},
	\eeq
    and we say that $x$ is a double point if $m(x)=2$, a triple point if $m(x)=3$, etc.

Now, we can show that, if a homogeneous planar minimizer with four nontrivial components had degree less than one, then, up to a rotation, a relabelling, and a common multiplicative factor, it would coincide with an explicit profile of degree \(2/3\). In Theorem \ref{prop: mer min}, however, we construct a competitor with strictly lower energy, thereby ruling out this possibility. This non-minimality result is the key ingredient in the proof of Theorem \ref{thm: reg N=2 k=4}. Heuristically, a quadruple point where $\mf{u}$ is sublinear and no component vanishes
identically in any of its neighborhoods is energetically unfavorable.
Consequently, at infinitesimal scales, the prevailing mechanism is
partial segregation involving only three components, and the result
of \cite{SoTe2} is recovered. This heuristic is made precise in Step 1 of the proof of Theorem \ref{thm: reg N=2 k=4} in Section \ref{sec: k=4}: in dimension two, every quadruple point of an element of $\mathcal M^4_{loc}$ has frequency at least one, and the configuration is Lipschitz in its neighbourhood. Hence the optimal exponent $3/4$ is produced only by triple points, exactly as in \cite{SoTe2}, and the example in Theorem \ref{thm: reg N=2 k=4} attains it at a triple point. We believe that the same mechanism
persists for \(k\ge5\), but constructing explicit competitors to prove
that the homogeneous profile is not minimizing appears difficult
(and, above all, difficult or even impossible to carry out in a
unified way). This is why we have restricted Theorem \ref{thm: reg N=2 k=4} to \(k=4\).

\begin{remark}
    In connection with Theorem \ref{thm: reg N=2}, it is natural to ask whether regularity holds at the endpoint exponent \(k/(2(k-1))\). We have not pursued this question precisely because we believe that the exponent can be improved, as discussed in detail for \(k=4\) and conjectured for every \(k\ge 5\).
\end{remark}

Regarding the restriction on the dimensions in the previous statements, question 2 above, it is worth emphasizing
a fundamental difference between Theorems~\ref{thm: reg N=2}-\ref{thm: reg N=2 k=4} and the results
of \cite{SoTe2}, which hold in arbitrary dimension \(N\). In \cite{SoTe2}, the classification of admissible homogeneous profiles
in dimension \(N>2\) is obtained by means of a dimension reduction procedure, based on a delicate topological argument that relies on the presence of exactly three components. Essentially, one proves that every nonconstant homogeneous profile must have, besides the origin, at least one further triple point on the unit sphere. Blowing up there produces a profile invariant along one more direction, with no larger degree, and this allows a reduction in dimension. This argument does not extend directly to \(d\ge4\). Already for four
components, one can construct a homogeneous configuration with
tetrahedral symmetry having a unique quadruple point at the origin
and four triple points on the sphere. Its homogeneity degree is
lower than $2/3$, the exponent of the two-dimensional extremal configuration (we refer to Remark \ref{rem: su reg e N} for more details). This example shows that the extremality conditions alone do not force an additional point of maximal multiplicity on the unit sphere. It is unclear whether this
tetrahedral function has the lowest admissible homogeneity degree
among homogeneous configurations, and whether it is minimizing.
A complete classification valid for all \(N\), \(d\), and \(k\)
appears very difficult to obtain. For this reason, at this stage
we have restricted the statement of Theorem~\ref{thm: reg N=2} to dimension \(2\). In arbitrary dimension, the blow-down mechanism is still entirely effective and yields the following:

\begin{theorem}\label{thm: reg N}
Let $N \ge 2$, $d \ge k \ge 3$, let $\Omega \subset \R^N$ be a domain, and suppose that the following holds: for any $3 \le \tilde d \le d$ and $3 \le \tilde k \le \min\{k,\tilde d\}$, any homogeneous function in $\cM_{\loc}^{\tilde d,\tilde k}(\R^N)$ with at least $\tilde k$ non-trivial components has degree of homogeneity at least $\bar \mu \in (0,1)$. 

Then, if $\mf{u} \in \mathcal{M}^{d,k}_{\loc}(\Omega)$, we have
\[
\mf{u} \in C^{0,\alpha}_{\loc}(\Omega) \quad \text{for every }\alpha \in\left(0,\bar \mu\right).
\]
\end{theorem}

We now turn to the question of the free-boundary regularity. As it should be clear from the previous discussion, a completely general theory (valid for all $d$ and $k$) seems very hard to achieve. For this reason, we focus on two prototypical situations: we study the free boundary of elements of \(\cM^k\) for arbitrary \(k\),
as well as of elements of \(\cM^{4,3}\), with the idea that
the latter case may serve as a model for the general setting
\(d > k\). As we shall see, this case already exhibits substantial
differences from those previously studied in the literature. We emphasize that the free boundary analysis will be carried out without necessarily knowing the optimal regularity of minimizing configurations.

\subsection*{Structure of the free-boundary for elements of $\cM^k_{\loc}$} 

We recall that $\cM^{k}_{\loc}=\cM^{k,k}_{\loc}$, namely the order of the interaction coincides with the number of components. Let $\Omega \subset \R^N$ be a domain. For $\mf{v} \in \cM^k_{\loc}(\Omega)$, we define
\[
\Gamma_{\mf{v}}^j:=\left\{x \in \Omega: \ m(x)=j\right\},
\]
where the definition of multiplicity is given in \eqref{def: multiplicity}. By the partial segregation condition 
\beq\label{eq:partial segr cond}
	v_{1}\, \cdots \, v_k \equiv 0 \quad \text{in $\Omega$},
	\eeq
valid for any element in $\cM^k_{\loc}(\Omega)$, the set $\Gamma_{\mf{v}}^0$ is empty. Moreover, if $x \in \Gamma_{\mf{v}}^1$, then $k-1$ components of $\mf{v}$ are positive at $x$ and the same is true in a neighborhood by continuity, therefore the remaining one vanishes identically in such a neighborhood. Whenever the multiplicity of a point is greater than or equal to 2, the behaviour of $\mf v$ in a neighbourhood of that point is no longer trivial. Therefore it is meaningful to define the \emph{nodal set} of $\mf{v}$ as
	\beq\label{def fb}
	\Gamma_{\mf{v}}:= \bigcup_{j=2}^k \Gamma_{\mf{v}}^{j}.
	\eeq
	On the other hand, we can also define the \emph{free boundary} of $\mf{v}$ as 
	\beq\label{def fb2}
	\Gamma_{\mf{v}}':= \Omega \cap \bigcup_{i=1}^k \partial \{v_i>0\}.
	\eeq
Our main result, which generalizes \cite[Theorem 1.4]{SoTe2} to arbitrary $k$, is the following:

\begin{theorem}\label{thm: nodal set}
		Let $k \ge 3$, $N \ge 2$, $\Omega \subset \R^N$ be a domain, and let $\mf{v} \in \mathcal{M}_{\loc}^k(\Omega)$. Then either $\Gamma_{\mf{v}}=\Omega$ (and in this case at least two components of $\mf{v}$ vanish identically, and the remaining ones are positive harmonic functions in $\Omega$), or the following properties hold: 
		\begin{enumerate}
			\item $\Gamma_{\mf{v}} = \Gamma_{\mf{v}}'$;
			\item $\Gamma_{\mf{v}}$ has Hausdorff dimension at most $N-1$, and more precisely $\Gamma_{\mf{v}}= \mathcal{R}_{\mf{v}} \cup \Sigma_{\mf{v}}$, where:
			\begin{itemize}
				\item[($a$)] $\mathcal{R}_{\mf{v}} \subset \Gamma_{\mf{v}}^2$ is the union of smooth hypersurfaces of dimension $N-1$. 
				\item[($b$)] $\Sigma_{\mf{v}}$ has Hausdorff dimension at most $N-2$, and is locally finite in $\Omega$ if $N=2$.
			\end{itemize}
			\item $\{v_i=0\}= \overline{\mathrm{int}\{v_i=0\}}$ for every $i$.
		\end{enumerate}
	\end{theorem}

In view of known results on harmonic functions and of \cite{SoTe2}, this dimensional bound of the singular set is sharp. 

\begin{remark}\label{rem: sing M^k}
    The structure of the singular set of functions in $\cM_{\loc}^k$ is rather simple. Suppose that $x_0$ is a singular point with $m(x_0)=m \in \{3,\dots,k\}$. Then we will prove (see Section \ref{sec:blow up} below) that, by suitably scaling the components of $\mf{v}$ which vanish at $x_0$, we have convergence to a homogeneous blow-up profile in $\cM^m_{\loc}(\R^N)$ (up to a subsequence); moreover, any such blow-up limit has exactly $m$ non-trivial components. This gives a certain rigidity of the admissible asymptotic configurations at an infinitesimal scale, modulo the fact that blow-up limits may not be unique. For instance, in dimension $N=2$, homogeneous profiles satisfying the extremality conditions entailed by the minimality have a rigid structure, see Remark \ref{rmk:homogeneous profiles rigidity}.

    If $x_0$ is singular and $m(x_0)=2$, the situation is even simpler: in such case, two components, say $v_1$ and $v_2$, are totally segregated in a neighborhood of $x_0$, and the remaining ones are positive there. Thus, by Lemma \ref{lemma:difference harmonic}, $x_0$ is a singular point of the nodal set of the harmonic function $v_1-v_2$. 
\end{remark}

\subsection*{Structure of the free-boundary for elements of $\cM^{4,3}_{\loc}$} 

Next, we focus on $\cM^{4,3}_{\loc}$, with the idea that it may shed light on what happens in general when $d>k \ge 3$. So far, the case $d>k$ was investigated only for $k=2$ (total segregation). 

Let $\Omega \subset \R^N$ be a domain and $\mf{v} \in \cM_{\loc}^{4,3}(\Omega)$. In particular, $\mf{v}$ satisfies the $3$-partial segregation condition
\beq\label{parseg3}
v_1v_2v_3 \equiv 0, \quad v_1 v_2 v_4 \equiv 0, \quad v_1 v_3 v_4 \equiv 0, \quad v_2 v_3 v_4 \equiv 0.
\eeq
This means that at most $2$ components are positive at each point (or, equivalently, at least $2$ components vanish at each point). Thus, with the previous notation, we have that $\Gamma_{\mf{v}}^0 = \Gamma_{\mf{v}}^1 = \emptyset$; moreover, if $x \in \Gamma_{\mf{v}}^2$, then $2$ components of $\mf{v}$ are positive at $x$, and the same is true in a neighborhood by continuity; therefore the remaining ones vanish identically in such a neighborhood. As a consequence, a natural definition of nodal set is the following:
\[
\Gamma_{\mf{v}}:= \Gamma_{\mf{v}}^3 \cup \Gamma_{\mf{v}}^4.
\]
Points in $\Gamma_{\mf{v}}^3$ are completely understood: if $x \in \Gamma_{\mf{v}}^3$, then one component, say $v_4$, is positive at $x$, and hence in $B_r(x)$ for some positive $r$. As a consequence, \eqref{parseg3} implies that 
\[
v_1 v_2 \equiv 0, \quad v_1 v_3 \equiv 0, \quad v_2 v_3 \equiv 0 \quad \text{in $B_r(x)$},
\]
and $(v_1,v_2,v_3)$ is locally Dirichlet minimizing under the total segregation constraint. If it vanishes identically in a neighborhood of \(x\), then the configuration there consists only of the positive harmonic component \(v_4\). Otherwise, it is a minimizer for $\cM^{3,2}_{\loc}(B_r(x))$, and for the structure of the free boundary in a neighbourhood of any triple point we can simply refer to \cite{Alp, CL08, OgVe, TaTe12} and references therein.

The interesting analysis reduces to the study of $\Gamma_{\mf v}^4$ and, to describe the structure of $\Gamma_{\mf{v}}^4$, we introduce some notation. We define the frequency
\[
N(\mf{v},x_0,0^+) = \lim_{r \to 0^+} N(\mf{v},x_0,r), \quad \text{where} \quad N(\mf{v},x_0,r) = \frac{\displaystyle r\int_{B_r(x_0)} |\nabla \mf{v}|^2\,dx}{\displaystyle \int_{\pa B_r(x_0)} |\mf{v}|^2\,dx}.
\]
The existence of the limit is a consequence of some intermediate results proved in Section \ref{sec:preliminary} below. Moreover, we also use the fact that any $\mf{v} \in \mathcal{M}^{4,3}_{\loc}(\Omega)$ admits a (possibly non-unique) homogeneous blow-up limit at any $x_0 \in \Gamma_{\mf{v}}^4$; the class of such blow-up limits is denoted by $\mathrm{Bl}(\mf{v},x_0)$. We refer to Section \ref{sec:blow up} for the proof. At this point, we introduce
\begin{equation}\label{def insiemi T S etc}
\begin{split}
\mathcal{T}&:= \left\{x_0 \in \Gamma_{\mf{v}}^4: \ \exists \mf{w} \in \mathrm{Bl}(\mf{v},x_0) \text{ that is $1$-dimensional}\right\};\\
\mathcal{S} & := \Gamma_{\mf{v}}^4 \setminus \mathcal{T};\\
\mathcal{T}_A& := \left\{x_0 \in \mathcal{T}: \text{up to a relabelling }v_1v_2=v_3v_4\equiv0 \ \text{near $x_0$}\right\}.
\end{split}
\end{equation}
Here and in what follows, the expression ``up to a relabelling" means that a statement holds, if necessary, after swapping the indices of the components. Moreover, we say that a function is $1$-dimensional if, up to a rotation, it depends only on one variable. 

With this notation, the structure of $\Gamma_{\mf{v}}^4$ can be described in the following way:

\begin{theorem}\label{thm:struttura L43}
	Let $\mf v \in \cM^{4,3}_{\loc}(\Omega)$. Then
	\[
	\dim_{\mathcal H}\Gamma_{\mf v}^4\leq N-1.
	\]
	More precisely:\\
    ($i$) $\dim_{\mathcal H}\mathcal{T} \le N-1$, and  $N(\mf{v},x_0,0^+)=1$ for every $x_0 \in \mathcal{T}$.\\ 
    ($ii$) The set $\mathcal T_A$ is a union of smooth $(N-1)$-dimensional hypersurfaces, up to a further singular set $\Sigma_A$ of dimension at most $N-2$.\\
    ($iii$) $\mathcal{S}$ satisfies the dimensional bound
    \[
    \dim_{\mathcal H}\mathcal S\leq N-2.
    \]
    In dimension $N=2$, the set $\mathcal{S}$ is at most countable.
    \end{theorem}

Some remarks are in order, especially on the role of $\mathcal{T} \setminus \mathcal{T}_A$, $\Sigma_A$ and $\mathcal{S}$. 

First, it may seem unnatural that the set of quadruple points has dimension $N-1$, and not (at most) $N-2$. However, this is sharp, as shown by the $1$-dimensional example $(x^+,x^-,x^+,x^-)$, which minimizes the energy with fixed traces in $(-1,1)$ and has a quadruple point at $0$; clearly, this example can be lifted in any higher dimension. 

Second, by definition, the set $\mathcal{T}$ consists of points having $1$-dimensional blow-up limits. It may be tempting to infer that any $x_0 \in \mathcal{T}$ is a regular point; however, we can prove that $x_0$ is regular only under the additional assumption that $v_1v_2=v_3v_4\equiv 0$ in a neighborhood of $x_0$, and, even in this case, only up to a further singular set $\Sigma_A$ of lower dimension. The presence of $\Sigma_A$ is not a limitation of our proof, but a structural fact, as shown by the following statement:

\begin{theorem}\label{thm:Sigma_A non vuoto}
    Let $B_1 \subset \R^4$. There exists $\mf{v} \in \cM^{4,3}_{\loc}(B_1)$ such that:
    \begin{itemize}
        \item [($i$)] $\mathcal{T}=\mathcal{T}_A=\Sigma_A$ is the union of the three axes $x_2$, $x_3$ and $x_4$;
        \item[($ii$)] $\mathcal{S}$ is a relatively open $(N-2)$-dimensional subset of $\Gamma_{\mf{v}}^4$.
    \end{itemize}
\end{theorem}

This shows that $\mathcal{T}=\mathcal{T}_A$ may be entirely singular, and that the set $\mathcal{S}$ may be open and ``larger" than $\mathcal{T}$. These aspects mark striking differences with respect to the structure theorem in $\cM^k_{\loc}$: indeed, for functions in $\cM^{k}_{\loc}$, as a byproduct of our analysis, it is not difficult to check that regular points are precisely those for which a pair of components, say $(v_1,v_2)$, admits $1$-dimensional blow-up limits. 

Note also that in our example $\Sigma_A$ is $(N-3)$-dimensional, while in the general theorem we provide a $(N-2)$-dimensional bound. It is an open problem to determine whether $(N-2)$ is optimal or not.

Another problem that remains open is whether $\mathcal{T} \setminus \mathcal{T}_A$ is empty or not for elements in $\cM^{4,3}_{\loc}$, but we have some indications that this may not be the case. To be precise, in what follows we call \emph{extremal configuration} any function $\mf{v} \in H^1(\Omega,\Sigma_{4,3}) \cap C(\Omega, \Sigma_{4,3})$ satisfying all the extremality conditions of functions in $\cM^{4,3}(\Omega)$, without necessarily being minimizing (see Definition \ref{def: extremal} below). Then we have:

\begin{theorem}\label{thm:extremal conf controesempio R}
	There exists an extremal configuration in $B_1 \subset \R^2$ such that $\mathcal{T} \setminus \mathcal{T}_A=\{0\}$.
\end{theorem}

For this example, the origin is a \emph{branching point}, namely we have two smooth portions of the free boundary touching at $0$ in a tangential way. As far as we know, this is the first example of a branching point in a segregation problem; this remains true even without assuming minimality, as in \cite{TaTe12}. 

Finally, returning to Theorem \ref{thm:struttura L43}, we wish to discuss in more detail the properties of singular points in $\mathcal{S}$. We distinguish three types of homogeneous extremal configurations.
\begin{itemize}
    \item[($i$)] We say that $\mf{w} \in \mathcal{B}_1$ if there is at least one segregated pair of components (namely a pair $(w_i,w_j)$ with $i \neq j$ such that $w_i w_j \equiv 0$), but the four indices cannot be partitioned into two segregated pairs.
\item[($ii$)] We say that $\mf{w} \in \mathcal{B}_2$ if the four indices can be partitioned into two segregated pairs.
\item[($iii$)] We say that $\mf{w} \in \mathcal{B}_3$ if there are no segregated pairs.
\end{itemize}
Then, we define
\[
\mathcal{S}_i:= \left\{x \in \mathcal{S}: \ \mathrm{Bl}(\mf{v},x) \subset \mathcal{B}_i\right\} \quad 
\text{and} 
 \quad 
\cS_{\mathrm{mix}}:= \mathcal{S} \setminus \left( \mathcal{S}_1 \cup \mathcal{S}_2 \cup \mathcal{S}_3\right).
\]
The latter is the set of points having at least two blow-up limits of different types. It is open whether \(S_{\rm mix}\) can be nonempty, we do not have any example of a ``mixed point", even for extremal configurations. Instead, in the plane, there are examples of homogeneous
extremal configurations in each of the three classes
\(\mathcal B_1\), \(\mathcal B_2\), and \(\mathcal B_3\) (see Remark \ref{rem: su sing 3 classi}).
The following theorem describes the admissible frequencies at points
of \(\mathcal S\). 
\begin{theorem}\label{thm:classification frequencies S 4-3}
    Let $\Omega \subset \R^2$ be a domain, $\mf{v} \in \cM^{4,3}_{\loc}(\Omega)$, and let $x_0 \in \mathcal{S}$. Then 
    \[
N(\mathbf v,x_0,0^+)
\in
\left\{\frac34,1\right\}
\cup \left\{\frac m4: \ m\in\mathbb N,\ m\ge6\right\}.
\]
Moreover:
    \begin{itemize}
        \item[($i$)] If $N(\mf{v},x_0,0^+) = 3/4$ or $N(\mf{v},x_0,0^+)=3/2$, then $x_0 \in \mathcal{S}_1$;
        \item[($ii$)] If $N(\mf v,x_0,0^+)=1$, then $x_0 \in \mathcal{S}_2$. Conversely, if $x_0\in \cS_2$, then for every $\mf{w} \in \mathrm{Bl}(\mf{v},x_0)$ up to a relabelling $w_1-w_2$ and $w_3-w_4$ have the same degree of homogeneity $N(\mf{v},x_0,0^+)$, and this degree is a positive integer;
        \item[($iii$)] If $x_0 \in \mathcal{S}_3$, then $N(\mf{v},x_0,0^+) \ge 7/4$.
    \end{itemize}
\end{theorem}

\begin{remark}\label{rem: sing M^43}
In light of the preceding results, and revisiting Remark~\ref{rem: sing M^k}, we see that the set of quadruple points of maps in $\cM^{4,3}_{\loc}$ has a considerably more complex structure than that of maps in $\cM^4_{\loc}$.
\end{remark}

\textbf{General strategy and structure of the paper.} A common ingredient in our analysis is a blow-up compactness
result valid for arbitrary \(d\) and \(k\).
Approximation by singularly perturbed minimizers provides uniform H\"older
bounds thanks to the known results in \cite{Giaretto2026}, while an explicit Lipschitz retraction onto \(\Sigma_{d,k}\)
allows us to pass minimality to the limit and obtain strong
\(H^1_{\mathrm{loc}}\) convergence.
This reduces key questions about regularity and free-boundary
structure to the analysis of homogeneous minimizing profiles. This idea was already present in \cite{SoTe2}, but here the relationship between minimality and singular perturbation is made even stronger, thanks to the equivalence result in Theorem \ref{thm:equality}.

In Section~\ref{sec:singular perturbation}, we introduce the singular perturbation approach to the study of energy minimizers, and establish the equivalence between the two
corresponding classes. Section~\ref{sec:preliminary} collects preliminary properties
of minimizing configurations, including the extremality conditions
and Almgren monotonicity formulae.
Section~\ref{sec:blow up} is devoted to blow-up analysis.
In Section~\ref{sec:free boundary reg}, we prove
Theorem~\ref{thm: nodal set} on the free boundary regularity in $\cM^k_{\loc}$.
In Section~\ref{sec:M4}, we investigate the non-minimality for $\cM^4_{\loc}$
of the homogeneous configuration of degree $2/3$.
In Section~\ref{sec:improvement regularity}, we prove the improved regularity results of
Theorems~\ref{thm: reg N=2},
and \ref{thm: reg N}, and the first part of Theorem \ref{thm: reg N=2 k=4}.
The second part (endpoint regularity in $\cM^4_{\loc}$, and optimality) is the content of Section \ref{sec: k=4}. Finally, Section~\ref{sec:4-3} is devoted to the free boundary analysis for functions in $\cM^{4,3}_{\loc}$, and contains the proofs of
Theorems~\ref{thm:struttura L43},
\ref{thm:Sigma_A non vuoto},
\ref{thm:extremal conf controesempio R}, and
\ref{thm:classification frequencies S 4-3}.

Throughout the paper, we use the standard notation $B_r(x_0)$ for the ball, and we set \(S_r(x_0):=\partial B_r(x_0)\). When \(x_0=0\), we omit the center from the notation. The letter $C$ denotes a positive constant which may change from line to line.

\section{Singular perturbation and local minimizers}\label{sec:singular perturbation}

In this section we show that every segregated local minimizer can be
obtained as a singular perturbation limit of solutions of suitable
non-segregated problems. This approach was already adopted in
\cite{SoTe2} (although there the fact that \emph{all} local minimizers
can be obtained in this way was only sketched) and in \cite{Giaretto2026} (where such an approximation procedure is made explicit). Here we prove the
stronger statement that the classes of local minimizers and of such
singular perturbation limits coincide.

We first introduce the definition in detail. Let \(M>0\) and
\(f_i:\Omega\times\R\rightarrow\R\) be bounded Carath\'eodory
functions: \(x\mapsto f_i(x,s)\) is measurable for every \(s\in\R\),
and \(s\mapsto f_i(x,s)\) is continuous for almost every \(x\in\Omega\).
Set
\[
 F_i(x,s)=\int_0^s f_i(x,t)\,dt,\qquad
 \mf{f}=(f_1,\ldots,f_d).
\]
For any \(\mf{u}\in H^1(\Omega,\R^d)\), define
\begin{equation}\label{eq:functional}
 \begin{split}
 J_{M,\mf f}(\mf{u},\Omega)
 ={}E(\mf{u},\Omega)
 +\frac M2\int_\Omega\sum_{I\in\cI_{d,k}}
                     \prod_{i\in I}u_i^2\,dx-\sum_{i=1}^d\int_\Omega F_i(x,u_i)\,dx,
 \end{split}
\end{equation}
with value \(+\infty\) if the interaction term is not integrable.
For convenience, we write
\[
 P_{d,k}(y)=\sum_{I\in\cI_{d,k}}\prod_{i\in I}y_i^2.
\]

\begin{definition}\label{def:L}
Let \(\Omega\) be a bounded \(C^1\) domain.
The class \(\cL^{d,k}(\Omega)\) consists of the maps
\(\mf{v}\in H^1(\Omega,\R^d)\), \(\mf{v}\not\equiv\mf{0}\), with the
following property. For every \(\varepsilon>0\) there exist sequences
\(M_n\rightarrow+\infty\),
\(\mf{f}_n=(f_{1,n},\ldots,f_{d,n})\), and
\[
 \mf{v}_n\in H^1(\Omega,\R^d)
       \cap C(\overline\Omega,[0,+\infty)^d),
 \qquad v_{i,n}\ge0\quad\text{in }\Omega,\quad i=1,\ldots,d,
\]
such that \(f_{i,n}:\Omega\times\R\rightarrow\R\) are
Carath\'eodory functions satisfying
\[
 \norm{\mf{f}_n}_\infty
 :=\max_{1\le i\le d}
   \operatorname*{ess\,sup}_{x\in\Omega}\sup_{s\in\R}|f_{i,n}(x,s)|
 \le\varepsilon.
\]
Writing \(F_{i,n}(x,s)=\int_0^s f_{i,n}(x,t)\,dt\), we require:
\begin{enumerate}[label=\textup{(\roman*)}]
 \item\label{item:min}
 \(J_{M_n,\mf{f}_n}(\mf{v}_n,\Omega)<+\infty\), and
 \[
 J_{M_n,\mf{f}_n}(\mf{v}_n,\Omega)
 \le J_{M_n,\mf{f}_n}(\mf{w},\Omega)
 \]
 for every \(\mf{w}\in H^1(\Omega,\R^d)\) with
 \(\mf{w}-\mf{v}_n\in H_0^1(\Omega,\R^d)\).
 \item\label{item:conv}
 \(\mf{v}_n\rightarrow\mf{v}\) strongly in \(H^1(\Omega,\R^d)\)
 and uniformly on \(\overline\Omega\).
 \item\label{item:vanish}
 The interaction and reaction terms satisfy
 \begin{equation}\label{eq:vanishing-interaction}
 M_n\int_\Omega\sum_{I\in\cI_{d,k}}
          \prod_{i\in I}v_{i,n}^2\,dx\rightarrow0
 \end{equation}
 and, for every \(i=1,\ldots,d\),
 \begin{equation}\label{eq:vanishing-reaction}
 \int_\Omega F_{i,n}(x,v_{i,n})\,dx\rightarrow0,\qquad
 \norm{f_{i,n}(\cdot,v_{i,n})}_{L^\infty(\Omega)}\rightarrow0.
 \end{equation}
\end{enumerate}
Uniform convergence in \textup{(ii)} gives
\(\mf{v}\in C(\overline\Omega,[0,+\infty)^d)\).

For a general domain \(\Omega\subset\R^N\), the class
\(\cL_{\loc}^{d,k}(\Omega)\) consists of the nontrivial maps
\(\mf{v}\in H^1_{\loc}(\Omega,\R^d)\cap C(\Omega,\R^d)\) such that
\(\mf{v}|_\omega\in\cL^{d,k}(\omega)\) for every bounded \(C^1\)
domain \(\omega\ssubset\Omega\).

For a bounded \(C^1\) domain \(D\) and
\(\bs{\psi}\in\Lip(\overline D,\Sigma_{d,k})\), we define
\(\cL_{\bs{\psi}}^{d,k}(D)\) by requiring, in addition, that for every
\(\varepsilon>0\) the sequences above can be chosen with
\begin{equation}\label{eq:L-fixed-trace}
 \mf{v}_n-\bs{\psi}\in H_0^1(D,\R^d)\qquad\text{for every }n.
\end{equation}
Strong \(H^1\) convergence then implies
\(\mf{v}-\bs{\psi}\in H_0^1(D,\R^d)\).
When \(d=k\), we write \(\cL^k=\cL^{k,k}\), and similarly for the
local and fixed-trace classes.
\end{definition}

\begin{remark}
The definitions of the classes \(\mathcal M^{d,k}\) and
\(\mathcal L^{d,k}\), including their local and fixed-trace versions,
also cover \(k=2\), corresponding to total segregation.
\end{remark}

\begin{remark}\label{rmk:nontriviality}
Both local classes, $\cM_{\loc}^{d,k}$ and $\cL_{\loc}^{d,k}$, use the same nontriviality convention: the
restriction to every relatively compact \(C^1\) domain is nonzero.
All the arguments also hold if the zero map is included in both
definitions.
\end{remark}

The main result of this section is the following.

\begin{theorem}\label{thm:equality}
For every domain \(\Omega\subset\R^N\),
\begin{equation}\label{eq:local-equality}
 \cM_{\loc}^{d,k}(\Omega)=\cL_{\loc}^{d,k}(\Omega),
\end{equation}
where Sobolev maps on the left are identified with their continuous
representatives, whose existence is part of the conclusion.
Moreover, for every bounded \(C^1\) domain \(D\) and every
\(\bs{\psi}\in\Lip(\overline D,\Sigma_{d,k})\),
\begin{equation}\label{eq:fixed-trace-equality}
 \cM_{\bs{\psi}}^{d,k}(D)=\cL_{\bs{\psi}}^{d,k}(D).
\end{equation}
\end{theorem}

\subsection{From singularly perturbed limits to minimizers}

In this subsection, we show the inclusion $\cL^{d,k}\subseteq\cM^{d,k}$. For \(y\in\R^d\), we define
\begin{equation}\label{eq:retraction}
 \tau_k(y)=\max_{I\in\cI_{d,k}}\min_{i\in I}y_i^+,\qquad
 \Pi_i(y)=(y_i^+-\tau_k(y))^+.
\end{equation}
The number \(\tau_k(y)\) is the \(k\)-th largest component of \(y^+\).
Thus at most \(k-1\) components are strictly larger than \(\tau_k(y)\). Note also that \(\tau_k(y)=0\) whenever \(y\in\Sigma_{d,k}\).

\begin{lemma}\label{lem:retraction}
The map \(\Pi:\R^d\rightarrow\Sigma_{d,k}\) is a globally Lipschitz
retraction, with
\begin{equation}\label{eq:retraction-properties}
 \Pi(y)=y\quad \forall y\in\Sigma_{d,k},\quad \text{and} \quad
 0\le\Pi_i(y)\le y_i\quad \forall y\in[0,+\infty)^d.
\end{equation}
Moreover, if \(\mf{z}_n\rightarrow\mf{z}\) strongly in \(H^1(D,\R^d)\),
then \(\Pi(\mf{z}_n)\rightarrow\Pi(\mf{z})\) strongly in
\(H^1(D,\R^d)\).
\end{lemma}

\begin{proof}
The Lipschitz continuity follows from the finite composition of
positive part, minimum, and maximum.

For the strong Sobolev continuity, we first recall that
\(h_n\rightarrow h\) in \(H^1(D)\) implies
\(h_n^+\rightarrow h^+\) in \(H^1(D)\). Absolute value, minimum, and maximum are then strongly continuous in
\(H^1\), by
\[
 |h|=2h^+-h,\qquad
 \min(h,g)=\frac{h+g-|h-g|}{2},\qquad
 \max(h,g)=\frac{h+g+|h-g|}{2}.
\]
Their finite composition in \eqref{eq:retraction} proves the claim.
\end{proof}

\begin{proposition}\label{prop:L-to-M}
For every bounded \(C^1\) domain \(D\),
\(\cL^{d,k}(D)\subseteq\cM^{d,k}(D)\).
\end{proposition}

\begin{proof}
Let \(\mf{v}\in\cL^{d,k}(D)\).
By \eqref{eq:vanishing-interaction}, we have
\(\int_D P_{d,k}(\mf{v}_n)\,dx\rightarrow0\).
Almost everywhere convergence and Fatou's lemma give
\(P_{d,k}(\mf{v})=0\) almost everywhere. Hence
\(\mf{v}\in H^1(D,\Sigma_{d,k})\).

Now, at first let us take \(\mf{w}\in H^1(D,\Sigma_{d,k})\) such that \(\mf{w}=\mf{v}\)
outside a compact set \(K\ssubset D\).
We choose \(\eta\in C_c^\infty(D)\), \(0\le\eta\le1\), equal to one on
a neighbourhood of \(K\); and, for a fixed \(\varepsilon>0\), we take the
sequences in Definition~\ref{def:L} and set
\begin{equation}\label{eq:recovery}
 \mf{z}_n=\mf{v}_n+\mf{w}-\mf{v},\qquad
 \mf{w}_n=(1-\eta)\mf{v}_n+\eta\Pi(\mf{z}_n).
\end{equation}
Then \(\mf{w}_n\ge0\) (since both $\mf{v}_n \ge 0$ and $\Pi(\mf{z}_n) \ge 0$) and
\(\mf{w}_n-\mf{v}_n\in H_0^1(D,\R^d)\).
Since \(\mf{z}_n\rightarrow\mf{w}\) strongly in \(H^1\),
Lemma~\ref{lem:retraction} gives
\[
 \mf{w}_n\rightarrow(1-\eta)\mf{v}+\eta\mf{w}
 =\mf{w}\quad\text{strongly in }H^1(D,\R^d).
\]
On \(\{\eta=1\}\), the vector \(\mf{w}_n=\Pi(\mf{z}_n)\) stays in $\Sigma_{d,k}$.
On \(\{\eta<1\}\), we have \(\mf{w}=\mf{v}\), so that
\[
 0\le w_{i,n}
 =(1-\eta)v_{i,n}+\eta\Pi_i(\mf{v}_n)\le v_{i,n}.
\]
Therefore, for every \(I\in\cI_{d,k}\),
\[
 \prod_{i\in I}w_{i,n}^2\le\prod_{i\in I}v_{i,n}^2
 \quad\text{almost everywhere in }D,
\]
and, in particular, \(\mf{w}_n\) has lower interaction energy with respect to the one of $\mf{v}_n$. Therefore, the minimality of $\mf{v}_n$ for $J_{M_n,\mathbf{f}_n}(\cdot\,D)$ yields
\[
 E(\mf{v}_n,D)
 \le E(\mf{w}_n,D)
 +\sum_{i=1}^d\int_D
      [F_{i,n}(x,v_{i,n})-F_{i,n}(x,w_{i,n})]\,dx.
\]
Since by assumption the primitives are Lipschitz in their second
variable for almost every \(x\), with Lipschitz constant $\varepsilon$, passing to the limit we deduce that
\[
 E(\mf{v},D)\le E(\mf{w},D)
       +\varepsilon\sum_{i=1}^d\norm{w_i-v_i}_{L^1(D)},
\]
and taking \(\varepsilon\downarrow0\) proves the minimality of $\mf{v}$ for all competitors $\mf{w}$ such that $\mf{w}=\mf{v}$ outside a compact set of $D$.

Finally, let \(\mf{w}\in H^1(D,\Sigma_{d,k})\) satisfy
\(\mf{w}-\mf{v}\in H_0^1(D,\R^d)\).
Choose \(\bs{\varphi}_j\in C_c^\infty(D,\R^d)\) converging to
\(\mf{w}-\mf{v}\) in \(H^1\), and set
\(\mf{w}^{(j)}=\Pi(\mf{v}+\bs{\varphi}_j)\).
These maps are segregated, equal \(\mf{v}\) outside a compact subset
of \(D\), and converge strongly to \(\mf{w}\) in \(H^1\).
Thus, the previous argument gives \(E(\mf{v},D)\le E(\mf{w}^{(j)},D)\), and passage to the limit
proves \eqref{eq:constrained-minimality}.
\end{proof}

\subsection{Selecting a prescribed Sobolev minimizer}

We now prove the reverse inclusion for the local classes and for the classes with prescribed Lipschitz trace. The approximation of a segregated minimizer with fixed Lipschitz traces is already
contained in the proof of \cite[Corollary~1.11]{Giaretto2026}.
Here we adjust the argument to cover the local approximation: with respect to \cite{Giaretto2026}, in order to match our definition of $\mathcal{L}^{d,k}$ we need to include
arbitrarily small reactions, vanishing normalized primitives, and
interior domains without Lipschitz trace assumptions.

\begin{proposition}\label{prop:inclusion ML}
Let \(\mf{v}\in H^1_{\mathrm{loc}}(\Omega,\Sigma_{d,k})\) minimize
the Dirichlet energy among maps
with values in \(\Sigma_{d,k}\), with respect to compactly supported variations.
Then \(\mf{v}\) is continuous. For every bounded \(C^1\) domain \(D\ssubset\Omega\), there exist
\(M_n\to\infty\), reactions \(\mf{f}_n\), and nonnegative
minimizers \(\mf{u}_n\) of \(J_{M_n,\mf{f}_n}(\,\cdot\,,D)\)
among all \(H^1\) maps with their traces, such that
\begin{gather}
 \mf{u}_n\to\mf{v}\quad\text{strongly in }H^1(D,\R^d)
                  \text{ and uniformly on }\overline D,
 \qquad
 M_n\int_D P_{d,k}(\mf{u}_n)\,dx\to0,                 \label{eq:limits}\\
 \norm{\mf{f}_n}_{L^\infty(D\times\R)}\to0,\qquad
 \int_D|F_{i,n}(x,u_{i,n})|\,dx\to0
 \quad(i=1,\ldots,d).                                  \label{eq:small}
\end{gather}
Consequently, $\mathcal M_{\loc}^{d,k}(\Omega)\subseteq
 \mathcal L_{\loc}^{d,k}(\Omega)$.
\end{proposition}

\begin{proof}
Let $G$ be a bounded \(C^1\) domain with
\(\overline D\subset G\ssubset\Omega\).
The map \(\mf{v}|_G\) minimizes \(E(\,\cdot\,,G)\) among segregated maps with fixed
trace: every such competitor extends by \(\mf{v}\) to a compactly
supported variation in \(\Omega\). We first observe that each component \(v_i\) is weakly subharmonic
in \(\Omega\) (indeed, replacing $v_i$ with \((v_i -t\varphi)^+\), where $\varphi$ is a test function, gives an admissible competitor). 
Hence, the mean-value inequality for nonnegative subharmonic functions
ensures that \(v_i\in L^\infty_{\mathrm{loc}}(\Omega)\), and in particular each \(v_i\) is bounded on \(G\Subset\Omega\).

For \(0<\lambda\le1\), set
\[
 A_{\mf{v}}(\mf{u},G)
   =\frac12\sum_{i=1}^d\int_G\arctan\bigl((u_i-v_i)^2\bigr)\,dx
\]
and, following \cite[proof of Corollary~1.11]{Giaretto2026}, minimize
\begin{equation}\label{eq:selected-functional}
 \widetilde J_{M,\lambda}(\mf{u},G)
 =E(\mf{u},G)+\frac{M}{2}\int_G P_{d,k}(\mf{u})\,dx
       +\lambda A_{\mf{v}}(\mf{u},G)
 \quad\text{on }\mf{v}+H_0^1(G,\R^d).
\end{equation}
The existence of a minimizer and its nonnegativity follow from
\cite[proof of Proposition~1.10, pp.~11--12]{Giaretto2026}.
That proof uses only an \(H^1\) datum of finite energy, so it applies
here with datum \(\mf{v}\).
For this particular potential, componentwise truncation to
\([0,V]\), where \(V=\max_i\norm{v_i}_{L^\infty(G)}\), does not
increase \eqref{eq:selected-functional}. Thus the minimizers
\(\mf{u}_{M,\lambda}\) can be chosen with
\(0\le u_{M,\lambda,i}\le V\).
Comparison with \(\mf{v}\) gives
\begin{equation}\label{eq:comparison}
 E(\mf{u}_{M,\lambda},G)
 +\frac{M}{2}\int_G P_{d,k}(\mf{u}_{M,\lambda})\,dx
 +\lambda A_{\mf{v}}(\mf{u}_{M,\lambda},G)
 \le E(\mf{v},G).
\end{equation}

With the sign convention in \(J_{M,\mf{f}}\), the reactions and
their normalized primitives are
\begin{align}
 g_i^\lambda(x,s)
 &=-\lambda\frac{s-v_i(x)}{1+(s-v_i(x))^4},                 \label{eq:reaction}\\
 G_i^\lambda(x,s)
 &=\frac{\lambda}{2}
   \left[\arctan(v_i(x)^2)
          -\arctan\bigl((s-v_i(x))^2\bigr)\right].          \label{eq:primitive}
\end{align}
Hence \(\norm{\mf{g}^\lambda}_\infty\le\lambda\) and
\(|G_i^\lambda(x,s)|\le\pi\lambda/4\).
For \(s\ge0\), we also have
\(G_i^\lambda(x,s)\ge G_i^\lambda(x,-s)\) and
\(G_i^\lambda(x,s)\le\lambda s\).
These verify assumptions (A1) and (A2) of \cite{Giaretto2026},
with \(b=0\).
The normalized functional differs from
\eqref{eq:selected-functional} only by a constant independent of
\(\mf{u}\).

Now, let \(\lambda>0\) be fixed.
We apply \cite[Theorem~1.2]{Giaretto2026} to obtain uniform-in-$M$ interior estimates
of these bounded minimizers; their weak-solution property follows
as in \cite[Remark~1.1]{Giaretto2026}. As $M \to +\infty$, up to subsequences, the limit \(\mf{w}\) is segregated, has trace \(\mf{v}\)
on \(\partial G\), and is a weak \(H^1(G)\) limit by
\eqref{eq:comparison} and Poincar\'e's inequality.
Moreover, from \eqref{eq:comparison},
\[
 E(\mf{v},G)\le E(\mf{w},G)
 \le E(\mf{w},G)+\lambda A_{\mf{v}}(\mf{w},G)\le E(\mf{v},G),
\]
by lower semicontinuity and dominated convergence. Thus \(A_{\mf{v}}(\mf{w},G)=0\), so that \(\mf{w}=\mf{v}\)
almost everywhere in \(G\). By the interior H\"older estimates above,
the convergence to \(\mf{w}\) is locally uniform. Thus \(\mf{w}\) is the unique continuous representative
of \(\mf{v}\) in \(G\).
As \(G\) varies, these representatives agree on
overlapping subdomains and define a continuous representative of \(\mf{v}\) in
\(\Omega\).

Again by \eqref{eq:comparison}, the Dirichlet energies converge and
the scaled interaction tends to zero. Consequently, 
\[
 \mf{u}_{M,\lambda}\to\mf{v}
 \quad\text{strongly in }H^1(G,\R^d)
       \text{ and in }C^0_{\loc}(G,\R^d),\qquad
 M\int_G P_{d,k}(\mf{u}_{M,\lambda})\,dx\to0
\]
as \(M\to\infty\), with \(\lambda\) fixed.

Choose \(\lambda_n\downarrow0\).
For each fixed \(\lambda_n\), we choose \(M_n\ge n\) sufficiently
large that
\[
 \norm{\mf{u}_{M_n,\lambda_n}-\mf{v}}_{H^1(G)}
 +\norm{\mf{u}_{M_n,\lambda_n}-\mf{v}}_{C(\overline D)}
 +M_n\int_G P_{d,k}(\mf{u}_{M_n,\lambda_n})\,dx
 <\frac1n.
\]
We restrict these maps and the reactions
\(\mf{g}^{\lambda_n}\) to \(D\), and denote them by
\(\mf{u}_n,\mf{f}_n\).
Each restriction is a minimizer with its own trace on \(D\), since
each fixed-trace competitor extends by
\(\mf{u}_{M_n,\lambda_n}\) to \(G\).
This proves \eqref{eq:limits}. Moreover,
\[
 \norm{\mf{f}_n}_\infty\le\lambda_n,\qquad
 \int_D|F_{i,n}(x,u_{i,n})|\,dx
       \le\frac{\pi\lambda_n}{4}|D|\to0.
\]
The evaluated reactions also vanish uniformly, since
\(\norm{f_{i,n}(\cdot,u_{i,n})}_\infty\le\lambda_n\).
For each prescribed \(\varepsilon>0\), discard finitely many
terms to ensure \(\norm{\mf{f}_n}_\infty\le\varepsilon\).
These are exactly the required approximation properties.
\end{proof}

\begin{remark}
The ``fixed selection coefficient" approximation in \cite{Giaretto2026} suffices to recover the
prescribed minimizer. Our extra condition on normalized primitives
requires a further choice: with \(\lambda>0\) fixed,
\[
 \int_G G_i^\lambda(x,u_{M,\lambda,i})\,dx
 \rightarrow
 \frac{\lambda}{2}\int_G\arctan(v_i^2)\,dx,
\]
which generally is not zero. The above diagonalization
\(\lambda_n\downarrow0\), followed by a sufficiently large choice
of \(M_n\), resolves this and makes the reactions globally
arbitrarily small. Additive constants in the potentials have no
effect on the minimizers considered in \cite{Giaretto2026}.
\end{remark}

\begin{proof}[Proof of Theorem \ref{thm:equality}]
The local part is a direct consequence of 
Propositions~\ref{prop:L-to-M} and \ref{prop:inclusion ML}. For the fixed-trace assertion, the inclusion \(\mathcal L^{d,k}_{\boldsymbol{\psi}}(D)\subseteq\mathcal M^{d,k}_{\boldsymbol{\psi}}(D)\) follows from Proposition~\ref{prop:L-to-M} and \eqref{eq:L-fixed-trace}. For the reverse inclusion, we carry out the same selection argument as in Proposition \ref{prop:inclusion ML} directly on \(D\), minimizing \eqref{eq:selected-functional} in \(\boldsymbol{\psi}+H^1_0(D,\mathbb R^d)\). Since \(\boldsymbol{\psi}\) is Lipschitz, \cite[Theorem~1.4]{Giaretto2026} gives uniform convergence on \(\overline D\) along a subsequence for each fixed \(\lambda>0\). The same diagonal choice of \(\lambda_n\downarrow0\) and \(M_n\to\infty\) yields the required approximation with trace \(\boldsymbol{\psi}\).
\end{proof}

\begin{remark}\label{rem: vale per k =2}
    The proofs of Propositions~\ref{prop:L-to-M} and \ref{prop:inclusion ML} also apply when \(k=2\) (
using \cite[Theorem~1.2]{STTZ16}
for the interior H\"older estimate in Proposition~\ref{prop:inclusion ML}).
Hence the local identity \eqref{eq:local-equality} holds for \(k=2\) as well.
\end{remark}

	\section{Preliminary properties of functions in $\cM^{d,k}_{\loc}(\Omega)$}
\label{sec:preliminary}

We collect here the regularity properties, extremality conditions, and
monotonicity formulae needed in the sequel. Throughout this section,
$\Omega\subset\mathbb R^N$ is a domain and $d\ge k\ge3$. The equivalence
$\cM_{\loc}^{d,k}(\Omega)=\cL_{\loc}^{d,k}(\Omega)$, established in the
previous section, allows us to regard each local Dirichlet minimizer
as a limit of minimizers of the singularly perturbed energies. We shall use this approximation framework to
establish the Almgren monotonicity formulae. For arguments involving
admissible local competitors, we may instead invoke the equivalent
Dirichlet-minimizing characterization.

We first recall the properties inherited from \cite{Giaretto2026}.
The uniform H\"older estimates and convergence theorem
\cite[Theorem 1.2]{Giaretto2026}, together with the extremality
conditions in \cite[Corollary 1.11]{Giaretto2026}, yield the following
facts for every $\mf v\in\cM_{\loc}^{d,k}(\Omega)$:
\begin{enumerate}
    \item $\mf v\in C^{0,\alpha}_{\loc}(\Omega,\mathbb R^d)$ for every
    $\alpha\in(0,\nu(k,N))$, where
    $\nu(k,N) \in (0,2/k]$ depends only on $k$ and $N$.
    \item Every component $v_i$ is harmonic in its positivity set
    $\{v_i>0\}$, for $i=1,\ldots,d$.
    \item The partial segregation constraint holds pointwise:
    \[
      \prod_{i\in I}v_i=0
      \qquad\text{in }\Omega
      \quad\text{for every }I\in\cI_{d,k}.
    \]
    \item The domain-variation (local Pohozaev) identity holds:
    \begin{equation}\label{eq:pohozaev id}
\int_{S_r(x_0)}\sum_{i=1}^d|\nabla v_i|^2\,d\sigma
=\frac{N-2}{r}\int_{B_r(x_0)}\sum_{i=1}^d|\nabla v_i|^2\,dx
+2\int_{S_r(x_0)}\sum_{i=1}^d|\partial_\nu v_i|^2\,d\sigma.
\end{equation}
    for every $x_0 \in \Omega$ and almost every $r>0$ such that
    $\overline{B_r(x_0)}\subset\Omega$.
    \item The approximating minimizers can be chosen to converge to \(\mathbf v\)
in \(C^{0,\alpha}_{\mathrm{loc}}(\Omega,\mathbb R^d)\) for every
\(\alpha\in(0,\nu(k,N))\).
\end{enumerate}

These properties motivate the following
\begin{definition}\label{def: extremal}
    A nonnegative function $\mf v\in H^1_{\loc}(\Omega,\R^d)$ is said to be \emph{$(d,k)$ extremal} if it satisfies conditions (1)-(4) above.    
\end{definition}
Clearly, elements in this class may \emph{not} belong to $\cM_{\loc}^{d,k}(\Omega)$.

We next record a localization property and then discuss the monotonicity of the Almgren quotient, at first for the perturbed systems and subsequently for
their segregated limits. This provides the basic tools for
analyzing the nodal sets.

Regarding the localization property, if some components of a minimizer are strictly positive at a point,
the remaining components satisfy a lower-order segregation constraint
in a neighborhood of that point; it is useful to point out that the latter are still energy minimizing locally.

\begin{lemma}\label{lemma:positive implies remainings are minimal}
Let $\mf v\in\cM_{\loc}^{d,k}(\Omega)$ and $x_0\in\Omega$ be such that
$m(x_0)\leq d-1$. Set
\[
I(x_0):=\{i\in\{1,\ldots,d\}:v_i(x_0)=0\}.
\]
Then there exists $r>0$ such that
\[
\tilde{\mf v}:=(v_i)_{i\in I(x_0)}
\in\cM^{m(x_0),k-d+m(x_0)}(B_r(x_0)),
\]
provided that $k-d+m(x_0)\geq2$ and
$\tilde{\mf v}\not\equiv0$.
If $k-d+m(x_0)=1$, then $\tilde{\mf v}\equiv0$
in $B_r(x_0)$.
\end{lemma}

\begin{proof}
Up to relabeling, assume that $I(x_0)=\{1,\ldots,m\}$,
where $m=m(x_0)$, and that $v_j(x_0)>0$ for
$j=m+1,\ldots,d$. By continuity, there exists $r>0$
such that these components remain positive in $B_r(x_0)$.

The $k$-wise segregation condition then implies that
$(v_1,\ldots,v_m)$ satisfies the
$(k-d+m)$-wise segregation constraint in $B_r(x_0)$: indeed, if at most $k-1$ components of $(v_1,\dots,v_d)$ can be positive at each point of $B_r(x_0)$, and we already know that the $d-m$ components $v_{m+1},\dots,v_d$ are positive there, then at most $k-1-(d-m)$ components of $(v_1,\dots,v_m)$ can be positive at each point of $B_r(x_0)$; namely $(v_1,\dots,v_m) \in H^1(B_r(x_0),\Sigma_{m,k-d+m})$. In particular, if $k-d+m=1$, all these components
vanish identically. Otherwise, let $\tilde{\mf w}$ be any admissible
competitor for $\tilde{\mf v}$ in $B_r(x_0)$.
Then
\[
\mf w:=(\tilde{\mf w},v_{m+1},\ldots,v_d)
\]
is an admissible competitor for $\mf v$.
Since $\mf v\in\cM_{\loc}^{d,k}(\Omega)$,
minimality yields
\[
\int_{B_r(x_0)}\sum_{i=1}^m|\nabla v_i|^2\,dx
\leq
\int_{B_r(x_0)}\sum_{i=1}^m|\nabla \tilde w_i|^2\,dx. \qedhere
\]
\end{proof}

\subsection{Almgren monotonicity formulae}
	
	Let $\Omega \subset \R^N$ be a domain, $M>0$, and let $\mf{v} \in H^1_{\loc}(\Omega,\R^d) \cap C(\Omega,\R^d)$, $\mf{v} \not \equiv 0$, satisfy
	\begin{equation}\label{eq:sistema interazione M}
		\begin{cases}
			\displaystyle \Delta v_i = M v_i \sum_{\substack{J \subseteq [d] \setminus \{i\} \\ |J| = k-1}}\prod_{j \in J} v_j^2 & \text{in $\Omega$} \\
			v_i \ge 0 & \text{in $\Omega$},
		\end{cases} \quad i\in \{1,\dots,d\}
	\end{equation}
(here and in what follows, we denote by $[d]$ the set $\{1,\dots,d\}$). For $x_0 \in \Omega$ and $r \in (0,\dist(x_0,\pa \Omega))$, we define
	\[
	\begin{split}
		D(\mf{v},x_0,r) &:= \frac{1}{r^{N-2}} \int_{B_r(x_0)} \bigg(\sum_{i=1}^d |\nabla v_i|^2 + M\sum_{I\in \mathcal{I}_{d,k}}\prod_{j\in I} v_j^2\bigg)\,dx \\
		H(\mf{v},x_0,r) &:= \frac{1}{r^{N-1}} \int_{S_r(x_0)} \sum_{i=1}^d v_i^2\,d\sigma \qquad
		N(\mf{v},x_0,r) := \frac{D(\mf{v},x_0,r)}{H(\mf{v},x_0,r)}.
	\end{split}
	\]
	By standard elliptic theory, any locally bounded $\mf{v}$ solving \eqref{eq:sistema interazione M} is smooth, and any non-trivial component is strictly positive by the maximum principle. Therefore, $H(\mf{v},x_0,r)>0$ whenever defined, and $D$, $H$, and $N$ are absolutely continuous with respect to $r$. Moreover,
	\beq\label{E =H'}
	D(\mf{v},x_0,r) \le \frac{1}{r^{N-2}} \int_{B_r(x_0)} \bigg(\sum_{i=1}^d |\nabla v_i|^2 + k M\sum_{I\in \mathcal{I}_{d,k}}\prod_{j\in I} v_j^2\bigg)\,dx = \frac{1}{r^{N-2}} \int_{S_r(x_0)} \sum_{i=1}^d v_i \partial_\nu v_i\,d\sigma,
	\eeq
	by the divergence theorem. The following Pohozaev identity can be obtained by multiplying each equation in \eqref{eq:sistema interazione M} by $\nabla v_i(x)\cdot (x-x_0)$, integrating by parts and summing over $i$: for every $x_0 \in \Omega$ and $r \in (0, \dist(x_0,\pa \Omega))$,
		\[
		\begin{split}
			r \int_{S_r(x_0)} \Big( \sum_{i=1}^d |\nabla v_{i}|^2 + & M \sum_{I\in \mathcal{I}_{d,k}}\prod_{j\in I} v_j^2 \Big)d\sigma = (N-2)\int_{B_r(x_0)} \sum_{i=1}^d |\nabla v_{i}|^2\,dx \\
			&+ N \int_{B_r(x_0)} M \sum_{I\in \mathcal{I}_{d,k}}\prod_{j\in I} v_j^2\,dx + 2r \int_{S_r(x_0)} \sum_{i=1}^d (\pa_\nu v_{i})^2\,d\sigma.
		\end{split}
		\]
	The following result can be proved as in \cite[Proposition 2.2]{SoTe2}.
	\begin{proposition}\label{prop: almgren sistema interaz M}
		Let $\mf{v} \not \equiv 0$ satisfy \eqref{eq:sistema interazione M} for some $M>0$. For every $x_0 \in \Omega$, the function $N(\mf{v},x_0,\,\cdot)$ is monotone non-decreasing. Moreover,
		\beq\label{stima res N}
		\int_{r_0}^r \frac{2}{s^{N-1}H(\mf{v},x_0,s)} \int_{B_s(x_0)} M \sum_{I\in \mathcal{I}_{d,k}}\prod_{j\in I} v_j^2\,dx \, ds \le N(\mf{v},x_0,r) 
		\eeq
		for every $0<r_0<r <\dist(x_0,\pa \Omega)$, and
		\beq\label{der H}
		\frac{d}{dr} \log H(\mf{v},x_0,r) = \frac{2}{r} N(\mf{v},x_0,r) + \frac{2(k-1)}{r^{N-1}H(\mf{v},x_0,r)} \int_{B_r(x_0)} M \sum_{I\in \mathcal{I}_{d,k}}\prod_{j\in I} v_j^2\,dx
		\eeq
	\end{proposition}
	
	We also collect the following consequences:
	
	\begin{lemma}\label{lem: doubling eq sistema interazione M}
		Let $\mf{v}\neq \bs 0$ be a solution of \eqref{eq:sistema interazione M} for some $M>0$.
		\begin{itemize}
			\item[($i$)] Suppose that $N(\mf{v},x_0,r_0) \ge \alpha$. Then, for every $r_0 \le r_1 <r_2$
			\[
			\frac{H(\mf{v},x_0,r_2)}{r_2^{2\alpha}} \ge \frac{H(\mf{v},x_0,r_1)}{r_1^{2\alpha}}
			\]
			\item[($ii$)] Suppose that $N(\mf{v},x_0,r_0) \le \gamma$. Then, for every $0<r_1<r_2 \le r_0$
			\[
			\frac{H(\mf{v},x_0,r_2)}{r_2^{2\gamma}} \le e^{(k-1)\gamma} \frac{H(\mf{v},x_0,r_1)}{r_1^{2\gamma}}. 
			\]
		\end{itemize}
		Furthermore, if $\mf v$ satisfies \eqref{eq:sistema interazione M} in $\R^N$, then
		\begin{itemize}
			\item[($iii$)] If $|\mf{v}(x)| \le C(1+|x|^\gamma)$ for every $x \in \R^N$, for some $\gamma>0$, then $N(\mf{v},x_0,r) \le \gamma$ for every $x_0 \in \R^N$ and $r>0$.
			\item[($iv$)] $N(\mf{v},x_0,r) = 0$ for some $x_0 \in \R^N$ and $r>0$ if and only if at least $d-k+1$ components of $\mf v$ vanish identically.
		\end{itemize}
	\end{lemma}
	
	\begin{proof}
		The proof follows the argument of \cite[Lemmas 2.3, 2.4]{SoTe2}. The only difference concerns part $(iv)$: if $N(\mf v,x_0,r)=0$, then $\mf v$ is constant in $B_r(x_0)$, therefore by \eqref{eq:sistema interazione M}
		$$
		\prod_{j \in J} v_j\equiv 0 \quad \text{in } B_r(x_0) \quad \forall J\subset [d], \, |J|=k.
		$$
		Therefore, at least $d-k+1$ components of $\mf v$ vanish identically in $B_r(x_0)$, and by the strong maximum principle on the whole $\R^N$. Conversely, this implies that all the other components are nonnegative harmonic functions, thus constants, whence $N(\mf v,x_0,r)=0$ for every $r>0$ and $x_0\in \R^N$.
	\end{proof}
	
	Finally, we focus on functions in $\mathcal{M}_{\loc}^{d,k}(\Omega)$, with $\Omega\subset \R^N$ any domain. Similarly to \cite{SoTe2,NoTaTeVe, STTZ16}, we can show that such functions inherit from the approximating sequence the validity of an Almgren-type monotonicity formula. 
	
	For $x_0 \in \Omega$ and $r \in (0,\dist(x_0,\pa \Omega))$, we define
	\begin{equation}\label{eq:def almgren segr}
	\begin{split}
		D(\mf{v},x_0,r) &:= \frac{1}{r^{N-2}} \int_{B_r(x_0)} \sum_{j=1}^d |\nabla v_j|^2 \,dx \\
		H(\mf{v},x_0,r) &:= \frac{1}{r^{N-1}} \int_{S_r(x_0)} \sum_{j=1}^d v_j^2\,d\sigma\\
		N(\mf{v},x_0,r) &:= \frac{D(\mf{v},x_0,r)}{H(\mf{v},x_0,r)} \quad \text{if } H(\mf{v},x_0,r) > 0.
	\end{split}
	\end{equation}
	
	\begin{proposition}\label{prop:almgren segregated}
		Let $\mf{v} \in \mathcal{M}^{d,k}_{\loc}(\Omega)$. For every $x_0 \in \Omega$, the function $N(\mf{v},x_0,\,\cdot)$ is well defined for every $r \in (0, \dist(x_0,\pa \Omega))$, absolutely continuous, and monotone non-decreasing. Moreover,
		\beq\label{der H seg}
		\frac{d}{dr} \log H(\mf{v},x_0,r) = \frac{2}{r} N(\mf{v},x_0,r), 
		\eeq
		and $N(\mf{v},x_0,r)=\gamma$ for every $r \in (r_0,r_1)$ if and only if $\mf{v}$ is $\gamma$-homogeneous with respect to $x_0$ in the annulus $A_{r_0,r_1}(x_0) :=B_{r_1}(x_0) \setminus \overline{B_{r_0}(x_0)}$.
	\end{proposition}
	
	\begin{proof}
The proof follows the argument of \cite[Proposition 2.5]{SoTe2}, having observed that any minimizer satisfies \eqref{eq:pohozaev id}. 
	\end{proof}
	
	The following lemmas can be proved as in \cite[Lemmas 2.6, 2.7]{SoTe2}
	\begin{lemma}\label{lemma:doubling property segregated}
		Let $\mf{v} \in \mathcal{M}^{d,k}_{\loc}(\Omega)$, $x_0\in \Omega$ and the quantities $r_i$ below are such that $r_i\in (0,\dist(x_0,\partial\Omega))$.
		\begin{itemize}
			\item[($i$)] Suppose that $N(\mf{v},x_0,r_0) \ge \alpha$. Then, for every $r_0 \le r_1 <r_2$
			\[
			\frac{H(\mf{v},x_0,r_2)}{r_2^{2\alpha}} \ge \frac{H(\mf{v},x_0,r_1)}{r_1^{2\alpha}}
			\]
			\item[($ii$)] Suppose that $N(\mf{v},x_0,r_0) \le \gamma$. Then, for every $0<r_1<r_2 \le r_0$
			\[
			\frac{H(\mf{v},x_0,r_2)}{r_2^{2\gamma}} \le \frac{H(\mf{v},x_0,r_1)}{r_1^{2\gamma}}. 
			\]
		\end{itemize}
        Furthermore, if $\mf{v} \in \mathcal{M}_{\loc}^{d,k}(\R^N)$ and $|\mf{v}(x)| \le C(1+|x|^\gamma)$ for every $x \in \R^N$, for some $\gamma>0$, then $N(\mf{v},x_0,r) \le \gamma$ for every $x_0 \in \R^N$ and $r>0$.
	\end{lemma}
    
	\subsection{First properties of the nodal set}
We now establish several properties of the sets $\Gamma_{\mf{v}}^j$. 

\begin{lemma}\label{lemma:Gamma^k int vuoto}
Let $\mf v\in\cM_{\loc}^{d,k}(\Omega)$. Then $\Gamma_{\mf v}^d$
has empty interior and is relatively closed in $\Omega$.
Moreover, the map
\[
x_0\in\Gamma_{\mf v}\mapsto N(\mf v,x_0,0^+)
\]
is upper semicontinuous.
\end{lemma}
\begin{proof}
If $x_0\in\Gamma_{\mf v}^d$, Proposition~\ref{prop:almgren segregated}
ensures that $H(\mf v,x_0,r)>0$ at every admissible radius;
thus no neighborhood of $x_0$ can be contained in $\Gamma_{\mf v}^d$.
The latter set is closed by continuity of $\mf v$.
Finally, monotonicity gives
\[
N(\mf v,x_0,0^+)=\inf_{r>0}N(\mf v,x_0,r),
\]
where the infimum is taken over admissible radii. Since the frequency
is continuous in the center at every fixed positive radius, its
pointwise infimum is upper semicontinuous on $\Gamma_{\mf v}$.
\end{proof}

We now establish a crucial lower bound for the frequency at points with maximal multiplicity.
\begin{lemma}\label{lem: N >=}
Let $\mf v\in\cM_{\loc}^{d,k}(\Omega)$ and $x_0\in\Omega$.
Then:
\begin{enumerate}
\item[(i)] If $x_0\in \Gamma_{\mf v}^d$, then
$N(\mf v,x_0,0^+)\geq \nu(k,N)$.
\item[(ii)] If $\mf v(x_0)\neq0$, then
$N(\mf v,x_0,0^+)=0$.
\end{enumerate}
\end{lemma}

\begin{proof}
\emph{(i)} Suppose by contradiction that
$N(\mf v,x_0,0^+)<\nu(k,N)$. Then there exist
$\alpha<\nu(k,N)$, $\varepsilon>0$ and $\bar r>0$
such that
\[
N(\mf v,x_0,r)\leq\alpha-\varepsilon
\qquad\text{for every }r\in(0,\bar r].
\]
Thus, by Lemma \ref{lemma:doubling property segregated},
\[
H(\mf v,x_0,r)\geq
\frac{H(\mf v,x_0,\bar r)}
{\bar r^{2(\alpha-\varepsilon)}}
r^{2(\alpha-\varepsilon)}
=Cr^{2(\alpha-\varepsilon)}
\]
for every such $r$. On the other hand, since
$\mf v(x_0)=0$ and $\mf v\in C^{0,\alpha}(\Omega)$,
we also have
\[
H(\mf v,x_0,r)\leq Cr^{2\alpha}
\]
for all sufficiently small $r$, which contradicts
the preceding estimate as $r\downarrow0$.

\medskip
\noindent
\emph{(ii)} Since at least one component is positive
at $x_0$ and $\mf v$ is continuous, we have
\[
\lim_{r\to0^+}H(\mf v,x_0,r)
=|\mathbb S^{N-1}|\,|\mf v(x_0)|^2>0.
\]
We already know that the limit $N(\mf{v},x_0,0^+)=: \gamma$ exists, by monotonicity. If $\gamma>0$, then by the doubling property
\[
H(\mf v,x_0,r) \le H(\mf v,x_0,r_0) \left(\frac{r}{r_0}\right)^{2\gamma} \qquad \forall \ 0<r<r_0.
\]
However, this implies that $H(\mf v,x_0,r) \to 0$ as $r \to 0^+$. This contradiction implies that necessarily $N(\mf{v},x_0,0^+)=0$.
\end{proof}

\begin{lemma}\label{lem:one vanishing implies other harmonic}
Let $\mf v\in\cM_{\loc}^{d,k}(\Omega)$. Suppose that
$d-k+1$ components vanish identically in $B_R(x_0)\ssubset\Omega$.
If another component $v_i$ is such that $v_i\not \equiv 0$ on $\partial B_r(x_0)$,
where $0<r<R$, then $v_i>0$ in $B_r(x_0)$.
\end{lemma}
\begin{proof}
Since $d-k+1$ components vanish identically in $B_R(x_0)$,
replacing $v_i$ in $B_r(x_0)$ by its nonnegative harmonic extension
with the same boundary values preserves the $k$-wise segregation
constraint. Thus, by $\mf v\in\cM_{\loc}^{d,k}(\Omega)$ and the
Dirichlet principle, $v_i$ itself is harmonic in $B_r(x_0)$.
Since $v_i \not \equiv 0$ on $\pa B_r(x_0)$, the
strong maximum principle yields $v_i>0$ throughout $B_r(x_0)$.
\end{proof}

\begin{lemma}\label{lemma:one trivial if N at infty 0}
Let $\mf v\in\cM_{\loc}^{d,k}(\mathbb R^N)$.
Then $N(\mf v,x_0,+\infty)=0$ for some $x_0\in\mathbb R^N$
if and only if at least $d-k+1$ components of $\mf v$ vanish
identically in $\mathbb R^N$.
\end{lemma}
\begin{proof}
Analogous to \cite[Lemma 3.4]{SoTe2} (see also the proof of Lemma \ref{lem: doubling eq sistema interazione M} above).
\end{proof}

In the next two lemmas, we focus on the case $d=k$.

\begin{lemma}\label{lemma:difference harmonic}
Let $\mf v\in\cM_{\loc}^{k}(\Omega)$ and let
$x_0\in\Gamma_{\mf v}^{2}$, with
$v_i(x_0)=v_j(x_0)=0$. Then $v_i-v_j$ is harmonic in a
neighborhood of $x_0$. Moreover, in that neighborhood
\[
v_i=(v_i-v_j)^+ \quad \text{and} \quad v_j=(v_i-v_j)^-.
\]
\end{lemma}
\begin{proof}
By continuity and the $k$-wise segregation condition, all components
other than $v_i$ and $v_j$ remain positive in a sufficiently small
ball $B_r(x_0)$, and $v_iv_j\equiv0$ there.
By Lemma~\ref{lemma:positive implies remainings are minimal},
the pair $(v_i,v_j)$ minimizes the Dirichlet energy under total
segregation in $B_r(x_0)$. Set $h=v_i-v_j$. For any ball
$B\ssubset B_r(x_0)$, let $\tilde h$ be the harmonic extension of
$h|_{\partial B}$. The pair $(\tilde h^+,\tilde h^-)$ is an
admissible competitor for $(v_i,v_j)$, and
\[
\int_B|\nabla h|^2
=\int_B\bigl(|\nabla v_i|^2+|\nabla v_j|^2\bigr)
\leq\int_B|\nabla\tilde h|^2.
\]
By the Dirichlet principle the reverse inequality holds, with
equality only when $h=\tilde h$. Therefore, $h$ is harmonic
in $B_r(x_0)$. The identities for $v_i$ and $v_j$ follow
from nonnegativity and segregation.
\end{proof}

\begin{lemma}\label{lemma:two segr other harm}
Let $\mf v\in\cM_{\loc}^{k}(\Omega)$. Suppose that for
some distinct indices $i_1,\ldots,i_\ell$, with
$1\leq\ell\leq k-1$,
\[
\prod_{j=1}^\ell v_{i_j}\equiv0
\qquad\text{in }B_R\ssubset\Omega.
\]
Then every component with index outside $\{i_1,\ldots,i_\ell\}$
is harmonic in $B_{R/2}$.
\end{lemma}
\begin{proof}
Replace $v_i$ in $B_{R/2}$ by its nonnegative harmonic
extension with the same trace, leaving all other components unchanged.
By hypothesis, the partial segregation condition is still satisfied, and the competitor is therefore admissible. Minimality
in $\cM_{\loc}^k$ and the Dirichlet principle imply that $v_i$
coincides with its harmonic replacement.
\end{proof}

\begin{remark}\label{rmk:total segregation implies harmonicity 4-3}
The analogous argument applies to $\mf v\in\cM_{\loc}^{4,3}(\Omega)$.
If $v_1,v_2,v_3$ are pairwise segregated in $B_{R}\ssubset\Omega$, namely
\[
v_1v_2\equiv v_1v_3\equiv v_2v_3\equiv0,
\]
then $v_4$ is harmonic in $B_{R/2}$. Indeed, replacing $v_4$ by its
nonnegative harmonic extension on any smaller ball preserves all
three-wise segregation constraints, since at most one of
$v_1,v_2,v_3$ can be positive at each point. Minimality then
forces $v_4$ to agree with its harmonic replacement.
\end{remark}

\begin{remark}\label{XX-rem3.14}
In the case $d=k=3$ we use some results of \cite{SoTe2}, notably the optimal $C^{0,3/4}$ regularity \cite[Theorem 1.6]{SoTe2} in Section~\ref{sec: k=4}. In \cite{SoTe2} these results are stated for the class $\mathcal L_{\rm loc}$ of \cite[Definition 1.3]{SoTe2}, whose elements are limits of minimizers of penalized functionals without reaction terms, or for minimizers of \eqref{min pb} with Lipschitz boundary data. Here we apply them to elements of $\mathcal M^3_{\rm loc}$, and also to restrictions $\tilde{\mathbf v}$ as in Lemma~\ref{lemma:positive implies remainings are minimal}, whose traces need not be Lipschitz (see Remark~\ref{rmk:traces}). This is legitimate. In the proofs of \cite{SoTe2}, the approximating sequence is used only to establish the Almgren monotonicity formula \cite[Proposition 2.5]{SoTe2}, the a priori H\"older bounds, and \cite[Lemmas 3.3, 3.5 and 3.10]{SoTe2}. For elements of $\mathcal M^3_{\rm loc}$, the monotonicity formula is Proposition~\ref{prop:almgren segregated}; the H\"older bounds are given by property (1) at the beginning of this section and, in the plane and for every exponent below $3/4$, by Theorem~\ref{thm: reg N=2}; finally, Lemmas~\ref{lem:one vanishing implies other harmonic}, \ref{lemma:difference harmonic} and \ref{lemma:two segr other harm} are the counterparts of \cite[Lemmas 3.3, 3.5 and 3.10]{SoTe2}, and are proved directly by minimality. All the remaining arguments of \cite{SoTe2} rely only on properties (1)-(4) above. Alternatively, by Theorem~\ref{thm:equality} every element of $\mathcal M^3_{\rm loc}$ is a local limit of penalized minimizers in the sense of Definition~\ref{def:L}; the reaction terms are arbitrarily small, and in the competitor arguments of \cite{SoTe2} they only produce errors that can be made arbitrarily small, in the spirit of \cite[Remark 1.10]{SoTe1}.
\end{remark}

\section{Blow-up analysis}\label{sec:blow up}
		
We now set up the blow-up analysis around free boundary points. The method used in \cite{SoTe2} to prove convergence of blow-up sequences relies heavily on the nature of ternary interactions (in particular on the fact that, in a neighbourhood of an isolated triple point, all nodal points are double and thus are zeros of harmonic functions as established before). To overcome this restriction, we present here a new approach which is able to deal with arbitrary $k$-wise interactions.
		
Let $\mf v\in \cM^{d,k}_{\loc}(\Omega)$ and let $x_0\in \Gamma_{\mf{v}}$.
Consider, for $m\in \N$, the \emph{blow-up sequence}
\[
    \mf{v}_m(x):= \frac1{H(\mf{v},x_0,\rho_m)^{1/2}} \mf{v}(x_0+\rho_m x), \quad x \in \Omega_m:= \frac{\Omega-x_0}{\rho_m},
\]
where $H$ is defined in \eqref{eq:def almgren segr} and $\rho_m\to 0^+$.
Notice that $\|\mf{v}_m\|_{L^2(S_1)}=1$ for every $m$, and that the sets $\Omega_m$ exhaust $\R^N$ as $m \to \infty$.
		
		Clearly, if $m(x_0)< d$, then $
		H(\mf v,x_0, \rho_m) \to c>0$, and hence
		$$
		v_{m,i}\to \frac{v_i(x_0)}{\sqrt{c}} \quad \text{as } m\to\infty
		$$
		locally uniformly and in $H^1_{\loc}(\R^N)$. Therefore, we now focus on the convergence of blow-up sequences around points in $\Gamma_{\mf{v}}^d$. 
		
		\medskip

We already know that each component $v_i$ is harmonic
in its positivity set $\{v_i>0\}$. Since $v_i$ is
nonnegative and belongs to $H^1_{\loc}(\Omega)\cap
C(\Omega)$, it follows from
\cite[Exercise 2.6]{PeShUr} that $v_i$ is
subharmonic in $\Omega$. In particular, we can write
		\[
		\Delta v_i = \mu_i \quad \text{in $\Omega$}
		\]
		in the sense of distributions, where $\mu_i$ is a non-negative Radon measure supported on $\pa\{v_i>0\}$. 
        
        It follows that
		\beq\label{eq mis}
		\Delta v_{i,m} = \mu_{i,m} \quad \forall i, \ \text{and} \quad  \prod_{i \in I} v_{i,m} \equiv 0 \quad \text{in } \Omega_m, \ \forall I \in \cI_{d,k},
		\eeq
		where
		\[
		\mu_{i,m}(E) = \frac{1}{H(\mf{v},x_0,\rho_m)^{1/2} \rho_m^{N-2}} \mu_i(x_0+\rho_m E) \quad \text{for every Borel set $E \subset \R^N$},
		\]
		is a non-negative Radon measure supported on $\pa \{v_{i,m}>0\}$.
		
		\begin{proposition}\label{prop: conv blow-up}
			Let $\mf v\in \cM_{\loc}^{d,k}(\Omega)$, $x_0 \in \Gamma_{\mf{v}}^d$, and let $\gamma = N(\mf{v},x_0,0^+)$. As $m \to \infty$, up to a subsequence
			\[
			\mf{v}_m \to \mf{w} \quad \text{in $C^{0,\alpha}_{\loc}(\R^N)$ and strongly in $H^1_{\loc}(\R^N)$},
			\]
			for every $\alpha \in (0, \nu(k,N))$, where $\mf{w} \in \mathcal{M}_{\loc}^{d,k}(\R^N)$ is $\gamma$-homogeneous with respect to $0$. Moreover, at least $k$ components of $\mf{w}$ are non-trivial.
		\end{proposition}

        In words, the statement establishes that $\cM_{\loc}^{d,k}$ (and by equivalence $\cL_{\loc}^{d,k}$ as well) is closed under blow up.
		We divide the proof into several steps. The first step can be proved as in \cite[Lemmas 4.3, 4.5]{SoTe2}
		
		\begin{lemma}\label{lemma:blow up sequence is in L_loc}
			Let $\mf v\in \cM^{d,k}_{\loc}(\Omega)$. Then, for each $m$ fixed, $\mf{v}_m \in \mathcal{M}^{d,k}_{\loc}(\Omega_m)$. Moreover, $\{\mf{v}_m\}_m$ is uniformly bounded in $H^1_{\loc}(\R^N)$, and for every $R>0$ there exists $C=C(R)>0$ such that $\max_{i,m} \mu_{i,m}(B_R)\leq C$.
		\end{lemma}
		
		The lemma implies that, up to a subsequence, there exist a nonnegative $\mf{w} \in H^1_{\loc}(\R^N)$ and a nonnegative Radon measure $\bar \mu_i$ such that: $\mf{v}_m \rightharpoonup \mf{w}$ weakly in $H^1_{\loc}(\R^N)$, $\mu_{i,m} \overset{\ast}{\rightharpoonup} \bar \mu_i$ weakly star in the sense of measures, and moreover
		\[
		\Delta w_i = \bar \mu_i \quad \forall i, \ \text{and} \quad \prod_{i \in I} w_i = 0 \quad \text{a.e. in $\R^n$}, \ \forall I \in \mathcal{I}_{d,k}.
		\]
		We now aim at establishing local uniform convergence. 
		
		\begin{lemma}\label{lemma:blow up bounded in C^0,alpha}
			The sequence $\{\mf v_m\}_m$ is uniformly bounded in $C^{0,\alpha}_{\loc}(\R^N)$, for every $\alpha\in(0,\nu(k,N))$. 
		\end{lemma}

\begin{proof}
Let \(R>0\) and \(0<\alpha<\nu(k,N)\), and let \(m\) be sufficiently
large that \(B_{3R}\Subset\Omega_m\). Since each \(v_{i,m}\) is
nonnegative and subharmonic, the mean-value inequality and the uniform
bound from the previous lemma give
\beq\label{23111}
\|\mf{v}_m\|_{L^\infty(B_{2R})}
\leq C_N R^{-N/2}\|\mf{v}_m\|_{L^2(B_{3R})}
\leq C_R,
\eeq
where \(C_R>0\) is independent of \(m\).

For any such \(m\), we have
\(\mf{v}_m\in\mathcal{M}^{d,k}_{\mathrm{loc}}(\Omega_m)
=\mathcal{L}^{d,k}_{\mathrm{loc}}(\Omega_m)\).
Taking \(\varepsilon=1\) in the definition of
\(\mathcal{L}^{d,k}(B_{2R})\), we obtain nonnegative minimizers
\(\mf{u}_{m,n}\) of the penalized functionals on \(B_{2R}\), with
\(\|\mf{f}_{m,n}\|_{L^\infty(B_{2R}\times\mathbb{R})}\leq1\), such that
\(\mf{u}_{m,n}\to\mf{v}_m\) uniformly on \(\overline{B_{2R}}\)
as \(n\to\infty\). The interior estimate
\cite[Theorem~1.2(i)]{Giaretto2026} yields
\[
\|\mf{u}_{m,n}\|_{C^{0,\alpha}(\overline{B_R})}
\leq C_{R,\alpha}
\bigl(\|\mf{u}_{m,n}\|_{L^\infty(B_{2R})}+1\bigr),
\]
with \(C_{R,\alpha}>0\) independent of both \(m\) and \(n\).
For fixed \(m\), letting \(n\to\infty\) and using the lower
semicontinuity of the H\"older seminorm under uniform convergence, and \eqref{23111}, we obtain
\[
\|\mf{v}_m\|_{C^{0,\alpha}(\overline{B_R})}
\leq C_{R,\alpha}
\bigl(\|\mf{v}_m\|_{L^\infty(B_{2R})}+1\bigr)
\leq C_{R,\alpha}(C_R+1).
\]
Since \(R>0\) is arbitrary, this proves the lemma.
\end{proof}

		The preceding lemma and the Arzel\`a--Ascoli theorem imply that there exists a convergent subsequence $\mf{v}_m \to \mf{w}$ in $C^{0,\alpha}_{\loc}(\R^N)$. Arguing exactly as in \cite[Lemma 4.8]{SoTe2}, at this point we can also prove the strong $H^1$ convergence.
		
		\begin{lemma}\label{lem:strong convergence blow up sequence}
			Up to a subsequence, $\mf{v}_m \to \mf{w}$ strongly in $H^1_{\loc}(\R^N)$.
		\end{lemma}
		We can now prove the convergence of the blow-ups.
		\begin{proof}[Proof of Proposition \ref{prop: conv blow-up}]
			We have shown that, up to a subsequence, $\mf{v}_m \to \mf{w}$ locally uniformly and in $H^1_{\loc}(\R^N)$. We next show that $\mf{w} \in \mathcal{M}^{d,k}_{\loc}(\R^N)$. 
            Let \(D\Subset\mathbb R^N\) be a \(C^1\) domain, and let \(\mathbf z \in H^1(D,\Sigma_{d,k})\) satisfy $\mf{z}-\mf{w}=0$ on \(\partial D\). We define
\[
\mathbf z_m=\Pi(\mathbf v_m+\mathbf z-\mathbf w),
\]
where $\Pi$ is defined in \eqref{eq:retraction}. Then $\mf{z}_m-\mf{v}_m=0$ on $\pa D$, as \(\Pi\) fixes \(\Sigma_{d,k}\). From Lemma \ref{lem:retraction} and the strong convergence, it follows that \(\mathbf z_m\to\mathbf z\) in \(H^1(D)\). Since $E(\mathbf v_m,D)\le E(\mathbf z_m,D)$, taking the limit as $m \to +\infty$ we deduce that $E(\mathbf w,D)\le E(\mathbf z,D)$, which gives the minimality of $\mf{w}$. The fact that $\mf{w} \not \equiv 0$ follows from the normalization condition \(H(\mathbf w,0,1)=1\) (at this point, the fact that $\mf{w}$ is not trivial in any open set is guaranteed by Proposition \ref{prop:almgren segregated}).
            
			Finally, we show that $\mf{w}$ is $\gamma$-homogeneous, with $\gamma=N(\mf{v},x_0,0^+)$. Indeed, since $\mf{v}_m \to \mf{w}$ in $C^0_{\loc}(\R^N)$ and in $H^1_{\loc}(\R^N)$, we have that for every $R>0$
			\[
			N(\mf{w},0,R) = \lim_{m \to \infty} N(\mf{v}_m,0,R) = \lim_{m \to \infty} N(\mf{v},x_0,\rho_m R) = \gamma.
			\]
			Thus $N(\mf{w},0,\,\cdot)$ is constant, equal to $\gamma$, and the homogeneity follows by Proposition \ref{prop:almgren segregated}. Finally, suppose by contradiction that the number of nontrivial components is less than $k$: then there are at least $d-k+1$ components vanishing identically, hence Lemma \ref{lemma:one trivial if N at infty 0} implies that $N(\mf w,0,r)=0$ for every $r>0$. This implies $\gamma=0$, whereas by Lemma \ref{lem: N >=}, $\gamma \geq \nu(k,N)>0$. This contradiction concludes the proof.
		\end{proof}

\section{Free boundary regularity of the class $\cM^k_{\loc}(\Omega)$} \label{sec:free boundary reg}
		
		We are able to estimate the dimension of the set of maximal multiplicity. Throughout this section, we assume \(k\ge3\).
		\begin{proposition}\label{prop:dim Gamma_k}
			For any $\mf v\in \cM^k_{\loc}(\Omega)$,
			$$
			\mathrm{dim}_{\cH}(\Gamma_{\mf{v}}^k)\leq N-2.
			$$
			In particular, if $N=2$, $\Gamma_{\mf v}^k$ is locally finite in $\Omega$.
		\end{proposition}
		
		We use Federer's reduction principle, in the form appearing in \cite[Theorem 8.5]{Chen_1998} and recalled e.g. in \cite{SoTe2, TaTe12}. In particular, we use the very same version stated in \cite[Theorem 5.2]{SoTe2}.

		\begin{proof}[Proof of Proposition \ref{prop:dim Gamma_k}]
			Since any scaling or translation does not change the Hausdorff dimension of a set, and since a countable union of sets with Hausdorff dimension less than or equal to some $d \in [0,+\infty)$ also has Hausdorff dimension less than or equal to $d$, we can prove the estimate for $\Gamma_{\mf{v}}^k \cap B_1$, supposing that $\mf{v} \in \mathcal{L}^k_{\loc}(B_2)$. To this end, we apply Federer's principle to the family
			\[
			\mathcal{F}:= \left\{ \mf{v} \in L^\infty_{\loc}(\R^N,\R^k) \left| \begin{array}{l} \text{there exists a domain $\Omega \supset \joinrel \supset B_2$}\\ \text{such that $\mf{v} \in \mathcal{M}^k_{\loc}(\Omega)$}\end{array}\right.\right\}.
			\]
			The closure under scaling and translations is clearly satisfied, while the existence of homogeneous blow-up is satisfied by the results of Section \ref{sec:blow up}. Concerning the hypotheses on the singular set, let us define $\Sigma: \mathcal{F}\rightarrow \cC$ by $\Sigma(\mf{v})=\Gamma_{\mf{v}}^k$ (we know that $\Gamma_{\mf{v}}^k\cap B_1$ is relatively closed by Lemma \ref{lemma:Gamma^k int vuoto}). Then the scaling property is clearly fulfilled and the continuity property is a direct consequence of the local uniform convergence and the definition of $\Gamma^k_{\mf v}$. Therefore, the Federer's principle implies the existence of an integer $0 \le d \le N-1$ such that
			\[
			\dim_{\cH} (\Gamma_{\mf{v}}^k \cap B_1) \le d \qquad \text{for every $\mf{v} \in \cF$}.
			\]
			Moreover, there exists a $d$-dimensional linear subspace $E \subset \R^N$, and an $\alpha$-homogeneous function $\mf{v} \in \cF$, for some $\alpha\ge 0$, such that $\Gamma_{\mf{v}}^k\cap B_1 =E\cap B_1$, and 
			\begin{equation}\label{d-dim}
				\frac{\mf{v}(x_0+\lambda x)}{\lambda^\alpha} = \mf{v}(x) \qquad \text{for every $x_0 \in E$ and $\lambda>0$};
			\end{equation}
			namely $\mf{v}$ is $\alpha$-homogeneous with respect to all the points in $E$. This in particular implies that, up to a rotation, $\mf v$ depends only on $N-d$ variables. 
			
			Let us suppose by contradiction that $d=N-1$. Then, without loss of generality, we can suppose that $\mf{v}(x_1,\dots,x_N) = \mf{w}(x_1)$ for a function $\mf{w}$ with $\Gamma_{\mf{w}}^k = \{0\} \subset \R$, and by homogeneity $\mf{v}\in \mathcal{M}_{\loc}^k(\R^N)$. Now, by Lemmas \ref{lem: N >=} and \ref{lemma:one trivial if N at infty 0}, we have that $N(\mf{v},0,0^+) \ge \nu(k,N)$, and hence all the components of $\mf{v}$ and $\mf{w}$ are non-trivial. By homogeneity, $w_i(1)>0$ if and only if $w_i(x_1)>0$ for every $x_1>0$, and $w_i(-1)>0$ if and only if $w_i(x_1)>0$ for every $x_1<0$. By partial segregation, at least one component must vanish on $(-\infty,0]$, and at least one component must vanish on $[0,+\infty)$. This means that two components, say $w_1$ and $w_2$, satisfy the condition $w_1\,w_2 \equiv 0$ in $\R$, or equivalently $v_1 v_2 \equiv 0$ in $\R^N$. By Lemma \ref{lemma:two segr other harm}, we deduce that every other component is a non-negative harmonic function in $\R^N$, vanishing at the origin. Therefore it vanishes identically, a contradiction. This shows that $d\le N-2$. If $N=2$, then $d=0$, and the last assertion of Federer's principle \cite[Theorem 5.2]{SoTe2} ensures that $\Gamma^k_{\mathbf v}\cap B_\rho$ is finite for every $\rho\in(0,1)$ and every $\mathbf v\in\mathcal F$. By scaling and translation, $\Gamma^k_{\mathbf v}$ is locally finite in $\Omega$ for every $\mathbf v\in\mathcal M^k_{\rm loc}(\Omega)$.
		\end{proof}
		
        The preceding dimensional estimate yields a propagation property
for regions where two components vanish simultaneously.
		
		\begin{proposition}\label{prop: interior intersect imply zero}
			Let $k\geq 3$, $\mf v\in \cM^k_{\loc}(\Omega)$. If $v_i=v_j\equiv 0$ in $B_R$ for some $i\neq j$, then $v_i=v_j\equiv 0$ in $\Omega$ and for every $\ell\neq i,j$ either $v_\ell\equiv 0$ or $v_\ell>0$ in $\Omega$.
		\end{proposition}
		
		\begin{proof}
			
			We prove the result by induction on the order $k$.
			
			\medskip
			
			\noindent\emph{Basis step $k=3$:} proved in \cite[Lemma 5.3]{SoTe2} (see also Remark~\ref{XX-rem3.14}).
			
			\medskip
			
			\noindent\textbf{Inductive step}: assume the statement true for all indices from $3$ to $k-1$, we prove it for $k$. Let $\mf v\in \cM^{k}_{\mathrm{loc}}(\Omega)$ and let $$
            A=\mathrm{int}\{v_1=v_2=0\}\neq \emptyset.$$
            We aim at showing that $A=\Omega$. We first claim that $\partial A\cap \Omega\subset \Gamma^k_{\mf v}$. Indeed, if instead there exists $x\in \partial A\cap \Omega$ such that $m:=m(x)<k$, up to a relabeling we can assume that $(v_1,\dots, v_m)\in \cM^m(B_R(x))$ for some $R>0$, by Lemma \ref{lemma:positive implies remainings are minimal}, and in particular $v_1=v_2\equiv 0$ on $A\cap B_R(x)$. If $m=2$, Lemma \ref{lemma:difference harmonic} implies that $v_1-v_2$ is harmonic in $B_R(x)$ and vanishes on an open set, thus by unique continuation principle $v_1=v_2\equiv 0$ in $B_R(x)$, contradicting that $x\in \partial A\cap \Omega$. If $m\geq 3$, the inductive hypothesis applies, yielding again $v_1=v_2\equiv 0$ in $B_R(x)$ and the same contradiction. The claim is proved.

            Recalling that $\dim_{\cH}(\Gamma_{\mf v}^k)\leq N-2$ by Proposition \ref{prop:dim Gamma_k}, $\Omega\setminus \Gamma_{\mf v}^k$ is connected. Moreover, $A\cap \Omega\setminus \Gamma_{\mf v}^k$ is nonempty and relatively open in $\Omega\setminus\Gamma_{\mf v}^k$, and by the claim is also relatively closed. Therefore, 
            $
            \Omega\setminus \Gamma_{\mf v}^k\subset A.$
            By continuity, $A=\Omega$. Now, by Lemma \ref{lemma:two segr other harm}, $v_j$ is harmonic in $\Omega$ for every $j\geq 3$, and by the strong maximum principle the proof is complete.
		\end{proof}

		We are now able to further estimate the dimension of the free boundary $\Gamma_{\mf v}$.
		
		\begin{proposition}\label{prop:description free boundary}		
			Let $\mf v\in \mathcal{M}_{\loc}^{k}(\Omega)$. 
			Then, either $\Gamma_{\mf v}=\Omega$ (and in that case at least two components vanish and the others are positive on $\Omega$), or $\Gamma_{\mf v}=\Gamma_{\mf v}'$ and 
			$$
			\dim(\Gamma_{\mf v})\leq N-1 \quad \text{and} \quad \dim(\bigcup_{j=3}^k \Gamma_{\mf v}^j) \leq N-2.
			$$
		\end{proposition}
		
		\begin{proof}
            We start by observing that, if $\Gamma_{\mf v}=\Omega$, then
            $$
            \Omega=\bigcup_{i<j} \{v_i=v_j=0\}.$$
            Since each of these nodal sets is closed, there is at least one with nonempty interior, and the thesis follows by Proposition \ref{prop: interior intersect imply zero}. Assume that $\Gamma_{\mf v}\neq \Omega$. If $x_0 \in \Gamma_{\mf{v}}'$, then $x_0 \in \pa \{v_i>0\}$ for at least one index $i$. If $v_j(x_0)>0$ for every $j\neq i$, by continuity $v_j>0$ for every $j\neq i$ in $B_r(x_0)$ for some $r$. But then, since by definition there exists $x_r\in B_r(x_0)$ such that $v_i(x_r)>0$, this would violate the partial segregation condition at $x_r$.
			Therefore, at least two components vanish at $x_0$, and hence $x_0 \in \Gamma_{\mf{v}}$. This proves that $\Gamma_{\mf{v}}' \subset \Gamma_{\mf{v}}$. 
			
			To show the other inclusion, let $x_0 \in \Gamma_{\mf{v}}$. Thus, $x_0 \in \{v_i=0\}$ for at least two indexes, say $i=1,2$. If $x_0 \not \in \Gamma_{\mf{v}}'$, then in particular $x_0 \not \in \pa \{v_i>0\}$ for $i=1,2$. Then $x_0 \in \mathrm{int}\{v_1=0\} \cap \mathrm{int}\{v_2=0\}$, and Proposition \ref{prop: interior intersect imply zero} yields $\Gamma_{\mf v}=\Omega$, contradicting our assumption. The double inclusion shows that $\Gamma_{\mf v}=\Gamma'_{\mf v}$. 
			
			\medskip
			
			To prove the dimensional estimate, we argue again by induction on $k$.
			
			\medskip
			
			\textbf{Basis step $k=3$}: it is the content of points $(i)$ and $(ii)$ in \cite[Theorem 1.4]{SoTe2} (see also Remark~\ref{XX-rem3.14}).
			
			\medskip
			
			\textbf{Inductive step}: assume the statement true for all indices from $3$ to $k-1$, we prove it for $k$. Let $\mf v\in \cM^k_{\loc}(\Omega)$, we already know that $\Gamma_{\mf v}^k$ has at most dimension $N-2$ and is a discrete set in dimension $2$. Let $\omega_k$ be any connected component of $\{v_k>0\}$. If $(v_1,\dots, v_{k-1})=\mf 0$ in $\omega_k$, then Proposition \ref{prop: interior intersect imply zero} implies that $v_1=\dots=v_{k-1}=0$ in $\Omega$ and $v_k>0$ in $\Omega$, completing the proof. Otherwise, we have
			$$
			(v_1,\dots, v_{k-1})\in \cM_{\loc}^{k-1}(\omega_k).
			$$ 
			
			Then, by inductive hypothesis, two alternatives can happen:
			\begin{itemize}
				\item $\Gamma_{(v_1,\dots v_{k-1})}\cap \omega_k=\Gamma_{\mf v}\cap \omega_k=\omega_k$, and in that case Proposition \ref{prop: interior intersect imply zero} implies $\Gamma_{\mf v}=\Omega$, at least two components vanish identically and the others are strictly positive in $\Omega$;
				\item $\Gamma_{(v_1,\dots v_{k-1})}\cap \omega_k=\Gamma_{\mf v}\cap \omega_k$ has dimension at most $N-1$ and $\bigcup_{j=3}^{k-1} \Gamma_{(v_1,\dots, v_{k-1})}^j\cap \omega_k=\bigcup_{j=3}^{k-1} \Gamma_{\mf v}^j\cap \omega_k$ has dimension at most $N-2$.
			\end{itemize}
			
			Since the connected components of each open set \(\{v_j>0\}\)
are pairwise disjoint and each contains a point of \(\mathbb Q^N\),
there are at most countably many of them. Repeating the above
argument on all these components, and recalling the dimensional
estimate for \(\Gamma_{\mf{v}}^k\), yields the conclusion.
		\end{proof}
		
		We now have all the tools to conclude the proof of the main theorem concerning the structure of the free boundary.
		
		\begin{proof}[Proof of Theorem \ref{thm: nodal set}]
			$(i)$ This is proved in Proposition \ref{prop:description free boundary}. \\
			$(ii)$ The first part follows from Proposition \ref{prop:description free boundary}. Now, any point $x_0 \in \Gamma_{\mf{v}}^2$ has a neighborhood where $v_i-v_j$ is harmonic for some $i \neq j$, namely $\Gamma_{\mf{v}}^2$ has locally the same structure as the nodal set of a harmonic function. This means that, unless $\Gamma_{\mf v}=\Omega$ and therefore by Proposition \ref{prop: interior intersect imply zero} at least two components vanish identically and the others are positive on $\Omega$, $\Gamma_{\mf{v}}^2$ splits as $\mathcal{R}_{\mf{v}}^2 \cup \Sigma_{\mf{v}}^2$, where $\mathcal{R}_{\mf{v}}^2$ is the union of smooth hypersurfaces of dimension $N-1$, $\Sigma_{\mf{v}}^2$ has Hausdorff dimension at most $N-2$. Here $\Sigma^2_{\mathbf v}$ is the set of critical zeros: if $x\in\Gamma^2_{\mathbf v}$ and $v_i(x)=v_j(x)=0$, then $x\in\Sigma^2_{\mathbf v}$ if and only if $\nabla(v_i-v_j)(x)=0$. At this point, if we define 
			$$
			\mathcal{R}_{\mf{v}}:=\mathcal{R}_{\mf{v}}^2, \quad \Sigma_{\mf{v}} = \Sigma_{\mf{v}}^2 \cup \left(\cup_{j=3}^k \Gamma_{\mf{v}}^j\right),
			$$
			then Proposition \ref{prop:description free boundary} proves the dimensional estimate in the thesis. 

We are left to prove that $\Sigma_{\mathbf v}$ is locally finite in $\Omega$ when $N=2$. Assume by contradiction that there exist $x_0\in\Omega$ and a sequence $\{x_n\}_n\subset\Sigma_{\mathbf v}\setminus\{x_0\}$ such that $x_n\to x_0$. Since $\Gamma_{\mathbf v}$ is closed in $\Omega$, we have $x_0\in\Gamma_{\mathbf v}$, and it is not restrictive to assume that $m(x_n)=m\ge2$ is constant.

If $m(x_0)=2$, say $v_i(x_0)=v_j(x_0)=0$, then all the other components are positive in $B_{r_{x_0}}(x_0)$. Therefore, for $n$ large, $x_n$ is a double point at which $v_i$ and $v_j$ vanish, and by definition of $\Sigma^2_{\mathbf v}$ it is a critical zero of the harmonic function $h_{x_0}=v_i-v_j$, which is nonconstant in $B_{r_{x_0}}(x_0)$ (it vanishes at $x_0$ and is nontrivial). In dimension $2$, the critical points of a nonconstant harmonic function are isolated; this is a contradiction. Thus, necessarily, $h:=m(x_0)\ge3$.

Up to relabelling, by Lemma
\ref{lemma:positive implies remainings are minimal},
we can assume that $(v_1,\dots,v_h)\in\cM^h(B_r(x_0))$
for some $r>0$.
Choosing $\rho_n=|x_n-x_0|$, we consider the associated blow-up
sequence around $x_0$, which, up to a subsequence, converges to
some $\mf w\in\cM_{\loc}^h(\R^2)$, positively homogeneous
and with all components nontrivial, by Proposition
\ref{prop: conv blow-up}.

If there were a point $y\in\S^1$ such that $m(y)\geq 3$
(where $m$ denotes here the multiplicity with respect to $\mf w$),
then, by homogeneity, every point on the half-line
$\{ty:t>0\}$ would have multiplicity at least $3$,
contradicting Proposition \ref{prop:description free boundary}
applied to $\mf w$.
Hence, $m(y)\leq 2$ for every $y\in\S^1$.
If $m\geq 3$, then, up to a suitable subsequence,
the local uniform convergence of the blow-up sequence would
yield a point on $\S^1$ with multiplicity at least $3$,
a contradiction. Therefore, $m=2$.

Up to a subsequence, we have
\[
    y_n:=\frac{x_n-x_0}{\rho_n}\to e\in\S^1.
\]
By local uniform convergence and up to relabelling, we can assume
that $v_{1,n}(y_n)=v_{2,n}(y_n)=0$ for every $n$, and hence
$w_1(e)=w_2(e)=0$.
By the above argument, $w_i(e)>0$ for every $i=3,\dots,h$.
Thus, in some ball $B_\delta(e)$, for every sufficiently large
$n$, the function $v_{1,n}-v_{2,n}$ is harmonic and converges
to $w_1-w_2$ in $C^1_{\loc}(B_\delta(e))$ by standard
elliptic regularity.
Moreover, since $x_n\in\Sigma_{\mf v}$ and $m(x_n)=2$,
we necessarily have
\[
    \nabla(v_{1,n}-v_{2,n})(y_n)=0.
\]
Passing to the limit, we obtain
\[
    (w_1-w_2)(e)=0,
    \qquad
    \nabla(w_1-w_2)(e)=0.
\]

Setting $H:=w_1-w_2$ and assuming, up to a rotation,
that $e=(1,0)$, by homogeneity we can write $H$ in polar
coordinates as
\[
    H(r,\theta)=r^\gamma g(\theta),
\]
where $\gamma>0$ is the degree of homogeneity of $\mf w$.
Since $H$ is harmonic in a neighbourhood of $e$, we have
$g''+\gamma^2g=0$ in a neighbourhood of $\theta=0$.
Moreover, $g(0)=g'(0)=0$.
By uniqueness for the associated Cauchy problem, $g$ vanishes
identically in a neighbourhood of $0$, and hence $H$ vanishes
in a neighbourhood of $e$.
Since $w_1w_2\equiv 0$ in $B_\delta(e)$, this implies that
both $w_1$ and $w_2$ vanish identically in a neighbourhood
of $e$, contradicting Proposition
\ref{prop: interior intersect imply zero}.\\
			$(iii)$ The inclusion $\overline{\mathrm{int}\{v_i=0\}}\subseteq \{v_i=0\}$ is trivial. Assume now that $i=1$ and $v_1(x_0)=0$, but $x_0\not\in \overline{\mathrm{int}\{v_1=0\}}$. Then we can find a ball $B_R(x_0)$ such that $\mathrm{int}\{v_1=0\}\cap B_{R}(x_0)=\emptyset$.
			
			We claim that 
			$$
			\prod_{j=2}^k v_j \not \equiv 0 \quad \text{in } B_R(x_0).
			$$
			Indeed, if this were false, Lemma \ref{lemma:two segr other harm} would imply that $v_1$ is harmonic in $B_{R/2}(x_0)$, and by the strong maximum principle either $v_1>0$ or $v_1\equiv 0$ in $B_{R/2}(x_0)$, both conclusions leading to a contradiction. Then, there exists 
			$$
			\bar x\in \left\{\prod_{j=2}^k v_j>0\right\}\cap B_R(x_0),
			$$
			and by the partial segregation condition and continuity we have $\bar x\in \mathrm{int}\{v_1=0\}\cap B_R(x_0)$, a contradiction.
		\end{proof}
		
\section{On the class $\cM^{4}$}\label{sec:M4}
In the present section, we show that the $2/3$-homogeneous four-component configuration is not locally Dirichlet minimizing. This is the variational ingredient needed for the improved regularity discussed in the next section. 
To be precise, we conveniently choose the traces as follows (in polar coordinates): on $\pa B_1$ we set
\beq\label{tr mer}
\begin{split}
\psi_1(\theta)=\sin\left(\frac23 \left(\theta-\frac{\pi}{2}\right)\right) \chi_{\left[\frac{\pi}{2},2\pi\right]}(\theta), \quad \psi_2(\theta) = \psi_1\left(\theta-\frac{\pi}{2}\right), \\
\psi_3(\theta) = \psi_1\left(\theta-\pi\right), \quad \psi_4(\theta) = \psi_1\left(\theta-\frac{3\pi}{2}\right),
\end{split}
\eeq
and we extend these functions inside the ball in a Lipschitz fashion, in such a way as to preserve the partial segregation condition.

\begin{theorem}\label{prop: mer min}
The function $\mf{v} \in H^1(B_1)$ defined in polar coordinates by
\[
\mf{v}(r,\theta) := r^{2/3} \boldsymbol{\psi}(\theta)
\]
does \emph{not} belong to $\cM^4(B_1)$.
\end{theorem}

In order to prove this result, we construct a competitor decreasing the energy: the idea is to split the point of multiplicity $4$ in the homogeneous configuration into two triple points, and to show that with this splitting the energy decreases. We shall use notation specific to this section, that will not be used later. In particular, we denote by
\[
S_i:= \left\{(r,\theta): \ r>0, \ (i-1)\frac{\pi}2 < \theta < i \frac{\pi}2\right\}, \quad i=1,\dots,4
\]
(in the previous and the next sections, $S_r$ denoted the sphere of radius $r$; this should not be a source of misunderstanding, since here we will never deal with spheres), and we set $\alpha=2/3$. Note that, by \eqref{tr mer}, the function $\mf{v}(r,\theta)=r^{\alpha} \boldsymbol{\psi}(\theta)$ is such that $\{v_i=0\}=\overline{S_i} \cap B_1$. We also set
\[
\Sigma_4:= \Sigma_{4,4}=\{y \in [0,+\infty)^4: \ y_1\, y_2\, y_3\, y_4 =0\},
\]
and we use the equivalent energy $\cE(\mf u,B_1):=2E(\mf u,B_1)=\int_{B_1}|\nabla\mf u|^2\,dx$.

\smallskip

\textbf{Computation of the energy of $\mf{v}$.} A key point consists in observing that $\mf{v}(x) \in \Sigma_4$, and moreover $v_1+v_3 = v_2+v_4$ in the whole $B_1$ (this equality can be checked by using its explicit expression). Thus, 
\[
\begin{split}
\mf{v}=(0,v_2,v_2+v_4,v_4) \quad \text{in $S_1$}, \quad \mf{v}=(v_1,0,v_3, v_1+v_3) \quad \text{in $S_2$},\\
\mf{v}=(v_2+v_4,v_2,0,v_4) \quad \text{in $S_3$}, \quad \mf{v}=(v_1,v_1+v_3,v_3, 0) \quad \text{in $S_4$}.
\end{split}
\] 
To compute the energy of $\mf{v}$, we observe that in $S_1$ 
\begin{equation}\label{grad 2}
|\nabla v_2|^2 = (\pa_r v_2)^2+ \frac1{r^2}(\pa_\theta v_2)^2 = \alpha^2 r^{2\alpha-2}
\end{equation}
by explicit computations, and analogously $|\nabla v_4|^2 = \alpha^2 r^{2\alpha-2}$. Moreover, since
\begin{equation}\label{grad 24}
\nabla v_2\cdot \nabla v_4 = -\frac12 \alpha^2 r^{2\alpha-2},
\end{equation}
we also have $|\nabla v_3|^2 = |\nabla (v_2+v_4)|^2 = \alpha^2 r^{2\alpha-2}$, whence we deduce that
\begin{equation}\label{grad hom}
|\nabla \mf{v}|^2 = 3\alpha^2 r^{2\alpha-2} \quad \text{in $S_1$};
\end{equation}
by symmetry, the same computation holds in any other sector, and hence
\begin{equation}\label{energy hom}
\cE(\mf{v},B_1) = 2\pi \int_0^1 3\alpha^2 r^{2\alpha-1}\,dr = 3\alpha \pi = 2\pi.
\end{equation}
For future convenience, we also point out that similar calculations lead to
\begin{equation}\label{mass hom}
|\mf{v}|^2 = \frac32 r^{2\alpha}, \quad \text{and} \quad 0 \le v_i \le r^\alpha
\end{equation}
(actually, the last inequalities are a direct consequence of the definition of $\mf{v}$).

\smallskip

\textbf{Definition of the competitor} As a first step, we define an explicit deformation of the surface $\mathcal{S}_0 := \Sigma_4 \cap \{y_1+y_3=y_2+y_4\}$. Let $h \ge 0$. We set $F_0(y)=y$; for $h>0$, we need to define \(F_h\) separately on the regions where each component vanishes: to this end, we set 
\[
\mathcal{S}_i:=\{y \in \mathcal{S}_0: \ y_i=0\}.
\]
On $\mathcal{S}_1$, each point is of type $(0,a,a+b,b)$, and we set
\begin{equation}\label{eq:k4-odd-q}
Q_h(a,b)=\frac{3h}{2}-\frac{a+b}{2}-\frac{ab}{2h}
\end{equation}
and
\begin{equation}\label{eq:k4-odd-map}
F_h(0,a,a+b,b)=
\begin{cases}
(0,a-h,a+b+h,b-h),&a\ge h,\ b\ge h,\\
(h-a,0,a+b+h,b-h),&a\le h\le b,\\
(h-b,a-h,a+b+h,0),&b\le h\le a,\\
(Q_h(a,b),0,3h-Q_h(a,b),0),&a\le h,\ b\le h
\end{cases}
\end{equation}
(when more than one condition holds at the same time, the definitions coincide). On $\mathcal{S}_3$, we define $F_h$ exactly as before, exchanging the role of the first and third components (both ``before" and ``after" the application of $F_h$). 

On $\mathcal{S}_2$, we define instead
\begin{equation}\label{eq:k4-even-map}
F_h(a,0,b,a+b)=
\begin{cases}
(a+h,0,b+h,a+b-h),&a+b\ge h,\\

\left(\dfrac{3h}{2}+\dfrac{a-b}{2},0,
\dfrac{3h}{2}-\dfrac{a-b}{2},0\right),&a+b\le h.
\end{cases}
\end{equation}
Finally, on $\mathcal{S}_4$, we define $F_h$ as in \eqref{eq:k4-even-map}, exchanging the role of the second and fourth components (both ``before" and ``after" the application of $F_h$). It is not difficult (but lengthy) to check that the above expressions define a continuous map $F_h : \mathcal{S}_0 \to \Sigma_4$, and that at each point
\begin{equation}\label{no quadrupli}
(F_h)_1+(F_h)_3- (F_h)_2-(F_h)_4 = 3h.
\end{equation}
Moreover, $F_h$ is Lipschitz continuous with respect to $(a,b,h)$ on each of the four regions defining $\mathcal{S}_0$ (up to $h=0$): indeed, the only apparently singular terms are the ones involving the function $Q_h$ when $h \to 0^+$, but, since these definitions are used only for $0 \le a,b \le h$, we have
\[
\partial_a Q_h=-\frac12-\frac{b}{2h},\quad
\partial_b Q_h=-\frac12-\frac{a}{2h},\quad
\partial_h Q_h=\frac32+\frac{ab}{2h^2},
\] 
and these derivatives are uniformly bounded as $0 \le a/h, b/h \le 1$. Finally, we also note that $F_h(u)-u =O(h)$ uniformly. 

Now, for reasons that will become clear later, we fix
\begin{equation}\label{eq:k4-parameters}
\delta=\frac12e^{-6},\qquad R=(2\delta)^{1/\alpha}=e^{-9},
\qquad \rho=\delta^{1/\alpha}=\delta^{3/2},
\end{equation}
and define the decreasing function
\begin{equation}\label{eq:k4-cutoff}
h(r)=
\begin{cases}
\delta& \text{if }0\le r\le R\\
\dfrac{\delta}{9}\log\dfrac1r& \text{if }R<r\le1.
\end{cases}
\end{equation}
The competitor for $\mf{v}$ is
\begin{equation}\label{eq:k4-competitor}
\tilde{\mf{v}}(x)=F_{h(|x|)}(\mf{v}(x)).
\end{equation}
Note that $\tilde{\mf{v}} = \boldsymbol{\psi}$ on $\pa B_1$, since $h(1) = 0$; by definition, $\tilde{\mf{v}} \in H^1(B_1,\Sigma_4) \cap C^0(\overline{B_1},\Sigma_4)$: indeed, by the aforementioned properties of $F_h$, together with the fact that $h$ and $\mf{v}$ are functions in $H^1$, the composition is a Sobolev function in each sector $S_i$; the junctions on each half-line coincide, so that the gluing is in $H^1(B_1)$; note also that, by \eqref{no quadrupli}, the new function $\tilde{\mf{v}}$ has no point with multiplicity $4$ whenever $h>0$ (i.e. in $B_1$); the absence of such a point on $\pa B_1$ follows by the boundary condition.

Now, let us set 
\[
\begin{split}
\mathcal{T}_1:=&\{x \in B_1: \ \mf{v}(x) \in \mathcal{S}_1 \ \text{ and } \ 0 \le v_2(x), v_4(x) \le h\}\\
\mathcal{T}_3:=&\{x \in B_1: \ \mf{v}(x) \in \mathcal{S}_3 \ \text{ and } \ 0 \le v_2(x), v_4(x) \le h\}\\
\mathcal{T}_2:=&\{x \in B_1: \ \mf{v}(x) \in \mathcal{S}_2 \ \text{ and } \ 0 \le v_1(x)+ v_3(x) \le h\}\\
\mathcal{T}_4:=&\{x \in B_1: \ \mf{v}(x) \in \mathcal{S}_4 \ \text{ and } \ 0 \le v_1(x)+ v_3(x) \le h\}.
\end{split}
\]
In these regions, $F_h$ is defined either by the last line in \eqref{eq:k4-odd-map}, or by the last line in \eqref{eq:k4-even-map}. We claim that
\begin{equation}\label{20101}
\bigcup_{i=1}^4 \mathcal{T}_i \subset \overline{B_R}.
\end{equation}
Indeed, in $\mathcal{T}_1 \cup \mathcal{T}_3$ we have an estimate of type
\[
|\mf{v}|^2 = a^2 + b^2 + (a+b)^2 \le 6h^2 \le 6 \delta^2,
\]
and in $\mathcal{T}_2 \cup \mathcal{T}_4$
\[
|\mf{v}|^2 = a^2 + b^2 + (a+b)^2 \le 2h^2 \le 6 \delta^2.
\]
In both cases, recalling \eqref{mass hom}, we deduce that $r^\alpha \le 2\delta$, namely $r \le R$. Thus, claim \eqref{20101} follows, and we infer that in $\bigcup_i \mathcal{T}_i$ the function $h$ is constant: in particular, to compute the energy of $\tilde{\mf{v}}$ we can take advantage of the fact that we do not have derivatives of $h$ here. 

\begin{proof}[Proof of Theorem \ref{prop: mer min}]
We compute the energy of $\tilde{\mf{v}}$. We consider at first the contribution in $B_1 \setminus \bigcup_i \mathcal{T}_i$. Suppose for instance that ${\mf{v}}(x) \in \mathcal{S}_1$, with $ v_2, v_4 \ge h$. Then, recalling that $v_3 =v_2+v_4$ therein and that \eqref{grad hom} holds, we have
\begin{equation}\label{grad comp}
\begin{split}
|\nabla \tilde{\mf{v}}|^2 &= |(0, \nabla (v_2-h), \nabla (v_2+v_4+h), \nabla (v_4-h))|^2 \\
& = \sum_{i=2}^4 |\nabla v_i|^2 + 3 |\nabla h|^2 + 2\nabla h \cdot (-\nabla v_2+\nabla (v_2+v_4)-\nabla v_4) =3\alpha^2 r^{2\alpha-2} + 3 |\nabla h|^2.
\end{split}
\end{equation}
Similar computations hold in each region outside $\bigcup_i \mathcal{T}_i$, and in particular the equality between the first and the last term in \eqref{grad comp} is valid in the whole set $B_1 \setminus \bigcup_i \mathcal{T}_i$.

Regarding the energy of $\tilde{\mf{v}}$ in $\mathcal{T}_1 \cup \mathcal{T}_3$, we carry out the computations in $\mathcal{T}_1$ and start by observing that therein
\[
\tilde{\mf{v}}=(Q_\delta(v_2,v_4),0,3\delta-Q_\delta(v_2,v_4),0),
\]
since \(h=\delta\) is constant in $\mathcal{T}_i$. Now,
\[
\nabla Q_{\delta}(v_2,v_4)
=-\frac12\left(1+\frac {v_4}\delta\right)\nabla v_2
-\frac12\left(1+\frac {v_2}\delta\right)\nabla v_4,
\]
and hence
\begin{equation}\label{stima in T_i}
\begin{split}
|\nabla \tilde{\mf{v}}|^2
&=\frac12\left(1+\frac {v_4}\delta\right)^2 |\nabla v_2|^2 + \frac12\left(1+\frac {v_2}\delta\right)^2|\nabla v_4|^2 + \left(1+\frac {v_4}\delta\right)\left(1+\frac {v_2}\delta\right)\nabla v_2 \cdot \nabla v_4\\
& = \frac{\alpha^2 r^{2\alpha-2}}{2} \left[ \left(1+\frac {v_4}\delta\right)^2 + \left(1+\frac {v_2}\delta\right)^2 - \left(1+\frac {v_2}\delta\right)\left(1+\frac {v_4}\delta\right)\right],
\end{split}
\end{equation}
where we used \eqref{grad 2} and \eqref{grad 24}. Since in $\mathcal{T}_1$ we have that 
\[
1 \le 1+\frac {v_2}\delta, \ 1+\frac {v_4}\delta \le 2,
\]
by the algebraic inequality $A^2+B^2-AB \le \max\{A^2,B^2\}$ we infer that
\begin{equation}\label{stima in T_1 1}
|\nabla \tilde{\mf{v}}|^2 \le 4 \frac{\alpha^2 r^{2\alpha-2}}{2} = 2\alpha^2 r^{2\alpha-2} < 3\alpha^2 r^{2\alpha-2} = |\nabla \mf{v}|^2 \qquad \text{in $\mathcal{T}_1$},
\end{equation}
namely the gradient of $\tilde{\mf{v}}$ always gives a lower contribution to the energy, with respect to the gradient of $\mf{v}$. In fact, we also have a stronger inequality in $B_\rho$, where \(\rho=\delta^{1/\alpha}\): in such a set, recalling \eqref{mass hom},
\[
v_2+v_4=v_3\le r^\alpha\le\delta.
\]
Thus, $(v_2+v_4)/\delta \in [0,1]$, and \eqref{stima in T_i} gives
\begin{equation}\label{stima in B_rho}
\begin{split}
|\nabla \tilde{\mf{v}}|^2 &= \frac{\alpha^2 r^{2\alpha-2}}{2} \left[ 1+ \frac{v_2+v_4}{\delta} + \left(\frac{v_2+v_4}{\delta}\right)^2 - \frac{3v_2\,v_4}{\delta^2}\right] \\
& \le \frac{\alpha^2 r^{2\alpha-2}}{2} \left[ 1+ \frac{v_2+v_4}{\delta} + \left(\frac{v_2+v_4}{\delta}\right)^2\right] \le \frac32  \alpha^2 r^{2\alpha-2} \qquad \text{in $B_\rho \cap \mathcal{T}_1$}.
\end{split}
\end{equation}
Both \eqref{stima in T_1 1} and \eqref{stima in B_rho} hold also in $\mathcal{T}_3$, with analogous computations.

Regarding the energy in $\mathcal{T}_2 \cup \mathcal{T}_4$, we recall that $0 \le v_1+v_3\le h$ in $\mathcal{T}_2$, and
\[
\tilde{\mf{v}} = \left(\dfrac{3\delta}{2}+\dfrac{v_1-v_3}{2},0,
\dfrac{3\delta}{2}-\dfrac{v_1-v_3}{2},0\right),
\]
since $h=\delta$ is constant. Thus,
\begin{equation}\label{stima in T_2}
\begin{split}
|\nabla \tilde{\mf{v}}|^2 & = \frac{1}{2} |\nabla(v_1-v_3)|^2 = \frac{3}{2} \alpha^2 r^{2\alpha-2} \qquad \text{in $\mathcal{T}_2$},
\end{split}
\end{equation}
where we used the same expression as in \eqref{grad 2} and \eqref{grad 24} for $v_1$ and $v_3$ (we have already observed that, by symmetry, such expressions hold for $v_1$ and $v_3$ in $S_2$). Clearly, the same equality also holds in $\mathcal{T}_4$.

At this point, we are in position to compare the energies of $\mf{v}$ and $\tilde{\mf{v}}$, and to complete the proof of the theorem. We denote by 
\[
D(x)  = |\nabla \tilde{\mf{v}}|^2 -   |\nabla \mf{v}|^2 \quad \text{and by} \quad \mathcal{T}:= \bigcup_{i=1}^4 \mathcal{T}_i.
\]
Since \(h=\delta\ge r^\alpha\) in \(B_\rho\), the bounds \(v_i\le r^\alpha\) and the identities \(v_1+v_3=v_4\) in \(\mathcal{S}_2\) and \(v_1+v_3=v_2\) in \(\mathcal{S}_4\) give \(B_\rho\subset \mathcal{T}\). Hence
\[
\begin{split}
\cE(\tilde{\mf{v}},B_1) - \cE(\mf{v},B_1) & = \int_{B_1 \setminus \mathcal{T}} D\,dx + \int_{\mathcal{T} \setminus B_\rho} D\,dx + \int_{B_\rho} D\,dx.
\end{split}
\]
Now, by \eqref{grad hom}, \eqref{grad comp}, \eqref{stima in T_1 1}, \eqref{stima in B_rho} and \eqref{stima in T_2} we know that
\[
D \le 3|\nabla h|^2 \quad \text{in $B_1 \setminus \mathcal{T}$}, \qquad D \le 0 \quad \text{in $\mathcal{T} \setminus B_\rho$}, \qquad D \le -\frac{3}{2}\alpha^2 r^{2\alpha-2} \quad \text{in $B_\rho$}.
\]
Using also that $h$ is constant in $B_R$, and that $\mathcal{T} \subset \overline{B_R}$, we deduce that
\begin{equation}\label{stima finale}
\cE(\tilde{\mf{v}},B_1) - \cE(\mf{v},B_1) \le 3 \int_{B_1 \setminus B_R} |\nabla h|^2\,dx -\frac{3}{2} \alpha^2 \int_{B_\rho} |x|^{2\alpha-2}\,dx.
\end{equation}
By direct computations, recalling that $\alpha=2/3$ and $\rho=\delta^{1/\alpha}$ (see \eqref{eq:k4-parameters}), we have 
\[
\frac{3}{2} \alpha^2 \int_{B_\rho} |x|^{2\alpha-2}\,dx = 2\pi \cdot \frac{3}{2} \alpha^2 \frac{\rho^{2\alpha}}{2\alpha} = \pi \delta^2;
\]
moreover, recalling \eqref{eq:k4-parameters} and \eqref{eq:k4-cutoff}, in $B_1 \setminus B_R$ we have
\[
|\nabla h| = \frac{\delta}{9 r} \quad \implies \quad 3\int_{B_1 \setminus B_R} |\nabla h|^2\,dx = \frac{6 \pi}{81} \cdot \delta^2 \log\left(\frac{1}{R}\right) = \frac{2}{3} \pi \delta^2.
\]
Therefore, \eqref{stima finale} gives
\[
\cE(\tilde{\mf{v}},B_1) - \cE(\mf{v},B_1) \le -\frac{\pi}{3} \delta^2 <0,
\]
which finally proves the non-minimality of $\mf{v}$.
\end{proof}

\begin{remark}
The explicit choice $\delta=1/2 e^{-6}$ in \eqref{eq:k4-parameters} is useful only to simplify the final energy estimates. It would be sufficient to take $\delta \in (0,1)$ sufficiently small, with $R=(2\delta)^{1/\alpha}$ and with \(9\) in \eqref{eq:k4-cutoff} replaced by \(\log(1/R)\).
\end{remark}

\section{Improvement of regularity}\label{sec:improvement regularity}

In this section, we improve the uniform H\"older bounds of \cite[Theorem~1.2(i)]{Giaretto2026}. We retain the assumptions and notation of that theorem and set
\[
\mathcal F_\beta:=\max_{1\le i\le d}\sup_{\substack{x\in\Omega\\0\le s\le\|u_{i,\beta}\|_{L^\infty(\Omega)}}}|f_{i,\beta}(x,s)|.
\]

\begin{theorem}[Improved uniform H\"older bounds]\label{thm:improved uniform Holder}
Let \(\{\mf u_\beta\}_{\beta>0}\) satisfy the assumptions of \cite[Theorem~1.2]{Giaretto2026}. Then, for every \(\Omega'\ssubset\Omega\) and \(0<\alpha<\alpha_*\),
\[
\|\mf u_\beta\|_{C^{0,\alpha}(\Omega')}
\le C\bigl(\|\mf u_\beta\|_{L^\infty(\Omega)}+\mathcal F_\beta\bigr),
\qquad\beta>0,
\]
with \(C\) independent of \(\beta\), where one may take
\[
\alpha_*=\begin{cases}
\dfrac34 & \text{if }N=2,\ d \ge k=4,\\[3pt]
\dfrac{k}{2(k-1)} & \text{if }N=2,\ d\ge k \neq 4,\\[3pt]
\bar\mu & \text{under the homogeneity assumption of Theorem~\ref{thm: reg N}.}
\end{cases}
\]
\end{theorem}

The next subsections are devoted to the proof of this result. Before proceeding, we observe that, once Theorem \ref{thm:improved uniform Holder} is established, the improved regularity for elements in $\cM^{d,k}_{\loc}$ immediately follows as a byproduct. 
\begin{proof}[Proof of Theorems \ref{thm: reg N=2}, \ref{thm: reg N}, and of the first part in Theorem \ref{thm: reg N=2 k=4}]
By the equality $\cL_{\loc}^{d,k}=\cM_{\loc}^{d,k}$ established in Theorem~\ref{thm:equality}, the approximation of constrained minimizers by minimizers of the penalized functionals, together with the preceding uniform estimates, immediately gives the regularity assertions of Theorems~\ref{thm: reg N=2} and \ref{thm: reg N}, and proves that any function in $\cM^{d,4}_{\loc}(\Omega)$ is $C^{0,\alpha}$ regular, for every $\alpha \in (0,3/4)$. 
\end{proof}

To prove Theorem~\ref{thm:improved uniform Holder}, we first establish the corresponding improved Liouville theorems in the three cases, and then apply the blow-up argument of \cite[Section~4]{Giaretto2026} once for all of them. Given integers $d\ge k\ge 3$ and a family of positive
constants $\boldsymbol{M}=(M_I)_{I\in\cI_{d,k}}$, we define
the energy functional
\[
J_{\boldsymbol{M},d,k}(\mf{u},\Omega)
:=
\frac12\int_\Omega
\left(
\sum_{i=1}^d|\nabla u_i|^2
+
\sum_{I\in\cI_{d,k}}M_I\prod_{i\in I}u_i^2
\right)\,dx.
\]
We allow the interaction coefficients to be different
since this is the situation that may arise in the setting of \cite{Giaretto2026}.

\subsection{Improvement in dimension $N=2$}
		
		We begin with the planar Liouville theorem. Fix $d,k\in\mathbb N$, $d\geq k\geq 3$.		
		\begin{proposition}\label{prop:Liouville improved N=2}
			Let $\nu \in (0,\frac{k}{2(k-1)})$ and suppose that one of the following assumptions holds:
			\begin{enumerate}
				\item $\mf v\in \cL_{\loc}^{d,k}(\R^2)$ and $\mf v$ is globally $\nu$-H\"older continuous;
				\item $\mf{v}\not\equiv0$,
$\mf{v}\in H^1_{\loc}(\R^2,\R^d)$ is a minimizer of
$J_{\boldsymbol{M},d,k}$ with respect to variations
with compact support in $\R^2$, for some family of
positive constants
$\boldsymbol{M}=(M_I)_{I\in\cI_{d,k}}$, and there
exists $C>0$ such that
\[
0\le v_i(x)\le C(1+|x|^\nu)
\qquad\text{for every }x\in\R^2
\text{ and }i=1,\dots,d.
\]			
			\end{enumerate}
			Then at least $d-k+1$ components vanish identically.
		\end{proposition}
		
		To prove Proposition \ref{prop:Liouville improved N=2}, we perform a \emph{blow-down} argument, reducing both cases to a stronger homogeneous Liouville theorem, for which the desired conclusion is easier to establish.
		The following lemma allows us to reduce case $(2)$
to the study of homogeneous segregated configurations.

\begin{lemma}\label{lemma:2 reduces to 1}
    Let $\boldsymbol{M}=(M_I)_{I\in\cI_{d,k}}$ be a family
    of positive constants, and let $\mf{v}\not\equiv0$
    be a minimizer of $J_{\boldsymbol{M},d,k}$ with respect
    to variations with compact support in $\R^N$, such that
    \[
    0\le v_i(x)\le C(1+|x|^\nu)
    \qquad\text{for every }x\in\R^N
    \text{ and }i=1,\dots,d.
    \]
    Then there exists
    $\mf{w}\in\cM_{\loc}^{d,k}(\R^N)$,
    $\nu'$-homogeneous with respect to the origin
    for some $\nu'\in[0,\nu]$.
    Moreover, if at least $k$ components of $\mf{v}$
    are nontrivial, then the same holds for $\mf{w}$
    (and $\nu'>0$).
\end{lemma}

\begin{proof}
    The proof follows along the same lines as that of
    \cite[Lemma~6.6]{SoTe2}. Indeed, the Almgren-type
    monotonicity formulas used therein extend to the
    present setting, since the interaction potential
    \[
    P(\mf{v})
    :=
    \sum_{I\in\cI_{d,k}}M_I\prod_{i\in I}v_i^2
    \]
    is still nonnegative and homogeneous of degree $2k$.
    Moreover, under the blow-down rescaling
    \[
    \mf{v}_r(x)
    :=
    \frac{\mf{v}(rx)}{H(\mf{v},0,r)^{1/2}},
    \]
    the interaction coefficients become
    \[
    M_{I,r}
    =
    r^2 H(\mf{v},0,r)^{k-1}M_I,
    \qquad I\in\cI_{d,k}.
    \]
    Since all the coefficients $M_I$ are strictly positive,
    they diverge simultaneously as $r\to+\infty$,
    yielding the same partial segregation constraint
    in the limit. The remaining steps of the proof
    are unchanged.
\end{proof}
		
		We now turn to case $(1)$:
		\begin{lemma}\label{lemma:1 reduces to homog}
    Let $\mathbf{v} \in \mathcal{M}_{\mathrm{loc}}^{d,k}(\mathbb{R}^N)$ be globally $\nu$-H\"older continuous. Then there exists $\mathbf{w} \in \mathcal{M}_{\mathrm{loc}}^{d,k}(\mathbb{R}^N)$ which is $\nu'$-homogeneous for some $\nu' \in [0,\nu]$. Moreover, if at least $k$ components of $\mathbf{v}$ are nontrivial, then the same holds for $\mathbf{w}$ (and $\nu'>0$).
\end{lemma}

\begin{proof}
    We consider the \emph{blow-down family} of $\mathbf{v}$, defined by
    \[
    \mathbf{v}_r(x):=\frac{\mathbf{v}(rx)}{H(\mathbf{v},0,r)^{1/2}},
    \qquad r>1.
    \]

    \textbf{Step 1:} The family $\{\mathbf{v}_r\}_{r>1}$ is uniformly bounded in $H^1_{\mathrm{loc}}(\mathbb{R}^N)$ and $L^\infty_{\mathrm{loc}}(\mathbb{R}^N)$.

    Clearly, $\mathbf{v}_r\in\mathcal{M}_{\mathrm{loc}}^{d,k}(\mathbb{R}^N)=\cL_{\loc}^{d,k}(\R^N)$ for every $r>1$. By Proposition \ref{prop:almgren segregated} and Lemma \ref{lemma:doubling property segregated},
    \begin{equation}\label{eq:bound N}
        N(\mathbf{v},0,r)\le N(\mathbf{v},0,+\infty)=:\nu'\le\nu
        \qquad\text{for every }r>0.
    \end{equation}
    Thus, for every $R>1$, the doubling property in Lemma \ref{lemma:doubling property segregated} gives
    \[
    \begin{aligned}
        \int_{S_R}\sum_{i=1}^d v_{i,r}^2\,d\sigma
        &=R^{N-1}H(\mathbf{v}_r,0,R)
        =R^{N-1}\frac{H(\mathbf{v},0,Rr)}{H(\mathbf{v},0,r)}
        \le R^{N-1+2\nu'}.
    \end{aligned}
    \]
    By the subharmonicity of each component, $\{\mathbf{v}_r\}_{r>1}$ is uniformly bounded in $L^\infty$ on every compact subset of $\mathbb{R}^N$. Moreover,
    \[
    \frac{1}{R^{N-2}}\int_{B_R}\sum_{i=1}^d|\nabla v_{i,r}|^2\,dx
    =N(\mathbf{v}_r,0,R)H(\mathbf{v}_r,0,R)
    \le\nu'R^{2\nu'},
    \]
    which yields uniform bounds in $H^1_{\mathrm{loc}}(\mathbb{R}^N)$.

    \smallskip

\textbf{Step 2:} For every $\alpha\in(0,\nu(k,N))$,
the family $\{\mf v_r\}_{r>1}$ is uniformly bounded
in $C^{0,\alpha}_{\loc}(\R^N)$.

Fix \(R>0\). For each \(r>1\), since
\(\mathbf{v}_r \in \mathcal{M}^{d,k}_{\mathrm{loc}}(\mathbb{R}^N)\),
Proposition~\ref{prop:inclusion ML} provides a sequence of penalized minimizers
\(\mathbf{u}_{r,n}\) converging uniformly to \(\mathbf{v}_r\) on
\(\overline{B_{2R}}\), with reaction terms satisfying
\(\|\mathbf{f}_{r,n}\|_{\infty} \leq 1\).
As in the proof of Lemma~\ref{lemma:blow up bounded in C^0,alpha}, we apply \cite[Theorem~1.2]{Giaretto2026}
to \(\mathbf{u}_{r,n}\) on \(B_R \Subset B_{2R}\) and let
\(n \to \infty\). This gives
\[
\|\mathbf{v}_r\|_{C^{0,\alpha}(B_R)}
\leq C_{R,\alpha}
\bigl(\|\mathbf{v}_r\|_{L^\infty(B_{2R})}+1\bigr),
\]
where \(C_{R,\alpha}\) is independent of \(r\).
The right-hand side is uniformly bounded for \(r>1\) by Step~1, and this proves Step~2.

\smallskip

    \textbf{Step 3:} Conclusion of the proof.

    By Steps 1 and 2, for any sequence $r_j\to+\infty$ there exist a subsequence, still denoted by $r_j$, and a map $\mathbf{w}\in H^1_{\mathrm{loc}}(\mathbb{R}^N,\mathbb{R}^d)$ such that
    \[
        \mathbf{v}_{r_j}\rightharpoonup\mathbf{w}
        \quad\text{weakly in }H^1_{\mathrm{loc}}(\mathbb{R}^N),
        \qquad
        \mathbf{v}_{r_j}\to\mathbf{w}
        \quad\text{locally uniformly}.
    \]
    Since $H(\mathbf{v}_{r_j},0,1)=1$, we have $H(\mathbf{w},0,1)=1$, so $\mathbf{w}\not\equiv\mathbf{0}$. By $\mathcal L_{\mathrm{loc}}^{d,k}=\mathcal M_{\mathrm{loc}}^{d,k}$, each $\mathbf{v}_{r_j}$ is locally Dirichlet minimizing. Arguing as in Lemma~\ref{lem:strong convergence blow up sequence} and in the proof of Proposition \ref{prop: conv blow-up},
we obtain strong convergence in \(H^1_{\mathrm{loc}}(\mathbb{R}^N,\mathbb{R}^d)\)
and deduce that
\(\mathbf{w} \in \mathcal{M}^{d,k}_{\mathrm{loc}}(\mathbb{R}^N)\).
The strong \(H^1_{\mathrm{loc}}\) convergence and the local uniform
convergence imply that, for every \(R>0\),
\[
N(\mathbf{w},0,R)
= \lim_{j\to\infty} N(\mathbf{v}_{r_j},0,R)
= \lim_{j\to\infty} N(\mathbf{v},0,r_jR)
= \nu'.
\]
Hence \(\mathbf{w}\) is \(\nu'\)-homogeneous with respect to the origin
by Proposition~\ref{prop:almgren segregated}. If at least \(k\) components of \(\mathbf{v}\)
are nontrivial, Lemma~\ref{lemma:one trivial if N at infty 0} gives \(\nu'>0\). Applying the same lemma
to \(\mathbf{w}\), we conclude that at least \(k\) of its components
are nontrivial.
\end{proof}

		\begin{lemma}\label{lemma:restriction nu}
			Let $\mf{v} \in H^1_{\loc}(\R^2,\R^d) \cap C^0(\R^2,\R^d)$ be a $d$-tuple of nonnegative subharmonic functions such that: 
			\begin{itemize}
				\item[($i$)] at least $k$ components, say $v_1,\dots,v_k$, are nontrivial and $\Delta v_i = 0$ in $\{v_i>0\}$ for every $i$; moreover, $\prod_{i=1}^k v_i \equiv 0$ in $\R^2$;
				\item[($ii$)] $\mf{v}$ is $\nu$-homogeneous with respect to the origin for some $\nu \in (0,1)$;
			\end{itemize}
			Then $\nu \ge \frac{k}{2(k-1)}$.
		\end{lemma}
		
		\begin{proof}
			By homogeneity, we write $\mf{v}(r,\theta) = r^\nu \mf{g}(\theta)$, and each component $g_i$ satisfies
			\[
			-g_i''  = \nu^2 g_i \quad \text{in $\{g_i>0\} \cap S_{1}$}.
			\]
			By continuity and positivity of $v_i$, up to a rotation $g_i(\theta) = c \sin(\nu \theta)$ in each connected component of $\{g_i>0\} \cap S_{1}$, and any such component is an arc with opening $\pi/\nu$. If $\{g_i>0\}$ is disconnected for an index $i$, then at least two such arcs must stay in $S_1 \simeq [0,2\pi)$, whence 
			\[
			2\frac{\pi}{\nu} \le 2\pi \quad \implies \quad \nu \ge 1.
			\]
			If instead $\{g_i>0\}$ is connected for every $i$, by partial segregation of the first $k$ components we deduce that the union of the complements $\{g_i=0\}$ must cover $S_1$, namely 
			\[
			k\left(2\pi - \frac{\pi}{\nu}\right) \ge 2\pi \quad \implies \quad \nu \ge \frac{k}{2(k-1)}. \qedhere
			\]
			\end{proof}
		
		\begin{proof}[Proof of Proposition \ref{prop:Liouville improved N=2}]
			By the previous lemmas, if a function satisfies case $(1)$ or $(2)$ and has at least $k$ nontrivial components, then there exists  $\mf{w} \in \mathcal{L}_{\loc}^{d,k}(\R^2)$, $\nu'$-homogeneous for some $\nu' \in (0,\nu]$ with at least $k$ nontrivial components. Then, it satisfies all the hypotheses of Lemma \ref{lemma:restriction nu}, and therefore $\nu\geq \nu'\geq \frac{k}{2(k-1)}$, which is a contradiction. 
		\end{proof}

\begin{remark}\label{rmk:homogeneous profiles rigidity}
    The previous proof reveals a rigidity phenomenon for homogeneous
    profiles satisfying the $k$-wise segregation constraint.
    Indeed, the degree of homogeneity determines the opening
    of each connected component of the positivity sets, while
    the segregation condition imposes restrictions on their
    possible configurations.

    In particular, consider a nonnegative, $\nu$-homogeneous
    profile $\mf{v}\in\cM_{\loc}^{k}(\R^2)$ with all $k$
    components nontrivial. Since the zero sets of two distinct
    components cannot intersect on a set of positive measure by Proposition \ref{prop:description free boundary},
    exactly $k-1$ components are positive almost everywhere
    on $S_1$. Denoting by $m$ the total number of connected
    components of the positivity sets on $S_1$, and recalling
    that each such component is an arc of opening $\pi/\nu$ by homogeneity,
    we obtain
    \[
        m\frac{\pi}{\nu}=2\pi(k-1),
    \]
    and hence
    \[
        \nu=\frac{m}{2(k-1)},\qquad m\geq k.
    \]
    Thus, the admissible degrees of homogeneity are quantized.

    Moreover, if $\nu<1$, each nontrivial component has a single
    connected positivity set, so that $m=k$ and necessarily
    \[
        \nu=\frac{k}{2(k-1)}.
    \]
    In particular, this is the only possible degree of
    homogeneity below one for such profiles.
\end{remark}

\subsection{The case of $\cM^{d,4}$ in dimension $N=2$}

The non-minimality established in Theorem~\ref{prop: mer min} yields a sharper Liouville theorem when $d=k=4$. In turn, this allows us to treat also the case $d>k=4$.

\begin{proposition}\label{prop:Liouville improved 4}
			Let $\nu \in (0,1)$, and suppose that one of the following assumptions holds:
			\begin{enumerate}
				\item $\mf v\in \cM_{\loc}^{4}(\R^2)$ and $\mf v$ is globally $\nu$-H\"older continuous;
				\item $\mf{v} \not \equiv 0$, $\mf{v} \in H^1_{\loc}(\R^2,\R^4) \cap C(\R^2,\R^4)$ is a minimizer of $J_{M,4,4}$ with respect to variations with compact support in $\R^2$, and $0 \le v_i(x) \le C(1+|x|^\nu)$ for every $x \in \R^2$, for some positive constants $C, M > 0$.				
			\end{enumerate}
			Then at least $1$ component of $\mf{v}$ vanishes identically.
		\end{proposition}

The proof is based upon the following preliminary statement.

\begin{lemma}\label{lem:hom4}
Let $\mf w\in\mathcal M^4_{loc}(\mathbb R^2)$ be $\gamma$-homogeneous with respect to
the origin, with four nontrivial components. Then $\gamma\ge1$.
\end{lemma}

\begin{proof}
Assume by contradiction $\gamma<1$ ($\gamma>0$ by Lemma \ref{lemma:one trivial if N at infty 0}). Since $\gamma<1$, the argument in Lemma
\ref{lemma:restriction nu} shows that the positivity
set of each nontrivial component of $\mf w$ on $S^1$
is a single arc of length $\pi/\gamma$.
In particular, the zero set of each component is an arc of length
$2\pi-\pi/\gamma$. By partial segregation, these nodal sets cover $S^1$.
Moreover, by Proposition \ref{prop: interior intersect imply zero},
their interiors are pairwise disjoint. Since they cover the circle,
\[
4\left(2\pi-\frac{\pi}{\gamma}\right)=2\pi,
\]
which yields $\gamma=2/3$.
At each boundary ray between consecutive zero sectors, two components are positive, whereas the other two form a locally minimizing pairwise-segregated configuration. The usual balance of the normal derivatives across the interface shows that their amplitudes coincide. Hence, up to a common multiplicative constant, a rotation and a relabelling of the components, $\mf w=r^{2/3}\boldsymbol\psi(\theta)$, contradicting Theorem \ref{prop: mer min}.
\end{proof}

\begin{proof}[Proof of Proposition \ref{prop:Liouville improved 4}]
By Lemmas \ref{lemma:2 reduces to 1} and \ref{lemma:1 reduces to homog}, if $\mf{v}$ satisfies (1) or (2) and has four nontrivial components, there exists a $\nu'$-homogeneous $\mf{w}\in\mathcal M^4_{loc}(\mathbb R^2)$ with $\nu'\in(0,\nu]\subset(0,1)$ and four nontrivial components. But this contradicts Lemma \ref{lem:hom4}.
\end{proof}

\begin{corollary}\label{cor:Liouville d>k=4}
    Let $d\geq4$ and $\nu\in(0,5/6)$. Suppose that one of
    the following assumptions holds:
    \begin{enumerate}
        \item $\mf v\in\cM_{\loc}^{d,4}(\R^2)$ and $\mf v$
        is globally $\nu$-H\"older continuous;

        \item $\mf v\not\equiv0$,
        $\mf v\in H^1_{\loc}(\R^2,\R^d)\cap C(\R^2,\R^d)$
        is a minimizer of $J_{\boldsymbol M,d,4}$ with
        respect to compactly supported variations in $\R^2$,
        for some family of positive constants
        $\boldsymbol M=(M_I)_{I\in\cI_{d,4}}$, and
        \[
        0\le v_i(x)\le C(1+|x|^\nu)
        \qquad\text{for every }x\in\R^2
        \text{ and }i=1,\dots,d,
        \]
        for some $C>0$.
    \end{enumerate}
    Then at least $d-3$ components of $\mf v$ vanish identically.
\end{corollary}

\begin{proof}
Suppose that at least four components of \(\mathbf v\) are nontrivial.
By Lemmas \ref{lemma:2 reduces to 1} and \ref{lemma:1 reduces to homog}, there exists a homogeneous profile
\(\mathbf w\in\mathcal M_{\mathrm{loc}}^{d,4}(\mathbb R^2)\)
of degree \(\nu'\in(0,\nu]\) with \(p\geq4\) nontrivial components.
Since \(\nu'<1\), the positivity set of each nontrivial component
on \(\mathbb S^1\) is a single arc of length \(\pi/\nu'\), as in
the proof of Lemma \ref{lemma:restriction nu}. Moreover, the partial segregation condition in $\cM^{d,4}_{\loc}$ imposes that at most three components are positive in
each direction. This limits the admissible overlaps, and we infer that
\[
p\,\frac{\pi}{\nu'}\leq 6\pi \quad \implies \quad 4\leq p\leq6\nu'<5 \quad \implies \quad p=4.
\]
Thus, after relabelling, we can consider the vector of the non-trivial components
\(\widetilde{\mathbf w}=(w_1,w_2,w_3,w_4)\). Every competitor for
\(\widetilde{\mathbf w}\) extends to a competitor for \(\mathbf w\)
by adding \(d-4\) zero components, with the same Dirichlet energy. Hence $\tilde{\mf{w}}\in\mathcal M^4_{loc}(\mathbb R^2)$ is $\nu'$-homogeneous with $\nu'<1$ and four nontrivial components, contradicting Lemma \ref{lem:hom4}.
\end{proof}

The previous statements will allow us to complete the proof of Theorem \ref{thm: reg N=2 k=4} in the next section.

\subsection{Improvement in higher dimension}

The blow-down procedure employed above also works in any dimension and allows us to establish the following general improvement of regularity.

\begin{proposition}\label{prop:Liouville improved dim N}
    Let $N\geq 2$, $d\geq k\geq 3$, and let
    $\bar\mu\in(0,1)$ be such that every homogeneous function
    in $\cM_{\loc}^{d,k}(\R^N)$ with at least $k$ nontrivial
    components has degree of homogeneity at least $\bar\mu$.

    Let $\nu\in(0,\bar\mu)$, and suppose that one of the
    following assumptions holds:
    \begin{enumerate}
        \item $\mf v\in\cM_{\loc}^{d,k}(\R^N)$ and $\mf v$
        is globally $\nu$-H\"older continuous;

        \item $\mf v\not\equiv0$,
        $\mf v\in H^1_{\loc}(\R^N,\R^d)\cap C(\R^N,\R^d)$
        is a minimizer of $J_{\boldsymbol M,d,k}$ with
        respect to compactly supported variations in $\R^N$,
        for some family of positive constants
        $\boldsymbol M=(M_I)_{I\in\cI_{d,k}}$, and
        \[
        0\leq v_i(x)\leq C(1+|x|^\nu)
        \qquad\text{for every }x\in\R^N
        \text{ and }i=1,\dots,d,
        \]
        for some $C>0$.
    \end{enumerate}
    Then at least $d-k+1$ components of $\mf v$
    vanish identically.
\end{proposition}

\begin{proof}
    The blow-down lemmas used in the planar case hold
    in arbitrary dimension. If, by contradiction, $\mf v$
    has at least $k$ nontrivial components, Lemmas
    \ref{lemma:2 reduces to 1} and
    \ref{lemma:1 reduces to homog} yield a function
    $\mf w\in\cM_{\loc}^{d,k}(\R^N)$, homogeneous of
    degree $\nu'\in(0,\nu]$, with at least $k$ nontrivial
    components. Since $\nu'\leq\nu<\bar\mu$, this
    contradicts the assumption on the admissible
    degrees of homogeneity.
\end{proof}

\begin{proof}[Proof of Theorem~\ref{thm:improved uniform Holder}]
The proof follows the same strategy as in
\cite[Theorem 1.6]{SoTe2}, combining the previous
Liouville-type theorems with the blow-up analysis
developed in \cite{Giaretto2026}.
More precisely, we repeat the contradiction and blow-up
argument of \cite[Section~4]{Giaretto2026}, replacing
the Liouville theorems used in
\cite[Lemmas~4.9--4.12]{Giaretto2026} with the improved
statements established above.
Notice that the arguments in
\cite[Lemmas~4.1--4.8]{Giaretto2026} hold for every
$\alpha\in(0,1)$.

Using the notation therein, set
\[
q:=|I_\infty|,\qquad \ell:=k-q,
\qquad
\mf w_n:=(v_{i,n})_{i\in I_F},
\qquad
\mf w:=(v_i)_{i\in I_F}.
\]
By \cite[Lemmas~4.5--4.7]{Giaretto2026}, we may assume
that $0\le q\le k-2$, so that $\ell\ge2$.
The case $q=0$ corresponds to
\cite[Lemmas~4.11, 4.12]{Giaretto2026}, while
$1\le q\le k-2$ occurs in
\cite[Lemmas~4.9, 4.10]{Giaretto2026}.

By \cite[Lemma~4.2]{Giaretto2026}, we have
\[
\mf w_n\to\mf w
\qquad\text{locally uniformly and strongly in }
H^1_{\loc}(\R^N,\R^{|I_F|}),
\]
and $\mf w$ is globally $\alpha$-H\"older continuous.
Up to a subsequence, we may also assume that
\[
\Lambda_n:=
M_n\prod_{i\in I_\infty}v_{i,n}^2(0)
\longrightarrow\bar\Lambda\in[0,+\infty],
\]
with the convention that $\Lambda_n=M_n$ if $q=0$.

By \cite[Lemma~4.1(v)]{Giaretto2026}, for every bounded
$C^1$ domain $D\ssubset\R^N$ and all sufficiently large
$n$, $\mf w_n$ minimizes the reduced functional
\[
\mathcal J_n(\mf u,D)
=\frac12\int_D\left(
\sum_{i\in I_F}|\nabla u_i|^2
+\sum_{\substack{I\subseteq I_F,\ J\subseteq I_\infty\\ |I|+|J|=k}}
M_n\gamma_{I\cup J}
\prod_{j\in J}v_{j,n}^2
\prod_{i\in I}u_i^2
-2\sum_{i\in I_F}G_{i,n}(x,u_i)
\right)\,dx.
\]
among functions $\mf u\in H^1(D,\R^{|I_F|})$ such that
$\mf u-\mf w_n\in H_0^1(D,\R^{|I_F|})$, where
\[
G_{i,n}(x,s)=\int_0^s g_{i,n}(x,t)\,dt,
\]
and terms independent of $\mf u$ have been omitted.

We first recall the control on the rescaled reactions.
For every $i\in I_F$, set
\[
T_{i,n}:=
\frac{\eta(x_n)}{L_n r_n^\alpha}
\sup_{B_3}u_{i,n}.
\]
By the definition of the rescaling, for every bounded
domain $D\ssubset\R^N$ and all sufficiently large $n$,
\[
0\le w_{i,n}\le T_{i,n}\quad\text{in }D.
\]
Moreover, recalling the definition of $g_{i,n}$ in
\cite[Lemma~4.1]{Giaretto2026}, we have
\[
\sup_{\substack{x\in D\\0\le s\le T_{i,n}}}
|g_{i,n}(x,s)|
\le
\frac{\eta(x_n)r_n^{2-\alpha}}{L_n}R_n
\le \frac{r_n^{2-\alpha}}{n}
\longrightarrow0,
\]
where the last inequality follows from
\cite[(4.3)]{Giaretto2026}.
Up to a subsequence, we may assume that
$T_{i,n}\to T_i\in[0,+\infty]$ for every $i\in I_F$.
By local uniform convergence, $w_i\le T_i$
throughout $\R^N$.

\medskip

\noindent\textbf{Case $\bar\Lambda<+\infty$}
(occurring in \cite[Lemmas~4.9, 4.11]{Giaretto2026}).

The coefficients
\[
M_n\gamma_{I\cup J}\prod_{j\in J}v_{j,n}^2
\]
converge locally uniformly to
$\bar\Lambda\gamma_{I\cup I_\infty}$ if
$J=I_\infty$, and to zero if $|J|<q$.

We claim that $\mf w$ minimizes the functional
\[
\mathcal J(\mf u,D)
:=
\frac12\int_D\sum_{i\in I_F}|\nabla u_i|^2\,dx
+
\frac{\bar\Lambda}{2}\int_D
\sum_{\substack{I\subseteq I_F\\|I|=\ell}}
\gamma_{I\cup I_\infty}
\prod_{i\in I}u_i^2\,dx
\]
with respect to compactly supported variations.

Indeed, for every
$\boldsymbol\varphi\in C_c^\infty(D,\R^{|I_F|})$,
we define
\[
z_{i,n}:=
\min\{(w_{i,n}+\varphi_i)^+,T_{i,n}\}.
\]
Then
$\mf z_n-\mf w_n\in H_0^1(D,\R^{|I_F|})$,
and the strong Sobolev continuity of truncations,
together with the convergence of $\mf w_n$, yields
\[
z_{i,n}\to z_i^T:=
\min\{(w_i+\varphi_i)^+,T_i\}
\]
uniformly and strongly in $H^1(D)$.
Moreover, since both $w_{i,n}$ and $z_{i,n}$ take
values in $[0,T_{i,n}]$, the preceding estimate on
the rescaled reactions implies that
\[
\sum_{i\in I_F}\int_D
\bigl[
G_{i,n}(x,w_{i,n})
-G_{i,n}(x,z_{i,n})
\bigr]\,dx\to0.
\]
Therefore, passing to the limit in the minimality
inequality for $\mf w_n$, we obtain
\[
\mathcal J(\mf w,D)
\le \mathcal J(\mf z^T,D)
\le \mathcal J(\mf w+\boldsymbol\varphi,D),
\]
where the last inequality follows from the fact that
componentwise positive parts and truncations do not
increase either the Dirichlet or the interaction energy.
The claim follows by truncation and approximation.

If $\bar\Lambda=0$, all the components of $\mf w$
are harmonic in $\R^N$, and hence constant by
\cite[Proposition~2.3]{Giaretto2026}, since they are
globally $\alpha$-H\"older continuous with $\alpha<1$.

If $\bar\Lambda>0$, we apply the corresponding
Liouville theorems. For $\ell=2$, we apply
\cite[Corollary~3.4]{Giaretto2026}, while for
$\ell\ge3$ we distinguish the following cases:
\begin{itemize}
    \item if $N=2$ and $k=4$, we apply
    Corollary~\ref{cor:Liouville d>k=4} for $\ell=4$
    and Proposition~\ref{prop:Liouville improved N=2}
    for $\ell=3$ (case (2) in both statements);

    \item if $N=2$ and $k\neq4$, we apply
    Proposition~\ref{prop:Liouville improved N=2}
    (case (2)), since
    \[
    \alpha<\frac{k}{2(k-1)}
    \le\frac{\ell}{2(\ell-1)};
    \]

    \item under the homogeneity assumption of Theorem \ref{thm: reg N}, for any \(N\ge2\), we apply Proposition \ref{prop:Liouville improved dim N}
    (case (2)), since the lower bound $\bar\mu$
    on the degree of homogeneity is uniform with
    respect to all the admissible pairs
    $(\bar d,\bar k)$ with $\bar d\le d$ and
    $\bar k\le\min\{k,\bar d\}$.
\end{itemize}
Recall that the growth assumption in case (2) follows
from the global $\alpha$-H\"older continuity
of $\mf w$.
Consequently, at least $|I_F|-\ell+1$ components
of $\mf w$ vanish identically.
It follows that all the interaction terms in the
limiting system vanish, so that each component
of $\mf w$ is harmonic in $\R^N$ and hence constant.

Once the constancy of the components of $\mf w$
has been established, the concluding arguments in
\cite[Lemmas~4.9, 4.11]{Giaretto2026} apply without
any modification, yielding the desired contradiction.

\medskip

\noindent\textbf{Case $\bar\Lambda=+\infty$}
(occurring in \cite[Lemmas~4.10, 4.12]{Giaretto2026}).

In this case, it is shown in
the proof of the lemmas that
\[
\prod_{i\in I}w_i\equiv0
\qquad
\text{for every }I\subseteq I_F,\quad |I|=\ell.
\]
Thus $\mf w$ takes values in $\Sigma_{|I_F|,\ell}$.

If $\mf w\equiv0$, there is nothing to prove. 
Otherwise, we claim that
\[
\mf w\in\cM_{\loc}^{|I_F|,\ell}(\R^N).
\]

Let $D\ssubset\R^N$ be a bounded $C^1$ domain,
and let $\mf z\in H^1(D,\Sigma_{|I_F|,\ell})$
coincide with $\mf w$ outside a compact set
$K\ssubset D$.
Choose $\chi\in C_c^\infty(D)$ such that
$0\le\chi\le1$ and $\chi=1$ in a neighbourhood
of $K$, and let $\Pi_\ell$ be the Lipschitz
retraction onto $\Sigma_{|I_F|,\ell}$ introduced
in Lemma~\ref{lem:retraction}, with $k$ replaced
by $\ell$.
Define
\[
\widehat{\mf z}_n
:=(1-\chi)\mf w_n
+\chi\Pi_\ell(\mf w_n+\mf z-\mf w),
\qquad
z_{i,n}:=\min\{\widehat z_{i,n},T_{i,n}\}.
\]
Since $\mf w_n\to\mf w$ strongly in $H^1(D)$
and uniformly on $\overline D$, the strong
Sobolev continuity of $\Pi_\ell$ and of
componentwise truncations yields
\[
\mf z_n\longrightarrow\mf z^T
\qquad\text{strongly in }H^1(D),
\]
where $z_i^T:=\min\{z_i,T_i\}$.
Moreover, since $\widehat{\mf z}_n=\mf w_n$
near $\partial D$ and $w_{i,n}\le T_{i,n}$,
we have
\[
\mf z_n-\mf w_n\in H_0^1(D,\R^{|I_F|}).
\]

We claim that the interaction energy of $\mf z_n$
does not exceed that of $\mf w_n$.
Indeed, on $\{\chi=1\}$ the map $\widehat{\mf z}_n$
takes values in $\Sigma_{|I_F|,\ell}$,
and the same holds for $\mf z_n$.
Since every interaction term involves
$|I|=k-|J|\ge\ell$ components from $I_F$,
all such terms vanish.
On $\{\chi<1\}$ we have $\mf z=\mf w$, whence
\[
\widehat{\mf z}_n
=(1-\chi)\mf w_n+\chi\Pi_\ell(\mf w_n)
\]
and therefore
\[
0\le z_{i,n}\le\widehat z_{i,n}\le w_{i,n}.
\]
Thus, by the nonnegativity of all interaction
coefficients, the entire interaction energy
cannot increase.

Consequently, the minimality of $\mf w_n$ gives
\[
E(\mf w_n,D)
\le E(\mf z_n,D)
+\sum_{i\in I_F}\int_D
\bigl[
G_{i,n}(x,w_{i,n})
-G_{i,n}(x,z_{i,n})
\bigr]\,dx.
\]
Since both $\mf w_n$ and $\mf z_n$ are bounded
in $L^1(D)$ and take values in the intervals
$[0,T_{i,n}]$, the preceding estimate on
$g_{i,n}$ implies that
\[
\sum_{i\in I_F}\int_D
\bigl[
G_{i,n}(x,w_{i,n})
-G_{i,n}(x,z_{i,n})
\bigr]\,dx\to0.
\]
Passing to the limit, we obtain
\[
E(\mf w,D)\le E(\mf z^T,D)\le E(\mf z,D).
\]
Finally, arbitrary competitors with the same
Sobolev trace are obtained by approximating
their difference from $\mf w$ in $H_0^1(D)$
and applying the retraction $\Pi_\ell$, as in
the proof of Proposition~\ref{prop:L-to-M}.
This proves the claim.

We now apply the corresponding Liouville theorems,
recalling that $\mf w$ is globally
$\alpha$-H\"older continuous.
For $\ell=2$, we apply
\cite[Corollary~3.3]{Giaretto2026} to every pair
of components of $\mf w$.
For $\ell\ge3$, we distinguish the following cases:
\begin{itemize}
    \item if $N=2$ and $k=4$, we apply
    Corollary~\ref{cor:Liouville d>k=4} for $\ell=4$
    and Proposition~\ref{prop:Liouville improved N=2}
    for $\ell=3$ (case (1) in both statements);

    \item if $N=2$ and $k\neq4$, we apply
    Proposition~\ref{prop:Liouville improved N=2}
    (case (1)), since
    \[
    \alpha<\frac{k}{2(k-1)}
    \le\frac{\ell}{2(\ell-1)};
    \]

    \item under the homogeneity assumption of Theorem \ref{thm: reg N}, for any \(N\ge2\), we apply
    Proposition~\ref{prop:Liouville improved dim N}
    (case (1)), since the lower bound $\bar\mu$
    on the degree of homogeneity is uniform with
    respect to all the admissible pairs
    $(\bar d,\bar k)$ with $\bar d\le d$ and
    $\bar k\le\min\{k,\bar d\}$.
\end{itemize}

In all cases, we deduce that at least
\[
|I_F|-\ell+1=d-k+1
\]
components of $\mf w$ vanish identically, and this is precisely the conclusion obtained by means
of the Liouville theorem in the proofs of
\cite[Lemmas~4.10, 4.12]{Giaretto2026}.
The remaining steps of those proofs, which rely
on \cite[Lemma~4.8]{Giaretto2026}, therefore apply
without modification and yield the desired
contradiction.

Having excluded all possible blow-up profiles,
the proof is complete.
\end{proof}

\begin{remark}\label{rem: su reg e N}
As in the $2$-dimensional case, Proposition \ref{prop:Liouville improved dim N} together with the classification of homogeneous extremal profiles with degree $\nu<1$ allows one to quantify the improvement of regularity.
However, as anticipated in the introduction, when $k > 3$ this is a difficult task, for which the dimension reduction argument of \cite{SoTe2}
does not apply directly. As an explicit example, consider a regular tetrahedron inscribed in the unit sphere of $\R^3$ and radially project its faces onto the sphere. This yields a partition of the sphere into four closed regions $A_1$, $A_2$, $A_3$, $A_4$ that meet only along their boundaries. These boundaries consist of smooth arcs meeting at four singular points. For each \(i\), let \(w_i\) denote the positive homogeneous harmonic function in the cone over \(\mathbb{S}^{2}\setminus A_i\), generated by a normalized eigenfunction on \(\mathbb{S}^{2}\setminus A_i\). It is straightforward to verify that \((w_1,\dots,w_4)\) is a homogeneous \((4,4)\)-extremal configuration with four nontrivial components. On the sphere, it has exactly four triple points and no quadruple points. Its degree of homogeneity can be estimated both by a test function argument and by numerical methods, and turns out to be strictly smaller than $2/3$, which is the lower threshold for extremal configurations in the plane. We provide a brief sketch of the analytic estimate. 

Fix one of the four spherical triangles \(A=A_i\) and set
\(\Omega=\mathbb S^2\setminus A\). By separation of variables, the
degree of homogeneity \(\alpha\) satisfies
\(\alpha(\alpha+1)=\lambda_1(\Omega)\), where \(\lambda_1(\Omega)\)
is the first Dirichlet eigenvalue of the Laplace--Beltrami operator
on \(\Omega\). Thus, it suffices to show that \(\lambda_1(\Omega)<10/9\).

Let \(d\) denote the geodesic distance to \(A\) and take
\(u=\sin(\min\{d,\pi/2\})\) as a test function in \(H^1_0(\Omega)\).
Since \(\lvert\nabla_{\mathbb S^2}d\rvert=1\) almost everywhere in
\(\Omega\), we have \(\lvert\nabla_{\mathbb S^2}u\rvert^2+u^2=1\)
almost everywhere in \(\Omega\). To compute the Dirichlet energy of
\(u\), let \(L=3\arccos(-1/3)\) be the perimeter of \(A\). For
\(0<t<\pi/2\), the level curve \(\{d=t\}\) consists of three arcs
parallel to the sides of \(A\), of total length \(L\cos t\), joined
by three circular arcs centered at the vertices. Each circular arc
has length \((\pi/3)\sin t\), since the exterior angle at each vertex
is \(\pi/3\). The coarea formula therefore gives
\[
E:=\int_\Omega \lvert\nabla_{\mathbb S^2}u\rvert^2\,d\sigma
=\int_0^{\pi/2}\cos^2 t\,\bigl(L\cos t+\pi\sin t\bigr)\,dt
=\frac{2L+\pi}{3}.
\]
Since \(\lvert\Omega\rvert=3\pi\), it follows that
\(\int_\Omega u^2\,d\sigma=3\pi-E\). Hence
\[
\lambda_1(\Omega)\leq\frac{E}{3\pi-E}
=\frac{2L+\pi}{8\pi-2L}
=1.068509\ldots < \frac{10}{9},
\]
which proves that \(\alpha<2/3\). A finite element approximation
of the first Dirichlet eigenvalue on \(\Omega\) yields
\(\alpha\approx 0.6153\).

This discussion shows that, while for $d=k=3$ the lowest possible degree for extremal configurations is independent of the dimension, when $k > 3$ this is no more the case.

A classification of minimizing configurations would clearly be even more desirable, but obtaining one in full generality appears to be extremely difficult.
\end{remark}

\section{Optimal regularity when $k=4$}\label{sec: k=4}

In this Section, we complete the proof of Theorem \ref{thm: reg N=2 k=4}. We have already observed that, as a direct consequence of Theorem \ref{thm:improved uniform Holder}, any function in $\cM^{d,4}_{\loc}(\Omega)$ with $\Omega \subset \R^2$ is $C^{0,\alpha}$ regular, for every $\alpha \in (0,3/4)$. 

\begin{proof}[Proof of Theorem \ref{thm: reg N=2 k=4}]
It remains to prove the $C^{0,3/4}$ regularity of functions in $\cM^4_{\loc}$, and the optimality of the result. 

\smallskip

\textbf{Step 1)} If $\mf{v} \in \cM^4_{\loc}(\Omega)$, then $\mf{v} \in C^{0,3/4}_{\loc}(\Omega)$.

\noindent We focus on the case when no component of $\mf{v}$ vanishes identically, otherwise the proof is trivial. We show that, for every $x_0 \in \Omega$, there exists $r>0$ such that $\mf{v} \in C^{0,3/4}(\overline{B_r(x_0)})$. 

If a single component, say $v_1$, vanishes at $x_0$, then $v_1 \equiv 0$ in a neighborhood of $x_0$, and $v_2$, $v_3$ and $v_4$ are positive harmonic functions therein. Thus, $\mf{v}$ is smooth close to $x_0$.

If $x_0$ is a double point, resp. a triple point, then Lemma \ref{lemma:positive implies remainings are minimal} and the known results about total segregation \cite{CL08, TaTe12} or partial segregation with $3$ components \cite{SoTe2} imply that $\mf{v}$ is Lipschitz continuous, resp. $C^{0,3/4}$ regular, close to $x_0$.

Thus, it remains to consider only the case when $x_0 \in \Gamma_{\mf{v}}^4$. We start with a few preliminary observations. By Proposition \ref{prop: conv blow-up}, every blow-up of $\mf{v}$ at $x_0$ is a $\gamma$-homogeneous element of $\mathcal M^4_{loc}(\mathbb R^2)$ with four nontrivial components, where $\gamma=N(v,x_0,0^+)$. Hence $\gamma\ge1$ by Lemma \ref{lem:hom4}. Moreover, since singular points are discrete by Theorem \ref{thm: nodal set}, there exists $r_0>0$ such that $\Gamma_{\mf{v}} \cap (B_{r_0}(x_0) \setminus \{x_0\})$ consists of double points. Now, by the monotonicity of the frequency, we have that
\[
r \mapsto \frac{H(\mf{v},x_0,r)}{r^{2\gamma}} \quad \text{is non-decreasing},
\]
and $N(\mf{v},x_0,\,\cdot)$ is bounded for small radii. Therefore, recalling that we are in dimension $N=2$, if necessary replacing $r_0$ with a smaller quantity we have that
\begin{equation}\label{25111}
\int_{B_r(x_0)} |\nabla \mf{v}|^2\,dx =N(\mf{v},x_0,r) H(\mf{v},x_0,r) \le C r^{2\gamma} \le C r^{2} \qquad \forall r \in (0,r_0).
\end{equation}
Let $f=|\nabla \mf{v}|^2$. We claim that $f$ is locally subharmonic in $B_{r_0}(x_0) \setminus \{x_0\}$. Indeed, if $y \in \Gamma_{\mf{v}}^2 \cap (B_{r_0}(x_0) \setminus \{x_0\})$, then two components of $\mf{v}$, say $v_1$ and $v_2$, are the positive and the negative part of a harmonic function $h$ close to $y$, while $v_3$ and $v_4$ are themselves harmonic. Therefore
\[
\begin{split}
\Delta f &= \Delta (|\nabla h|^2 + |\nabla v_3|^2 + |\nabla v_4|^2) \\
&= 2 \left[ |D^2 h|^2 + \nabla h \cdot \nabla (\Delta h) + |D^2 v_3|^2 + \nabla v_3\cdot \nabla (\Delta v_3) + |D^2 v_4|^2 + \nabla v_4 \cdot \nabla (\Delta v_4)\right] \ge 0
\end{split}
\]
close to $y$, and a similar computation also holds if $y \in \Gamma_{\mf{v}}^1 \cap (B_{r_0}(x_0) \setminus \{x_0\})$. As a consequence, for every $y \neq x_0$ with $s=|y-x_0|<r_0/2$, the mean value inequality and \eqref{25111} give
\[
|\nabla \mf{v}(y)|^2 \le \frac{C}{s^2} \int_{B_{s/2}(y)} |\nabla \mf{v}|^2\,dx \le \frac{C}{s^2} \int_{B_{2s}(x_0)} |\nabla \mf{v}|^2\,dx \le C,
\]
with $C>0$ depending on $N$ and on $\mf{v}$, but not on $y$. This proves that $\mf{v} \in W^{1,\infty}(B_{r_0/2}(x_0))$, and completes the proof of this step.

\smallskip

\textbf{Step 2)} There exists $\mf{v} \in \cM^{4}_{\loc}(B_1)$ such that $\mf{v} \not \in C^{0,3/4+\eps}_{\loc}(B_1)$, for any $\eps>0$.

\noindent Let $\mf w:B_1\to \R^3$ be the three-component homogeneous configuration defined in polar coordinates by
$$
    \mf w(r,\theta)=r^{3/4} \bs \psi(\theta),
$$
where 
\begin{equation*}
\psi_1(\theta)=
\begin{cases}
\sin\left(\dfrac{3}{4}\theta\right)
& \text{if } 0\leq\theta\leq\dfrac{4\pi}{3},\\[6pt]
0
& \text{if } \dfrac{4\pi}{3}<\theta<2\pi,
\end{cases}
\qquad
\psi_2(\theta)=\psi_1\left(\theta-\frac{2\pi}{3}\right),
\qquad
\psi_3(\theta)=\psi_1\left(\theta-\frac{4\pi}{3}\right),
\end{equation*}
which belongs to $\cM^3_{\bs \psi}(B_1)$ by \cite[Theorem 1.7]{SoTe2}. 
We claim that, for every constant $c \ge \sqrt{3}$,
$$\mf v:=(w_1,w_2,w_3,c)\in \cM^4_{(\bs\psi,c)}(B_1).
$$

To prove the claim, let $\mf{u} \in H^1(B_1,\Sigma_{4})$ be any competitor for $\mf{v}$, and let
\[
z_i:= \min\left\{u_i, \frac{u_4}{\sqrt{3}}\right\} \qquad i=1,2,3.
\]
Then $z_1 z_2 z_3 \equiv 0$ in $B_1$. Indeed, if $u_4 =0$, then each $z_i$ vanishes, while if $u_4>0$, then at least one component $u_i=0$. Moreover, $\mf{z}=\boldsymbol{\psi}$ on $\pa B_1$, since on the sphere 
\[
0 \le u_i =\psi_i \le 1 \le \frac{c}{\sqrt{3}} = \frac{u_4}{\sqrt{3}}.
\]
This means that $\mf{z}$ is an admissible competitor in $\cM^3_{\boldsymbol{\psi}}$ for the minimizer $\mf{w}$. To estimate its energy, we note that
\[
\sum_{i=1}^3|\nabla z_i|^2 \le \sum_{i=1}^3 \left(|\nabla u_i|^2 + \frac{1}{3}|\nabla u_4|^2\right) \leq \sum_{i=1}^4 |\nabla u_i|^2.
\]
Therefore, denoting by $E^k$ the energy functional of the $k$-components problem, we deduce that
\[
E^4(\mf{v}, B_1) = E^3(\mf{w},B_1) \le E^3(\mf{z},B_1) \le E^4(\mf{u},B_1)
\]
for every $\mf{u} \in H^1(B_1,\Sigma_4)$ with $\mf{u}-\mf{v} \in H^1_0(B_1,\R^4)$. This proves that $\mf{v}$ is a minimizer, and completes the proof.

\smallskip

\textbf{Step 3)} For every $d \ge 5$, there exists $\mf{v} \in \cM^{d,4}_{\loc}(B_1)$ such that $\mf{v} \not \in C^{0,3/4+\eps}_{\loc}(B_1)$, for any $\eps>0$.

\noindent It is sufficient to consider the previous example in $\cM^4_{\loc}$, and add $d-4$ trivial components.
\end{proof}

\section{On minimizers in $\cM^{4,3}_{\loc}$}\label{sec:4-3}
The aim of this section is to study elements of $\cM_{\loc}^{4,3}(\Omega)$ and to prove Theorems \ref{thm:struttura L43}-\ref{thm:classification frequencies S 4-3}. We devote a separate subsection to each theorem.

\subsection{Proof of Theorem \ref{thm:struttura L43}}
We now recall that, by Proposition \ref{prop: conv blow-up}, every $x_0\in \Gamma_{\mf{v}}^4$ admits a blow-up $\mf w$. We recall the definition of $\mathcal{T}$, $\mathcal{T}_A$ and $\mathcal{S}$ given in \eqref{def insiemi T S etc}.
We introduce the condition
\begin{equation}\label{eq:condition A}\tag{A}
	v_1 v_2 = v_3 v_4 \equiv 0 \quad \text{in } B_r(x_0) \quad \text{for some } r>0, \text{ up to relabelling}.
\end{equation}
This identifies points near which the components can be divided into two totally segregated pairs. In that case, we can give a precise local description of $\mf v$.

\begin{lemma}\label{lem:same vanishing order harmonics}
	Let $\mf v\in\cM_{\loc}^{4,3}(\Omega)$ and assume that
	\eqref{eq:condition A} holds at $x_0 \in \Gamma_{\mf{v}}^4$.
	Then $f:=v_1-v_2$ and $g:=v_3-v_4$
	are harmonic in $B_\rho(x_0)$ for every $\rho<r$.
	Moreover, provided that both are nontrivial near $x_0$,
	they have the same vanishing order at $x_0$.
\end{lemma}

\begin{proof}
	Suppose by contradiction that $f$ is not harmonic
	in $B_\rho(x_0)$, and let $h$ be its harmonic
	replacement in this ball. Then
	$\tilde{\mf v}=(h^+,h^-,v_3,v_4)$
	is an admissible competitor by \eqref{eq:condition A}.
	By the Dirichlet principle,
	\[
	\begin{aligned}
		E(\tilde{\mf v},B_\rho(x_0))
		&=\frac12\int_{B_\rho(x_0)}
		\bigl(|\nabla h|^2+|\nabla g|^2\bigr)\,dx<\frac12\int_{B_\rho(x_0)}
		\bigl(|\nabla f|^2+|\nabla g|^2\bigr)\,dx
		=E(\mf v,B_\rho(x_0)),
	\end{aligned}
	\]
	contradicting the minimality of $\mf v$.
	The harmonicity of $g$ follows analogously.
	
	Let now $m$ and $n$ be the vanishing orders
	of $f$ and $g$ at $x_0$, respectively,
	and suppose by contradiction that $m<n$.
	Since $f$ and $g$ are harmonic, we have
	\[
	f(x_0+rx)=r^m p_m(x)+o(r^m),
	\qquad
	g(x_0+rx)=o(r^m),
	\]
	where $p_m$ is a nonzero homogeneous harmonic
	polynomial of degree $m$. In particular,
	\[
	H(\mf v,x_0,r)=c\,r^{2m}+o(r^{2m}),
	\qquad
	c=\int_{\partial B_1}p_m^2\,d\sigma>0.
	\]
	Hence the normalized blow-ups
	\[
	\mf v_r(x):=
	\frac{\mf v(x_0+rx)}
	{\sqrt{H(\mf v,x_0,r)}}
	\]
	converge up to a constant, as $r\to0^+$, to
	\[
	\mf V=\bigl((p_m)^+,(p_m)^-,0,0\bigr)
	\]
	strongly in $L^2_{\loc}(\mathbb R^N)$
	and weakly in $H^1_{\loc}(\mathbb R^N)$. By Proposition \ref{prop: conv blow-up}, $\mf V\in\cL_{\loc}^{4,3}(\mathbb R^N)=\cM_{\loc}^{4,3}(\mathbb R^N)$. This contradicts
	Lemma \ref{lem:one vanishing implies other harmonic},
	since the first two components of $\mf V$
	cannot be simultaneously positive, and the
	proof is complete.
\end{proof}

\begin{lemma}\label{lem:same slope in T_A}
	Let $\mf U\in\cM_{\loc}^{4,3}(\R^N)$ be homogeneous with respect to the origin, one-dimensional, and non-constant. Then there exists $a>0$ and $\nu \in \S^{N-1}$ such that, up to relabeling,
	$$\mf U(x)=a((x\cdot \nu)_+,(x\cdot \nu)_-,(x\cdot \nu)_+,(x\cdot \nu)_-).
	$$
\end{lemma}
\begin{proof}
Since $U$ is one-dimensional, there exists $\mf{w} \in H^1_{\loc}(\R,\Sigma_{4,3})$ such that $\mf{U}(x)=\mf{w}(x \cdot \nu)$ for some $\nu \in \mathbb{S}^{N-1}$, with $\mf{w}$ continuous, homogeneous, non-constant, and non-trivial. 

We aim to show that each component is positive on exactly a half-line $(-\infty,0)$ or $(0,+\infty)$, and trivial on the other. Since $\mf{w} \not \equiv 0$, we can suppose that $w_1 \not \equiv 0$, and, by homogeneity, that $w_1(1)>0$ (if not, we have $w_1(-1)>0$ and we can argue in a similar way). Assume that also $w_1(-1)>0$. Then $w_1>0$ in $\R \setminus \{0\}$ and, by partial segregation, $(w_2,w_3,w_4)$ is a totally segregated triple in $\R \setminus \{0\}$; by continuity, it is in fact a totally segregated triple in $\R$. Then, as observed in Remark \ref{rmk:total segregation implies harmonicity 4-3}, the function $w_1$ is harmonic in $\R$, in contradiction with the maximum principle. This shows that $w_1$ (and any other component) can be positive at most on a half-line. It remains to exclude that one component vanishes identically. Suppose that $w_1 \equiv 0$ in $\R$. If another component vanishes identically, then any non-trivial component is constant. What we proved so far and the segregation condition in $\cM^{4,3}_{\loc}$ imply that, up to a relabelling, either $w_2,w_3>0$ in $(0,+\infty)$ and $w_4>0$ in $(-\infty,0)$, or $w_2,w_3>0$ in $(-\infty,0)$ and $w_4>0$ in $(0,+\infty)$. But both configurations are clearly non-minimal.  

At this point, it is clear that up to a relabelling we have that $w_1,w_3>0$ in $(0,+\infty)$ and $w_2,w_4>0$ in $(-\infty,0)$. By Lemma \ref{lem:same vanishing order harmonics} for the pairs $(U_1,U_2)$ and $(U_3,U_4)$, and harmonicity, we deduce that $\mf U(x)=(a(x\cdot \nu)_+,a(x\cdot \nu)_-, b(x\cdot \nu)_+,b(x\cdot \nu)_-)$ for some $a,b\geq 0$. On the other hand, Lemma \ref{lem:same vanishing order harmonics} also applies to $(U_1,U_4)$ and $(U_2,U_3)$, and hence necessarily $a=b$.
\end{proof}

At this point we can give a precise description of $\cT_A$, which is the set of points of $\mathcal{T}$ such that \eqref{eq:condition A} holds.

\begin{proposition}\label{prop:T_A structure}
	Let $\mf v\in\cM_{\loc}^{4,3}(\Omega)$. Then $\cT_A=\cR_A \sqcup \Sigma_A$, where $\cR_A$ is a union of $(N-1)$-dimensional smooth hypersurfaces and $\dim_\cH(\Sigma_A)\leq N-2$.
\end{proposition}

\begin{proof}
	Let $x_0\in \cT_A$. By Lemma \ref{lem:same vanishing order harmonics}, up to relabeling, $\mf v=(f_+,f_-,g_+,g_-)$, where $f$ and $g$ are harmonic and $f(x_0)=g(x_0)$. Notice that the existence of a one-dimensional blow-up together with Lemma \ref{lem:same slope in T_A} implies that
	$$
	\nabla f(x_0)=\pm\nabla g(x_0)\neq 0.
	$$ 
	Possibly swapping the third and fourth components, we can assume $\nabla f(x_0)= \nabla g(x_0)$ and we let $r>0$ be small enough such that $\nabla f\cdot \nabla g>0$ in $B_r(x_0)$. Set $w:=f-g$, which is harmonic; for every $y\in \cT_A\cap B_r(x_0)$, there are two possibilities:
	\begin{itemize}
		\item $w\equiv 0$ in $B_\rho(y)$ for some $\rho>0$, then $f=g$ in $B_\rho(y)$ and therefore $\Gamma_{\mf v}^4\cap B_\rho(y)=\{f=0\}\cap B_\rho(y)$, which is a smooth $(N-1)$-dimensional hypersurface. We call the set of such points $\cR_A$, which is relatively open in $\cT_A$, and we set $\Sigma_A=\cT_A\setminus \cR_A$;
		\item $w\not \equiv 0$ in any $B_\rho(y)$, $\rho>0$. Then, since $\nabla f(y)=\pm\nabla g(y)\neq 0$ and $\nabla f\cdot \nabla g>0$, we have $\nabla f(y)=\nabla g(y)$, whence $\nabla w(y)=0$. Since $w(y)=0$, we obtain that $\Sigma_A\cap B_r(x_0)\subset \{w=\nabla w=0\}$, which has Hausdorff dimension at most $N-2$. \qedhere
	\end{itemize}
\end{proof}

We now estimate the dimension of the set $\cS=\Gamma_{\mf v}^4\setminus \cT$. This is the set of points which do not admit any one-dimensional blow-up at $x_0$.
To this aim, we use White's stratification theorem, developed in \cite{White_1997}. We briefly recall here the abstract framework (we refer to \cite{FMS} for a similar application) and then we apply it to elements of $\cM_{\loc}^{4,3}$.

\begin{definition}
	An upper semicontinuous function
	$g:\mathbb R^N\to[0,+\infty)$ is said to be
	\emph{conical} if $g(z)=g(0)$ implies
	\[
	g(z+\lambda y)=g(z+y)
	\qquad
	\text{for every }y\in\mathbb R^N,\ \lambda>0.
	\]
	
	A family $\mathcal G$ of conical functions is said to
	be \emph{compact} if, for every sequence
	$(g_m)_m\subset\mathcal G$, there exist a subsequence
	$(g_{m_j})_j$ and $g\in\mathcal G$ such that
	\begin{equation}\label{eq:compactness ineq}
		\limsup_{j\to\infty}g_{m_j}(y_j)\leq g(y)
	\end{equation}
	for every $y\in\mathbb R^N$ and every sequence
	$y_j\to y$.
\end{definition}

For a conical function $g$, we define its
\emph{spine} by
\[
S_g:=\{z\in\mathbb R^N:g(z)=g(0)\}.
\]
As shown in \cite[Theorem 3.1]{White_1997}, $S_g$ is a linear subspace
of $\mathbb R^N$. More precisely,
\[
S_g=
\bigl\{
z\in\mathbb R^N:
g(y+z)=g(y)\ \text{for all }y\in\mathbb R^N
\bigr\},
\]
namely $S_g$ is the set of points with respect to which $g$ is translation invariant. We set, for every $k\in\{0,\ldots,N\}$,
\[
\Sigma^k:=
\left\{
x\in\Omega:
f(x)>0,\quad
\sup_{g\in\mathcal G(x)}\dim S_g\leq k
\right\}.
\]

\begin{theorem}[{White's stratification principle, \cite[Theorem 3.2]{White_1997}}]
\label{thm:white_abstract}
	Let $f:\Omega\to[0,+\infty)$ be upper
	semicontinuous and suppose that, for every
	$x\in\Omega$, there exists a nonempty compact
	family $\mathcal G(x)$ of conical functions
	satisfying the following properties:
	\begin{enumerate}
		\item For every $g\in\mathcal G(x)$,
		\[
		g(0)=f(x).
		\]
		
		\item For every sequence $\rho_m\downarrow0$,
		there exist a subsequence $(\rho_{m_j})_j$
		and a function $g\in\mathcal G(x)$ such that
		\[
		\limsup_{j\to\infty}
		f(x+\rho_{m_j}y_j)\leq g(y)
		\]
		for every $y\in B_1$ and every sequence
		$y_j\to y$.
	\end{enumerate}
	Then $\Sigma^0$ is at most countable and
	\[
	\dim_{\mathcal H}\Sigma^k\leq k
	\qquad
	\text{for every }k\in\{1,\ldots,N\}.
	\]
\end{theorem}

We now show how the preceding framework applies
to three-wise segregated Dirichlet minimizers.

\medskip

For every $x_0\in\Gamma_{\mathbf v}^4$ and every
sequence $\rho_m\downarrow 0$, we consider, as in Section \ref{sec:blow up} the
blow-up sequence
\[
\mf{v}_m(x):= \frac1{H(\mf{v},x_0,\rho_m)^{1/2}} \mf{v}(x_0+\rho_m x), \quad x \in \Omega_m:= \frac{\Omega-x_0}{\rho_m},
\]
where $H$ is defined in \eqref{eq:def almgren segr}.
Notice that
\[
H(\mathbf v_m,0,1)=1,
\qquad
D(\mathbf v_m,0,1)
=N(\mathbf v,x_0,\rho_m).
\]
By Proposition \ref{prop: conv blow-up}, up to subsequences,
\[
\mathbf v_{m}\longrightarrow\mathbf w
\]
locally strongly in $H^1(\mathbb R^N;\mathbb R^d)$
and locally uniformly, where $\mathbf w$ is an
element of $\cM_{\loc}^{4,3}(\mathbb R^N)=\cL_{\loc}^{4,3}(\mathbb R^N)$.
Moreover, $\mathbf w$ is $\alpha$-homogeneous, with
\[
\alpha=N(\mathbf v,x_0,0^+)>0.
\]
The blow-up limit may not be unique, but any such limit enjoys these properties. We denote by $\mathrm{Bl}(\mathbf v,x_0)$
the family of all blow-up limits obtained in this
way. 
\begin{lemma}
	\label{lem:almgren dei blowup è conica}
	Let $\mathbf w\in\cM_{\loc}^{4,3}(\mathbb R^N)$ be
	$\alpha$-homogeneous, with
	$\alpha>0$. Then $N(\mathbf w,\cdot,0^+)$ is an upper
	semicontinuous conical function.
\end{lemma}

\begin{proof}
	The upper semicontinuity follows from Lemma \ref{lemma:Gamma^k int vuoto}. We therefore need only to show that $N(\mf w,\cdot,0^+)$ is $0$-homogeneous with respect to any point $z$ such that $N(\mf w,z,0^+)=N(\mf w,0,0^+)=\alpha$.
	
	We claim that $\mathbf w$ is also $\alpha$-homogeneous
	with respect to $z$. Indeed, for every $r>0$,
	\begin{equation*}	
	N(\mf w,z,r)=\frac{D(\mf w,z,r)}{H(\mf w,z,r)}\leq N(\mf w,0,r+|z|)\left(\frac{r+|z|}{r}\right)^{N-2}\frac{H(\mf w,0,r+|z|)}{H(\mf w,0,r)}\frac{H(\mf w,0,r)}{H(\mf w,z,r)},
	\end{equation*}	
	whence
	\begin{equation}\label{eq:8}
		\limsup_{r\to\infty} N(\mf w,z,r)\leq \alpha \limsup_{r\to\infty} \frac{H(\mf w,0,r+|z|)}{H(\mf w,0,r)}\frac{H(\mf w,0,r)}{H(\mf w,z,r)}.
	\end{equation}
	Now notice that, by homogeneity, for every $s>0$
	$$
	H(\mf w,0,s)=s^{2\alpha}\int_{\partial B_1} w^2 \, d\sigma,
	$$
	thus
	$$\lim_{r\to\infty} \frac{H(\mf w,0,r+|z|)}{H(\mf w,0,r)}=1.
	$$
	We now show that
	\begin{equation}\label{eq:H ratio infinity}
		\lim_{r\to+\infty}
		\frac{H(\mf w,0,r)}{H(\mf w,z,r)}=1.
	\end{equation}
	Indeed, by the change of variables $x=z+r\theta$ and the
	$\alpha$-homogeneity of $\mf w$, we obtain
	\begin{equation*}
		H(\mf w,z,r)=\int_{\mathbb S^{N-1}}
		|\mf w(z+r\theta)|^2\,d\sigma(\theta)=r^{2\alpha}
		\int_{\mathbb S^{N-1}}
		\left|\mf w\left(\theta+\frac zr\right)\right|^2
		\,d\sigma(\theta).
	\end{equation*}
	In particular,
	\[
	H(\mf w,0,r)
	=r^{2\alpha}
	\int_{\mathbb S^{N-1}}|\mf w(\theta)|^2
	\,d\sigma(\theta).
	\]
	Therefore,
	\[
	\frac{H(\mf w,0,r)}{H(\mf w,z,r)}
	=
	\frac{
		\displaystyle\int_{\mathbb S^{N-1}}
		|\mf w(\theta)|^2\,d\sigma(\theta)
	}{
		\displaystyle\int_{\mathbb S^{N-1}}
		\left|\mf w\left(\theta+\frac zr\right)\right|^2
		\,d\sigma(\theta)
	}.
	\]
	Since $\mf w$ is continuous, we have
	\[
	\mf w\left(\theta+\frac zr\right)
	\longrightarrow\mf w(\theta)
	\quad\text{uniformly for }\theta\in\mathbb S^{N-1}
	\]
	as $r\to+\infty$, and passing to the limit this yields
	\eqref{eq:H ratio infinity}.
	
	Recalling \eqref{eq:8}, $N(\mf w,z,r)=\alpha$ for every $r>0$, and by Proposition \ref{prop:almgren segregated} this proves that $\mf w$ is $\alpha$-homogeneous with respect to $z$. Finally, a simple change of variables shows that $N(\mf w,\cdot,0^+)$ is $0$-homogeneous with respect to $z$, and the proof is complete.
\end{proof}

The function to which White's
stratification principle will be applied is
\[
f(x):=
N(\mathbf v,x,0^+) \quad \forall x\in \Omega.
\]
For every $x\in\Gamma_{\mathbf v}^4$ (where $f(x)\geq \nu(k,N)$ by Lemma \ref{lem: N >=}), we set
\[
\mathcal G(x):=
\left\{
N({\mathbf w},\cdot,0^+): 
\mathbf w\in\mathrm{Bl}(\mathbf v,x)
\right\},
\]
whereas for $x\notin\Gamma_{\mathbf v}^4$ (such that $f(x)=0$) we set $\mathcal G(x):=\{0\}$. 

We now check that the choice of $f$ and $\cG(x)$ above falls in the abstract framework.
\begin{proposition}
	\label{prop:white_hypotheses}
	$f$ and $\mathcal G(x)$ satisfy
	the structural hypotheses of
	Theorem~\ref{thm:white_abstract}.
\end{proposition}

\begin{proof}
	The upper semicontinuity of $f$ follows by Lemma \ref{lemma:Gamma^k int vuoto}. By Lemma \ref{lem:almgren dei blowup è conica}, the functions in $\mathcal{G}(x)$ are conical. We now check the other assumptions in steps.
	
	\medskip
	\noindent
	\emph{Compactness of $\mathcal G(x)$.}
	If \(x\notin\Gamma_{\mathbf v}^4\), then \(\mathcal G(x)=\{0\}\) is compact.
Fix \(x\in\Gamma_{\mathbf v}^4\) and let
\(g_m=N(\mathbf w_m,\cdot,0^+)\in \mathcal G(x)\), where
\(\mathbf w_m\in\operatorname{Bl}(\mathbf v,x)\).
By the definition of a blow-up limit, we may choose radii
\(r_m\downarrow0\) such that \(B_{mr_m}(x)\Subset\Omega\) and
\[
\|\mathbf v_{x,r_m}-\mathbf w_m\|_{H^1(B_m)}
+
\|\mathbf v_{x,r_m}-\mathbf w_m\|_{C^0(\overline{B_m})}
< \frac1m .
\]
By Proposition~\ref{prop: conv blow-up}, up to a subsequence,
\(\mathbf v_{x,r_m}\to\mathbf w\) strongly in
\(H^1_{\mathrm{loc}}(\mathbb R^N)\) and locally uniformly,
for some \(\mathbf w\in\operatorname{Bl}(\mathbf v,x)\).
The same convergence therefore holds for \(\mathbf w_m\).

    Set $g:=N(\mf w,\cdot, 0^+)$. We claim that it satisfies the inequality in \eqref{eq:compactness ineq}. For every sequence $y_m\to y$ and every fixed $s>0$, the monotonicity of $N$ by Proposition \ref{prop:almgren segregated} gives
	\[
	g_m(y_m)\leq N(\mathbf w_m,y_m,s).
	\]
	Passing to the limit and using strong \(H^1_{\mathrm{loc}}\) convergence for the Dirichlet integrals and local uniform convergence for the heights, we obtain
	\[
	\limsup_{m\to\infty}g_m(y_m)
	\leq N(\mathbf w,y,s).
	\]
	Letting $s\downarrow0$, we infer
	\[
	\limsup_{m\to\infty}g_m(y_m)
	\leq N(\mathbf w,y,0^+)=g(y).
	\]
	
	\medskip
	\noindent
	\emph{Compatibility conditions $(1)$ and $(2)$}
	
	Condition $(1)$ follows immediately from the homogeneity of blow-ups: for every $\mf w\in \mathrm{Bl}(\mf v,x)$
	\[
	g(0)=N(\mathbf w,0,0^+)
	=N(\mathbf v,x,0^+)=f(x).
	\]
	
	To verify $(2)$, observe that the case $x\not\in \Gamma_{\mf v}^4$ is trivial, so fix $x\in \Gamma_{\mf v}^4$. Take any sequence $\rho_m\downarrow0$: by Proposition \ref{prop: conv blow-up}, there exists a subsequence $m_j\to +\infty$ such that $\mathbf v_{\rho_{m_j}}\to\mathbf w$ locally strongly in $H^1$ and locally uniformly, for some
	$\mathbf w\in\mathrm{Bl}(\mathbf v,x)$.
	
	Let $y_j\to y\in B_1$. For every fixed
	$s>0$, by monotonicity and scaling,
	\[
		f(x+\rho_{m_j} y_j)=N(\mf v, x+\rho_{m_j} y_j, 0^+)
		\leq N(\mf v, x+\rho_{m_j} y_j, \rho_{m_j}s)\\
		=N(\mathbf v_{x,\rho_{m_j}},y_j,s).
	\]
	Consequently,
	\[
	\limsup_{j\to\infty}f(x+\rho_{m_j}y_j)
	\leq N(\mathbf w,y,s).
	\]
	and letting $s\downarrow0$ yields
	\[
	\limsup_{j\to\infty}f(x+\rho_{m_j} y_{j})
	\leq N(\mf w,y,0^+)=g(y),
	\]
	where $g(\cdot)=N(\mf w,\cdot,0^+) \in \mathcal G(x)$, and the proof is complete.
\end{proof}

\begin{proposition}\label{prop:dim S}
	Let $\mf v\in\cM_{\loc}^{4,3}(\Omega)$. Then
	\[
	\dim_{\mathcal H}\cS\leq N-2,
	\]
    and, if $N=2$, then $\mathcal{S}$ is countable.
\end{proposition}

\begin{proof}
	We claim that $\cS\subseteq\Sigma^{N-2}$.
	Indeed, let $x_0\in\cS$. By definition,
	every blow-up $\mf w\in\mathrm{Bl}(\mf v,x_0)$
	is not one-dimensional. It is straightforward to see that the spine $S_{\mf w}$ coincides with the largest linear subspace along which
	$\mf w$ is translation invariant: indeed, any subspace along which $\mf w$ is translation invariant is contained in $S_{\mf w}$. On the other hand, for every $z\in S_{\mf w}$, using the homogeneity of $\mf w$ with respect to $0$ and $z$ established in Lemma \ref{lem:almgren dei blowup è conica},
	$$
	\mf w(y)=w(z+y-z)=2^{\alpha}\mf w(z+\frac{y-z}{2})=2^{\alpha}\mf w(\frac{z+y}{2})=\mf w(z+y) \quad \forall y\in \R^N.
	$$
	Since $\mf w$ is nontrivial and positively
	homogeneous, we have thus $\dim S_{\mf w}\leq N-1$.
	If $\dim S_{\mf w}=N-1$, then
	$\mf w$ is
	one-dimensional, which is not possible.
	
	Consequently, $\dim S_{\mf w}\leq N-2$ for every $\mf w\in\mathrm{Bl}(\mf v,x_0)$, and this proves the claim. Applying
	Theorem \ref{thm:white_abstract} with the function
	$f$ and the families $\mathcal G(x)$ introduced
	in Proposition \ref{prop:white_hypotheses}, the proof is complete.
\end{proof}

We are now in a position to prove the main result concerning the structure of $\Gamma_{\mf v}^4$.
\begin{proof}[Proof of Theorem \ref{thm:struttura L43}]
    Applying Federer's principle as in the first part of the proof of Proposition \ref{prop:dim Gamma_k}, we obtain that $\dim(\Gamma_{\mf v}^4)\leq N-1$. Every \(x_0\in \mathcal{T}\) admits a one-dimensional blow-up limit,
which has degree one by Lemma~\ref{lem:same slope in T_A}. Hence
\(N(\mathbf{v},x_0,0^+)=1\) by Proposition~\ref{prop: conv blow-up}. The rest of the theorem follows by Propositions \ref{prop:T_A structure} and \ref{prop:dim S}. 
\end{proof}

\subsection{Proof of Theorem \ref{thm:Sigma_A non vuoto}}
\begin{proof}
    Set
    \[
	f(x)=x_1+x_2x_3x_4,\qquad
	g(x)=x_1-x_2x_3x_4,
	\]
	and $\mf{v} =(f^+, f^-, g^+, g^-)$. We first show that $\mf v\in\cM_{\loc}^{4,3}(B_1)$.
	Define
	\[
	F_1=\nabla f,\quad F_2=-\nabla f,\quad
	F_3=\nabla g,\quad F_4=-\nabla g.
	\]
	Notice that $\operatorname{div}F_i=0$ and
	\[
	|F_i|^2=\lambda:=
	1+x_3^2x_4^2+x_2^2x_4^2+x_2^2x_3^2
	\]
	for every $i=1,\ldots,4$. Let $B_r(x_0)\ssubset B_1$ and let $\mf u$
	be an admissible competitor for $\mf v$
	in $B_r(x_0)$. Since $\mf u$ satisfies
	the partial $3$-wise segregation condition,
	at most two components are positive at
	each point. Hence, using
	\[
	|\nabla u_i|^2
	=|\nabla u_i-F_i|^2-|F_i|^2
	+2F_i\cdot\nabla u_i,
	\]
	and the fact that $\nabla u_i=0$ a.e.
	on $\{u_i=0\}$, we obtain
	\[
		E(\mf u,B_r(x_0))=\frac12\sum_{i=1}^4\int_{B_r(x_0)}
		|\nabla u_i|^2\,dx \geq -\int_{B_r(x_0)}\lambda\,dx
		+\sum_{i=1}^4\int_{B_r(x_0)}
		F_i\cdot\nabla u_i\,dx.
	\]
	Since $\mf u-\mf v\in
	H_0^1(B_r(x_0),\mathbb R^4)$ and
	$\operatorname{div}F_i=0$, integration
	by parts yields
	\[
	\begin{aligned}
		\sum_{i=1}^4\int_{B_r(x_0)}
		F_i\cdot\nabla u_i\,dx
		&=\sum_{i=1}^4\int_{B_r(x_0)}
		F_i\cdot\nabla v_i\,dx=\int_{B_r(x_0)}
		\bigl(|\nabla f|^2+|\nabla g|^2\bigr)\,dx\\
		&=2\int_{B_r(x_0)}\lambda\,dx
		=2E(\mf v,B_r(x_0)).
	\end{aligned}
	\]
	Consequently,
	\[
		E(\mf u,B_r(x_0))
		\geq -\int_{B_r(x_0)}\lambda\,dx
		+2E(\mf v,B_r(x_0))=E(\mf v,B_r(x_0)),
	\]
	which proves that $\mf v\in\cM_{\loc}^{4,3}(B_1)$.
	
	\medskip
	We now show that $\Sigma_A\neq\emptyset$.
	Set $p(x):=x_2x_3x_4$, so that
	$f=x_1+p$ and $g=x_1-p$.
	Since
	\[
	\Gamma_{\mf v}^4
	=\{f=g=0\}\cap B_1
	=\{x_1=p(x)=0\}\cap B_1,
	\]
	we have
	\[
	\Gamma_{\mf v}^4
	=\bigl(
	\{x_1=x_2=0\}
	\cup\{x_1=x_3=0\}
	\cup\{x_1=x_4=0\}
	\bigr)\cap B_1.
	\]
	
	For every $z\in\Gamma_{\mf v}^4$,
	\[
	\nabla f(z)=e_1+\nabla p(z),\qquad
	\nabla g(z)=e_1-\nabla p(z),
	\]
	where $\nabla p(z)\perp e_1$.
	Since $f$ and $g$ are smooth, the normalized blow-ups converge, without extracting subsequences and up to constants, to
	\[
	\mf V(x)=
	\left(
	(a\cdot x)^+,(a\cdot x)^-,
	(b\cdot x)^+,(b\cdot x)^-
	\right),
	\]
	where $a=\nabla f(z)$ and $b=\nabla g(z)$. In particular, the blow-up at $z$ is unique and is one-dimensional if and only if $a$ and $b$ are parallel, or equivalently, $\nabla p(z)=0$.
	
	Therefore, the set of points admitting
	a one-dimensional blow-up is
	\[
	\begin{aligned}
		\mathcal T
		&=\{x_1=p(x)=0,\ \nabla p(x)=0\}\cap B_1\\
		&=\bigl(
		\{x_1=x_2=x_3=0\}
		\cup\{x_1=x_2=x_4=0\}
		\cup\{x_1=x_3=x_4=0\}
		\bigr)\cap B_1.
	\end{aligned}
	\]
	Moreover, by construction, $\mathcal T_A=\mathcal T$. Since \(\mathcal T_A\) is a union of three axes, it contains no
three-dimensional hypersurface, and hence
\(\mathcal R_A=\emptyset\) and
\(\Sigma_A=\mathcal T_A=\mathcal T\).
Moreover, \(\mathcal S=\Gamma_{\mathbf v}^4\setminus\mathcal T\)
is the union of the three coordinate planes described above
with their pairwise intersections removed.
\end{proof}

\subsection{Proof of Theorem \ref{thm:extremal conf controesempio R}}
In this subsection we show that, for an extremal configuration, the set $\cT\setminus \cT_A$ is not empty in general.

\begin{proof}[Proof of Theorem \ref{thm:extremal conf controesempio R}]
We construct an extremal configuration defined on $B_1\subset \R^2$. Let $\varepsilon>0$ be specified later and
write $z=x+iy=re^{i\theta}$, with
$\theta\in(-\pi,\pi]$. Define
\[
\psi(z):=r^{3/2}\cos\left(\frac{3\theta}{2}\right)
\]
and
\[
f(x,y):=x+\varepsilon\psi(x,y),
\qquad
g(x,y):=x-\varepsilon\psi(x,y).
\]
We consider the vector-valued function
$\mathbf u=(u_1,u_2,u_3,u_4)$ defined by
\begin{equation}\label{eq:quadruple_configuration}
\mathbf u(x,y):=
\begin{cases}
(f^+,f^-,g^+,g^-)
& \text{if }y\geq0\\[2mm]
(f^+,g^-,g^+,f^-)
& \text{if } y<0.
\end{cases}
\end{equation}

\smallskip
\noindent
\textbf{Step 1:} $\mf u\in H^1(B_1;\R^4)$ and satisfies the 3-wise segregation constraint.

We first verify that the definitions in
\eqref{eq:quadruple_configuration} agree
along the line $\{y=0\}$. If $x<0$, then $\psi(x,0)=0$, and hence
\[
f(x,0)=g(x,0)=x.
\]
In particular,
\[
f^-(x,0)=g^-(x,0)=|x|.
\]

If $x>0$, then
\[
\psi(x,0)=x^{3/2}.
\]
Choosing $\varepsilon$ sufficiently small,
\[
f^-(x,0)=0,
\qquad
g^-(x,0)
=(x-\varepsilon x^{3/2})^-=0.
\]
The same identities hold at $x=0$. Consequently, $\mathbf u$ is continuous
across $\{y=0\}$ and belongs to
$H^1(B_1;\mathbb R^4)$. By construction, the 3-wise segregation
constraint is satisfied. 

\smallskip
\noindent\textbf{Step 2:} $\mathcal{T} \setminus \mathcal{T}_A \neq \emptyset$.

We next observe that
\[
\mathbf u(x,y)=0
\quad\Longleftrightarrow\quad
f(x,y)=g(x,y)=0,
\]
and this is equivalent to
\[
x=0,\qquad \psi(0,y)=0,
\]
which holds only if $(x,y)=(0,0)$, that is, $\Gamma_{\mf u}^4=\{(0,0)\}$. Since $\psi$ is homogeneous of degree $3/2$,
it is clear that
\[
\frac{\mathbf u(rx,ry)}{r}
\longrightarrow
(x^+,x^-,x^+,x^-)
\]
locally uniformly as $r\downarrow0$.
Hence the blow-up at the origin is unique and
one-dimensional, thus $(0,0)\in \cT$.

On the other hand, the components of
$\mathbf u$ cannot be divided into two
segregated pairs in any
neighborhood of the origin. Indeed, along the positive $x$-axis,
\[
u_1(x,0)u_3(x,0)
=
(x+\varepsilon x^{3/2})
(x-\varepsilon x^{3/2})>0
\]
for every $x\in(0,1)$ and
$\varepsilon>0$ sufficiently small.
Thus the pair $(u_1,u_3)$ is not segregated.

Similarly, for $y\in(0,1)$,
\[
u_2(0,y)u_3(0,y)
=\varepsilon^2\psi(0,y)^2>0,
\]
while for $y\in(-1,0)$,
\[
u_3(0,y)u_4(0,y)
=\varepsilon^2\psi(0,y)^2>0.
\]
Hence neither $(u_2,u_3)$ nor
$(u_3,u_4)$ is a segregated pair, and these three relations exclude all possible combinations of two segregated pairs.

\smallskip
\textbf{Step 3:} $\mf u$ satisfies the extremality conditions.

We now verify the harmonicity of each
component in its positivity set. Since the functions $f$ and $g$
are harmonic in $B_1 \setminus \{y=0,\; x \le0\}$, each component $u_i$ is harmonic in $\{u_i>0\} \setminus \{y=0\}$.

It remains to consider points $(x,0)$ with $x\neq0$. If $x>0$, then $f$ and $g$ are positive
in a sufficiently small neighborhood
of $(x,0)$. Consequently, $u_2=u_4=0$ locally, and $u_1=f, u_3=g$ are harmonic. If $x<0$, then $u_1=u_3=0$ locally. We therefore only need
to consider $u_2$ and $u_4$.

Define
\[
\widetilde\psi(x,y):=
\begin{cases}
\psi(x,y),&y\geq0,\\
-\psi(x,y),&y<0.
\end{cases}
\]
The function $\widetilde\psi$ is harmonic
across the negative $x$-axis, as follows
from the odd reflection of $\psi$
across the slit. For $y>0$, we have locally
\[
\begin{aligned}
u_2&=(x+\varepsilon\psi)^-
=-x-\varepsilon\psi
=-x-\varepsilon\widetilde\psi,\\
u_4&=(x-\varepsilon\psi)^-
=-x+\varepsilon\psi
=-x+\varepsilon\widetilde\psi,
\end{aligned}
\]
and for $y<0$
\[
\begin{aligned}
u_2&=(x-\varepsilon\psi)^-
=-x+\varepsilon\psi
=-x-\varepsilon\widetilde\psi,\\
u_4&=(x+\varepsilon\psi)^-
=-x-\varepsilon\psi
=-x+\varepsilon\widetilde\psi.
\end{aligned}
\]
Thus, in a neighborhood of every
point $(x,0)$ with $x<0$,
\[
u_2=-x-\varepsilon\widetilde\psi,
\qquad
u_4=-x+\varepsilon\widetilde\psi.
\]
Since $\widetilde\psi$ is harmonic there,
we conclude that $u_2, u_4$ are locally harmonic. 

It remains to verify the stationarity
condition with respect to domain variations. Since, in both half-planes, the components of
$\mf u$ are given by a permutation of
$(f^+,f^-,g^+,g^-)$, we have
\[
\sum_{i=1}^4\nabla u_i\otimes\nabla u_i=\nabla f\otimes\nabla f
+\nabla g\otimes\nabla g\\=2e_1\otimes e_1
+2\varepsilon^2\nabla\psi\otimes\nabla\psi
\]
almost everywhere in $B_1$. Similarly,
\[
|\nabla\mf u|^2
=2+2\varepsilon^2|\nabla\psi|^2.
\]
Therefore, the stress-energy tensor satisfies
\[
\begin{aligned}
T(\mf u)
&=|\nabla\mf u|^2I_2
-2\sum_{i=1}^4\nabla u_i\otimes\nabla u_i\\
&=2(I_2-2e_1\otimes e_1)\\
&\quad+
2\varepsilon^2\bigl(
|\nabla\psi|^2I_2
-2\nabla\psi\otimes\nabla\psi
\bigr).
\end{aligned}
\]
Recalling that
\[
\psi_x=\frac32r^{1/2}\cos\frac\theta2,
\qquad
\psi_y=-\frac32r^{1/2}\sin\frac\theta2,
\]
we obtain
\[
\psi_x^2-\psi_y^2=\frac94x,
\qquad
2\psi_x\psi_y=-\frac94y.
\]
Consequently,
\[
T(\mf u)=
\begin{pmatrix}
-2-\frac92\varepsilon^2x&
\frac92\varepsilon^2y\\[2mm]
\frac92\varepsilon^2y&
2+\frac92\varepsilon^2x
\end{pmatrix}
\quad\text{a.e. in }B_1.
\]
In particular, $T(\mf u)$ admits a smooth
representative throughout $B_1$, and
a direct computation gives
\[
\operatorname{div}T(\mf u)
=
\begin{pmatrix}
\partial_xT_{11}+\partial_yT_{12}\\
\partial_xT_{21}+\partial_yT_{22}
\end{pmatrix}
=
\begin{pmatrix}0\\0\end{pmatrix}.
\]
Hence
\[
\operatorname{div}T(\mf u)=0
\qquad\text{in }\mathcal D'(B_1;\mathbb R^2),
\]
which is equivalent to the domain variation
identity
\[
\int_{B_1}
\left[
|\nabla\mf u|^2\operatorname{div}X
-2\sum_{i=1}^4
\nabla u_i\cdot(DX\nabla u_i)
\right]\,dx=0
\]
for every $X\in C_c^1(B_1;\mathbb R^2)$. The Pohozaev identity \eqref{eq:pohozaev id} then follows by standard arguments.
\end{proof}

\subsection{Classification of the frequencies of singular points}

We finally discuss the possible frequencies of singular points in dimension $N=2$, proving Theorem \ref{thm:classification frequencies S 4-3}. The following key lemma will be useful.
\begin{lemma}\label{lem:two positive components 4-3}
Let $\mf w\in\cM_{\loc}^{4,3}(\R^2)$ be a
nonconstant homogeneous configuration of degree
$\alpha>0$. Then at almost every point of $\R^2$ exactly two components of $\mf w$
are positive. Moreover, two distinct connected components of
$\{w_i>0\}\cap\S^1$ cannot share an endpoint.
\end{lemma}

\begin{proof}
Since every connected component of
$\{w_i>0\}\cap\S^1$ is an arc of amplitude
$\pi/\alpha$, there are only finitely many
such arcs. Their endpoints divide $\S^1$
into finitely many intervals on which the set
of positive components is constant.

Suppose by contradiction that there exists
one such interval on which only one component,
say $w_1$, is positive (recall that, since
$\Gamma_{\mf w}^4$ has empty interior, at least
one component is positive on every open arc).
Let $\theta_0$ be an endpoint of this interval,
and let
\[
L=\{r(\cos\theta_0,\sin\theta_0):r>0\}
\]
be the corresponding ray. Fix $y\in L\setminus\{0\}$.
In a sufficiently small ball $B_\rho(y)$,
the sets of positive components are constant
on either side of $L$. Let $P$ be the set of indices of the components which are positive on the second side
of $L$ in $B_\rho(y)$. Then $1\le|P|\le2$, since $\Gamma^4_{\mf w}$ has empty interior and at
most two components are positive at each point. 

If $P\neq\{1\}$, pick $j\in P\setminus\{1\}$ and let $\{l,m\}=\{2,3,4\}\setminus\{j\}$.
We claim that $w_1,w_l,w_m$ are pairwise segregated in $B_\rho(y)$. Indeed, on the first
side $w_l=w_m=0$. On the second side $w_j>0$, so at most one among $w_1,w_l,w_m$ is
positive there. Hence $w_1w_l$, $w_1w_m$ and $w_lw_m$ vanish on both sides, and thus in
$B_\rho(y)$ by continuity. By Remark \ref{rmk:total segregation implies harmonicity 4-3} (with $w_j$ in place of $v_4$), $w_j$ is
harmonic in $B_{\rho/2}(y)$. Since $w_j\ge0$, $w_j\equiv0$ on the first side and $w_j>0$
on the second one, this contradicts the strong maximum principle.

If $P=\{1\}$, the sets of positive components coincide on the two sides of $L$. Hence
$\theta_0$ is a common endpoint of two connected components of $\{w_1>0\}\cap\mathbb S^1$,
so that $w_1=0$ on $L$, while $w_2\equiv w_3\equiv w_4\equiv0$ in $B_\rho(y)$. These three
components are trivially pairwise segregated, so $w_1$ is harmonic in $B_{\rho/2}(y)$ by
Remark \ref{rmk:total segregation implies harmonicity 4-3}. Since $w_1\ge0$, $w_1>0$ on both sides and $w_1=0$ on $L$, this contradicts
the strong maximum principle.

This proves the first part of the statement.

For the second part, observe that if two
positivity arcs of the same component, say $w_1$,
share an endpoint, then, in a neighborhood
of the corresponding ray, the remaining three
components are pairwise segregated.
Again, by Remark
\ref{rmk:total segregation implies harmonicity 4-3},
$w_1$ is harmonic in that neighborhood,
contradicting the strong maximum principle,
since $w_1$ is nonnegative, nontrivial, and
vanishes on the ray.
\end{proof}

\begin{remark}\label{rem: on fusion}
Let \(\mathbf w\) be a homogeneous \((4,3)\)-extremal configuration.
If, up to a relabelling, \(w_3w_4\equiv0\), then
\[
    (w_1,w_2,w_3+w_4) \quad \text{is a homogeneous \((3,3)\)-extremal configuration},
\]
of the same degree. Indeed, \(w_1w_2(w_3+w_4)\equiv0\), and on its positivity set
\(w_3+w_4\) locally agrees with either \(w_3\) or \(w_4\).
Moreover, at almost every point at least one of \(\nabla w_3\)
and \(\nabla w_4\) vanishes, so the fusion preserves the
stress-energy tensor and hence the local Pohozaev identity.
If \(w_4\equiv0\), this simply amounts to dropping the fourth
component.

If, in addition, \(\mathbf w\) is locally minimizing and belongs to
\(\mathcal B_2\), relabel the components so that
\(w_1w_2=w_3w_4\equiv0\). By Lemma~\ref{lem:same vanishing order harmonics}, the differences
\(w_1-w_2\) and \(w_3-w_4\) are entire harmonic functions.
In particular, if \(\mathbf w\) has positive degree of homogeneity,
then this degree is a positive integer.
\end{remark}

\begin{remark}\label{rem: su sing 3 classi}
    Homogeneous extremal configurations exist in each of the three classes \(\mathcal B_1\), \(\mathcal B_2\), \(\mathcal B_3\). The three-component \(3/4\)-homogeneous profile recalled in Section \ref{sec: k=4}, completed by a zero component, belongs to \(\mathcal B_1\), while the one-dimensional profile in Lemma \ref{lem:same slope in T_A} belongs to \(\mathcal B_2\). We now construct an example in \(\mathcal B_3\). Let $h(r,\theta)=r^3 \sin(3\theta)$, and let us consider its six nodal sectors. We assign to each sector one of the six pairs \(\{i,j\}\subset\{1,2,3,4\}\) (in such a way that each pair appears exactly in one sector) and, therein, we define $\mf{w} = |h|(e_i+e_j)$. This function is locally Lipschitz continuous, satisfies the partial segregation condition in $\cM^{4,3}_{\loc}$, each component is harmonic where positive, and it is not difficult to check that \eqref{eq:pohozaev id} holds. Therefore, it is a $(4,3)$ extremal configuration, and by construction it has no segregated pair. Notice that this configurations is certainly non-minimal, since it does not satisfy the thesis of Lemma \ref{lem:two positive components 4-3}.
\end{remark}

\begin{proof}[Proof of Theorem \ref{thm:classification frequencies S 4-3}]
    Let $x_0\in\cS$ and consider a blow-up $\mf w$ of $\mf v$ at $x_0$. By Proposition \ref{prop: conv blow-up}, setting $\alpha=N(\mf v,x_0,0^+)$, we have that $\mf w\in\cM^{4,3}_{\loc}(\R^2)$ is $\alpha$-homogeneous, has at most one trivial component, and each connected component of $\{w_i>0\}\cap\S^1$ is an arc of amplitude $\pi/\alpha$.

    Let $m_i$ be the number of connected components of $\{w_i>0\}\cap\S^1$, and set $m=m_1+m_2+m_3+m_4$. Since exactly two components are positive almost everywhere by Lemma \ref{lem:two positive components 4-3}, we have
    \[
    4\pi=\sum_{i=1}^4
    \mathcal H^1(\{w_i>0\}\cap\S^1)
    =m\frac{\pi}{\alpha},
    \]
    that is,
    \[
    \alpha=\frac m4,
    \qquad\text{for some }m\ge3,
    \]
    since at most one component is trivial.

    \medskip

    Assume first that one component is trivial, say $w_4\equiv0$. If $m=3$, then $\alpha=3/4$. The case $m=4$ can be easily ruled out. Indeed, in this case one of the nontrivial components, say $w_1$, vanishes only on a line. Therefore, $w_2,w_3,w_4$ are pairwise segregated, and Remark \ref{rmk:total segregation implies harmonicity 4-3} implies that $w_1$ is harmonic, a contradiction.
    We also rule out $m=5$. In this case, at least one component, say $w_1$, has a positivity set consisting of a single arc on $\S^1$. Its complement is therefore an arc of amplitude
    \[
    2\pi-\frac{4\pi}{5}
    >\frac{4\pi}{5}.
    \]
    By Lemma \ref{lem:two positive components 4-3}, both $w_2$ and $w_3$ must be positive throughout the interior of this arc. This is impossible, since each connected component of their positivity sets has amplitude exactly $\pi/\alpha=4\pi/5$.     We conclude that, whenever one component of $\mf w$ vanishes identically,
    \[
    \alpha=\frac34
    \qquad\text{or}\qquad
    \alpha\ge\frac32.
    \]

    \medskip

    Assume now that all four components of $\mf w$ are nontrivial, thus $m\geq 4$. If $m=4$, then $\alpha=1$ and $m_i=1$ for every $i$. Thus, the four positivity sets on $\S^1$ are semicircles. Since exactly two components are positive almost everywhere, these semicircles necessarily form two complementary pairs. Hence, up to relabelling,
    \[
    w_1w_2=w_3w_4\equiv0.
    \]
Thus \(\mathbf w\in\mathcal B_2\). Since \(\mathbf w\) was an
arbitrary blow-up limit at \(x_0\), we conclude that \(x_0\in S_2\).
Conversely, if \(x_0\in S_2\), every blow-up limit at \(x_0\)
belongs to \(\mathcal B_2\) and is locally minimizing. Remark \ref{rem: on fusion} therefore gives the second assertion in~($ii$).
    
    We now rule out $m=5$. Then $\alpha=5/4$ and, up to relabelling,
    \[
    (m_1,m_2,m_3,m_4)=(2,1,1,1).
    \]
    The positivity set of $w_1$ consists of two disjoint arcs, each of amplitude $4\pi/5$. Since they cannot share an endpoint, their complement consists of two nonempty arcs $I$ and $J$, whose total amplitude is $2\pi/5$.
    At every point of $I$, except possibly for finitely many points, exactly two of $w_2,w_3,w_4$ are positive. Therefore, there exist two components, say $w_2$ and $w_3$, whose positivity sets intersect $I$. The same holds for $J$. Consequently, at least one of these two components must also have a positivity set intersecting $J$, say $w_2$.
    On the other hand, none of $w_2,w_3,w_4$ can be positive on both $I$ and $J$, since its positivity set is a single arc of amplitude $4\pi/5$, whereas any connected arc intersecting both $I$ and $J$ must contain one of the positivity arcs of $w_1$ and therefore has amplitude strictly greater than $4\pi/5$. Hence $m=5$ is impossible.

    The arguments above prove the statement about the admissible frequencies. Finally, suppose that $m=6$, so that $\alpha=3/2$. Up to relabelling, the only possible distributions are
    \[
    (m_1,m_2,m_3,m_4)=(3,1,1,1)
    \qquad\text{or}\qquad
    (m_1,m_2,m_3,m_4)=(2,2,1,1).
    \]

    The first case is easily excluded by observing that the three positivity arcs of $w_1$ cover $\S^1$ up to finitely many points. Therefore,
    \[
    w_2w_3=w_2w_4=w_3w_4\equiv0,
    \]
    and Remark \ref{rmk:total segregation implies harmonicity 4-3} yields a contradiction.
    We are left with
    \[
    (m_1,m_2,m_3,m_4)=(2,2,1,1).
    \]
    We claim that $w_3w_4\equiv0$. Otherwise, the positivity arcs of $w_3$ and $w_4$, both of amplitude $2\pi/3$, would overlap. Their union would then be a connected arc of amplitude strictly less than $4\pi/3$, whose complement would be a connected arc of amplitude strictly greater than $2\pi/3$.
    On this complementary arc, both $w_1$ and $w_2$ must be positive almost everywhere by Lemma \ref{lem:two positive components 4-3}. This is impossible, since every connected positivity arc has amplitude exactly $2\pi/3$. Therefore, $w_3 w_4 \equiv 0$. We have thus shown that every blow-up limit of degree \(3/4\) or
\(3/2\) has a segregated pair. Indeed, this is automatic whenever
one component vanishes identically, and the case of four nontrivial
components was settled above. Since both degrees are noninteger,
Remark \ref{rem: on fusion} excludes \(\mathcal B_2\). Hence every such
blow-up limit belongs to \(\mathcal B_1\), proving~(i).

Finally, the only admissible frequencies below \(7/4\) are
\(3/4\), \(1\), and \(3/2\). At each of these frequencies every
blow-up limit belongs to \(\mathcal B_1\) or \(\mathcal B_2\).
This proves~($iii$).
\end{proof}

\section*{AI disclosure}

The authors acknowledge the use of ChatGPT and Claude to check the correctness of the proofs and to improve the presentation of the manuscript. Furthermore, ChatGPT helped us in the construction of the example of Theorem \ref{thm:extremal conf controesempio R}, and with the computations in Remark \ref{rem: su reg e N}. All proof strategies and mathematical arguments were developed by the authors. The authors take full responsibility for the entire content of the paper.

\section*{References}

\begingroup
\makeatletter
\let\@bibtitlestyle\relax
\makeatother

\endgroup

\end{document}